\documentclass[11pt,reqno]{amsart}
\usepackage{a4wide}
\usepackage{amsmath,amsfonts,amssymb,bbm}
\usepackage{verbatim}
\usepackage[shortlabels]{enumitem}
\usepackage[T1]{fontenc}
\usepackage[unicode,hypertexnames=false,colorlinks=true,linkcolor=blue,citecolor=blue]{hyperref}
\usepackage{esint}
\usepackage{hyperref}
\usepackage[capitalise, nameinlink, noabbrev]{cleveref} 
\usepackage{mathrsfs}
\usepackage[normalem]{ulem}
\hypersetup{colorlinks,breaklinks,
	linkcolor=[rgb]{0,0,0},
	citecolor=[rgb]{0,0,0},
	urlcolor=[rgb]{0,0,0}}

\usepackage{xfrac,xcolor,color,graphicx}

\newcommand{\be}{\begin{equation}}
\newcommand{\ee}{\end{equation}}
\theoremstyle{plain}
\newtheorem{theorem}{Theorem}[section]
\newtheorem{proposition}[theorem]{Proposition}
\newtheorem{corollary}[theorem]{Corollary}
\newtheorem{lemma}[theorem]{Lemma}
\newtheorem{definition}[theorem]{Definition}
\theoremstyle{remark}
\newtheorem{remark}[theorem]{Remark}

\newcommand{\C}{\mathbb{C}}
\newcommand{\R}{\mathbb{R}}
\newcommand{\Q}{\mathbb{Q}}
\newcommand{\Z}{\mathbb{Z}}
\newcommand{\N}{\mathbb{N}}
\newcommand{\eps}{\varepsilon}
\newcommand{\V}{\mathbf{V}}
\newcommand{\abs}[1]{\lvert {#1} \rvert}
\newcommand{\norm}[2]{\Vert {#1} \Vert_{#2}}
\newcommand{\bea}{\begin{equation*}\begin{aligned}}
\newcommand{\eea}{\end{aligned}\end{equation*}}

\numberwithin{equation}{section}
\crefname{subsection}{Subsection}{Subsections}
\Crefname{subsection}{Subsection}{Subsections}
\crefname{subsubsection}{Subsubsection}{Subsubsections}
\Crefname{subsubsection}{Subsubsection}{Subsubsections}
\title[The sharp condition for slow convergence]{The sharp condition for slow convergence in\\ geometric variational problems}
\author[M. Carducci]{Matteo Carducci}
\address {Matteo Carducci \newline \indent
	Classe di Scienze, Scuola Normale Superiore \newline \indent
	Piazza dei Cavalieri 7, 56126 Pisa, Italy}
\email{\href{mailto:matteo.carducci@sns.it}{matteo.carducci@sns.it}}
\author[G. Tortone]{Giorgio Tortone}
\address {Giorgio Tortone \newline \indent
	Dipartimento di Matematica ``Giuseppe Peano'', Università di Torino \newline \indent
	Via Carlo Alberto 10, 10123 Torino, Italy}
\email{\href{mailto:giorgio.tortone@unito.it}{giorgio.tortone@unito.it}}
    
\begin{document}
    \begin{abstract}
    We complete the picture initiated by Adams-Simon by identifying the sharp criterion separating exponential and polynomial convergence in a class of nonlinear evolution equations arising in geometric variational problems. This condition, which we call \emph{sub-integrability}, is strictly weaker than integrability, and provides a sharp distinction between power and logarithmic rates of convergence near isolated singularities.

As an application, we provide non-integrable area-minimizing cones with isolated singularities for which convergence of minimal submanifolds is necessarily at a power rate.
 \end{abstract}
	\maketitle
	\tableofcontents
	\section{Introduction}
    A central problem in the analysis of singularities in geometric variational problems is to understand how a solution approaches its tangent object at an isolated singular point. In his seminal work \cite{Simon}, Simon showed that this question can be reduced to the study of the asymptotic behavior of solutions to a nonlinear elliptic evolution equation of the form
\be\label{e:evolution-nonlinear-elliptic}
u''-mu'+\mathcal M_\Sigma(u)=N_1(u)\qquad\text{on }(0,+\infty)\times\Sigma.
\ee
Its parabolic counterpart
\be\label{e:evolution-nonlinear-parabolic}
u'-\mathcal M_\Sigma(u)=N_2(u)\qquad\text{on }(0,+\infty)\times\Sigma
\ee
describes geometric gradient flows approaching a critical point 
as $t\to+\infty$.
Here $m\neq 0$, $\Sigma$ is a closed Riemannian manifold, $\mathcal{M}_\Sigma$ is the negative Euler-Lagrange operator of an analytic elliptic functional $\mathcal F_\Sigma$, and $N_1(u)$, $N_2(u)$ are perturbation terms. In both settings, $u(t,\cdot)$ is a section of a vector bundle $\V$ over $\Sigma$ and measures the deviation from a critical point of $\mathcal F_\Sigma$, which we take to be the zero section.
In the elliptic setting, this critical point represents the tangent object, and the limit $t\to+\infty$ corresponds to approaching the singular point.

The elliptic equation \eqref{e:evolution-nonlinear-elliptic} arises in the study of singularities of minimal surfaces and harmonic maps \cite{Simon,Simon2,adamsimon}, as well as in the analysis of blow-up limits in free boundary problems \cite{ESV,CT2}, while the parabolic equation \eqref{e:evolution-nonlinear-parabolic} occurs in geometric flows, such as the volume-normalized Yamabe flow \cite{CCR} and the rescaled mean curvature flow \cite{schulze}.

\smallskip

The first 
question concerns the \emph{uniqueness of the limit} as $t\to+\infty$. Uniqueness is crucial to the
analysis of the singular set, as it allows us to
describe the solution near the singular point as a quantitative deformation of a single tangent object.
One approach to uniqueness is based on the \L ojasiewicz-Simon theory. In finite dimensions, the gradient
inequality of \L ojasiewicz \cite{lojasiewicz} implies convergence of bounded trajectories of analytic gradient
flows.  
Later, this approach was extended by Simon \cite{Simon} to the equations above in the analytic setting, showing that such solutions converge to a single critical point. At isolated
singularities, his results yield, for instance, uniqueness of a smooth multiplicity-one tangent cone to a minimal
surface and of a smooth tangent map to an energy-minimizing harmonic map into an analytic target. 
Without the analyticity assumption, uniqueness may fail in general \cite{white-nonunique,hirsch}.

Once the limit is known to be unique, the next natural question concerns the \emph{rate of convergence}, namely how fast $u(t,\cdot)$ approaches zero as $t\to+\infty$.
In the context of minimal surfaces, Allard and Almgren \cite{AA81} first established exponential convergence in $t$
under an integrability assumption on the tangent cone.
More generally, Simon's argument \cite{Simon,Simon2} gives at least polynomial convergence in $t$. As shown by Adams-Simon \cite{adamsimon}, this rate can be improved to an exponential one when the kernel $K_\Sigma$ of the linearization of $\mathcal M_\Sigma$ at $u=0$ is integrable, that is, when every element of $K_\Sigma$ is tangent to a family of critical points. 

Throughout the paper, we use the terms \emph{fast convergence} and \emph{slow convergence} to denote convergence at exponential and polynomial rates, respectively.
Near an isolated singularity, fast and slow convergence in $t=-\log r$ correspond, respectively, to power and logarithmic rates in $r$, of the form $r^\alpha$ and $|\log r|^{-\alpha}$, yielding $C^{1,\alpha}$ and $C^{1,\log}$ regularity of the singular object around its tangent cone. 
The distinction between rates of convergence also arises in the study of harmonic maps \cite{slow-convergence-harmonic-map,pariseepiperimetric},
area-minimizing currents \cite{esv2, gabor}, and free boundary
problems \cite{ESV,CT2}. Related questions arise in the study of the Yamabe flow
\cite{CCR}, the $Q$-curvature flow \cite{holee}, and
mean curvature flow \cite{cm19,cm25,HZ25}.
Quantitative information on the asymptotic
behavior near singularities plays an important role in
understanding the fine structure of the singular set 
\cite{CM16,SWX25,fs19}, as well as in establishing generic
regularity results \cite{CMS24,CMSW25, LW25, frs20,ft23,cc27}. 

\subsection{From Adams-Simon to Choi-Hung}
A fundamental question, first raised by Adams and Simon \cite{adamsimon}, is how the structure of the problem governs the rates of convergence. 
Their approach relies on a real analytic function $g$ on the finite-dimensional space $K_\Sigma$, obtained by
Lyapunov-Schmidt reduction. We call $g$ the \emph{normalized reduced functional} (see \eqref{eq:def-g}).
Either $g\equiv0$ near the origin, which is equivalent to the integrability of $K_\Sigma$ by \cite[Lemma 1]{adamsimon}, or
\be\label{eq:gp}
g=\sum_{j\geq p}g_j,\qquad\text{with $g_j$ homogeneous of degree $j$},\quad g_p\not\equiv0,\quad p\geq3 .
\ee
Adams and Simon proved that integrability implies exponential decay of every solution converging to zero, while under the positivity condition
\be\label{eq:ASp}\tag{AS$_p$}
\max_{x\in K_\Sigma, |x|=1}g_p(x)>0
\ee
there exist slowly converging solutions satisfying $\lim_{t \to +\infty}t^{1/(p-2)}u(t) = w$, for some nontrivial $w\in K_\Sigma$.
In this way, they constructed minimal submanifolds and harmonic maps converging to their tangent objects at a precise logarithmic rate. 
This approach was subsequently extended to the parabolic setting by Carlotto, Chodosh and Rubinstein \cite{CCR}, who constructed slowly converging solutions to the volume-normalized Yamabe flow.

More recently, Choi and Hung \cite{CH-Thom} showed that exponential and polynomial convergence are the only possible asymptotic regimes.
In the latter case, they proved that there exist a rational number $\ell_\ast\ge p$ and a nontrivial $w\in K_\Sigma$ such that $\lim_{t \to +\infty} t^{1/(\ell_\ast-2)}u(t) = w$, so that the solution approaches zero along a well-defined direction. For \eqref{e:evolution-nonlinear-elliptic} and \eqref{e:evolution-nonlinear-parabolic}, this is the counterpart of Thom's gradient conjecture for analytic gradient flows, proved by Kurdyka, Mostowski, and Parusi\'nski \cite{KMP}.
Moreover, along the central coordinate of a slowly converging solution, the reduced functional is eventually
positive (see the proofs of \cite[Theorems 2.3 and 2.6]{CH-Thom}). This implies the non-negativity condition
\be\label{eq:non-neg-ch}\tag{CH$_p$}
\max_{x\in K_\Sigma, |x|=1}g_p(x)\geq0.
\ee

Thus, the Adams-Simon positivity condition \eqref{eq:ASp} is sufficient for the existence of slowly converging solutions, whereas the non-negativity condition \eqref{eq:non-neg-ch} is necessary. Between the two lies the borderline case $\max_{x \in K_\Sigma, |x|=1}g_p(x)=0$, in which the leading homogeneous term alone does not determine the sign of $g$ near the origin. This leaves open the question of finding a necessary and
sufficient condition for slow convergence.

\subsection{Main results}
In this paper, we answer this question by introducing the notion of \emph{sub-integrability}, which provides a sharp distinction between exponential and polynomial convergence in $t$, or equivalently, power and logarithmic rates near a singular point.

\begin{definition}[Sub-integrability]\label[definition]{def:subint}
Let $g$ be the normalized reduced functional in \eqref{eq:def-g}, obtained through the Lyapunov-Schmidt reduction.
We say that $K_\Sigma$ is \emph{sub-integrable} if $g\leq0$ in a neighborhood of the origin. Equivalently, $K_\Sigma$ is \emph{not sub-integrable} if 
\be\label{eq:intro-hyp}
0\in\overline{\{x\in K_\Sigma:\ g(x)>0\}},
\ee
 that is, if $g$ takes positive values arbitrarily close to the origin.
\end{definition}

By \cite[Lemma 1]{adamsimon}, integrability of $K_\Sigma$ is equivalent to $g\equiv0$, and so every integrable kernel is trivially sub-integrable. The term \lq \lq sub-integrability'' reflects the fact that the identity $g\equiv0$ is replaced by the weaker condition $g\leq0$. 

The following is the main result of the paper. It identifies sub-integrability as the sharp condition separating fast and slow convergence, thereby 
completing the picture initiated by \cite{adamsimon} in the study of the structural conditions governing the rate of convergence. 
\begin{theorem}\label{thm:main}
 Consider either equation \eqref{e:evolution-nonlinear-elliptic} or \eqref{e:evolution-nonlinear-parabolic}. Then, every solution $u$ converging to zero at infinity, in the sense of 
\be\label{eq:u-conv-to-0}
\begin{cases}
\|u(t)\|_{C^1(\Sigma)}+\|u'(t)\|_{C^0(\Sigma)}\to0
& \quad\text{in the elliptic case \eqref{e:evolution-nonlinear-elliptic}},\\
\|u(t)\|_{C^1(\Sigma)}\to0
& \quad \text{in the parabolic case \eqref{e:evolution-nonlinear-parabolic}},
\end{cases}\qquad \text{as }t\to+\infty,
\ee
decays exponentially if and only if $K_\Sigma$ is sub-integrable.
\end{theorem}
Here and throughout the paper, we assume the structural
conditions on $\mathcal F_\Sigma$, $N_1$ and $N_2$
specified in \cref{subsec:equations}.
We emphasize that sub-integrability is necessary for exponential convergence of all solutions: if $K_\Sigma$ is not sub-integrable, there exists at least one slowly converging solution, although other solutions may still converge exponentially.

The sub-integrability condition arises naturally from the structure of the problem. Heuristically, a slowly converging solution corresponds to a non-constant trajectory of the negative gradient flow $z'=-\nabla g(z)$ converging to the origin. Such a trajectory converges slowly since $|\nabla g(z)|=O(|z|^{p-1})$, with $p\ge 3$. 
Moreover, since $g$ strictly decreases along the flow and $g(0)=0$, such a trajectory must lie in $\{g>0\}$. Therefore, if $g\le0$ in a neighborhood of the origin, i.e., $K_\Sigma$ is sub-integrable, slowly converging solutions cannot exist. Conversely, if $g$ takes positive values at points arbitrarily close to the origin, one may hope to construct a trajectory that approaches the origin while remaining in $\{g>0\}$.
This suggests that slowly converging solutions exist if and only if $K_\Sigma$ is not sub-integrable. 

The implication from sub-integrability to exponential decay follows essentially from the results of 
Choi and Hung \cite{CH-Thom} (see \cref{prop:sub-implica-exp}).  The converse implication is considerably more delicate and constitutes the main contribution of this paper.

\begin{theorem}\label{thm1}
         Consider either equation \eqref{e:evolution-nonlinear-elliptic} or \eqref{e:evolution-nonlinear-parabolic}. If
  $K_\Sigma$ is not sub-integrable, there exists a smooth solution $u$ converging to zero in the sense of
  \eqref{eq:u-conv-to-0}, and satisfying
  \be\label{eq:intro-lower}\|u(t)\|_{L^2(\Sigma)}\ge c(1+t)^{-1/(p-2)}\quad\text{for every }t\ge0,
  \ee
  for some constant $c>0$, where $p \in \N_{\geq 3}$ is the degree of the leading homogeneous term of $g$ in
  \eqref{eq:gp}. In particular, $u$ does not converge exponentially to zero.
        \end{theorem}
   \begin{remark}[The precise rate of convergence]\label[remark]{rem:profile}
       Since the solution $u$ constructed in \cref{thm1} does not decay exponentially, the results of \cite{CH-Thom} imply the existence of $\ell_\ast\in\Q_{\ge p}$ and a nontrivial $w \in K_\Sigma$, such that 
       $$
       \lim_{t \to +\infty} t^{1/(\ell_\ast-2)}u(t) = w.
       $$
       We refer to \cite[Theorems 2.3 and 2.6]{CH-Thom} and their proofs for the characterization of $\ell_\ast$. Our
  construction does not determine $\ell_\ast$. However, if \eqref{eq:ASp} fails, then $g_p\le0$, so Taylor expansion
  gives $g(z)\le C|z|^{p+1}$ near zero. Along the central curve of a slow solution, $g(z)/|z|^{\ell_\ast}$ tends to a
  positive constant by \cite[Lemma 7.10 and (7.22)]{CH-Thom}. Hence $\ell_\ast\ge p+1$, and the solution decays
  strictly more slowly than $t^{-1/(p-2)}$.
   \end{remark}

\subsection{The sharpness of sub-integrability} \label{subsec:sharpness}
The criterion of \cref{thm1}, namely the failure of sub-integrability, lies strictly between the Adams-Simon positivity condition \eqref{eq:ASp} and the non-negativity condition \eqref{eq:non-neg-ch} discussed above. Indeed, if $g_p(x_0)>0$ for some unit vector $x_0 \in K_\Sigma$, then $g(t x_0)=t ^p g_p(x_0)+O(t^{p+1})>0$ for small $t>0$. Moreover, if $\max_{x \in K_\Sigma, |x|=1}g_p(x)<0$, then $g<0$ in a punctured neighborhood of the origin. Hence
$$
\eqref{eq:ASp}\quad\Longrightarrow\quad \hyperref[eq:intro-hyp]{K_\Sigma\text{ is not sub-integrable}}\quad\Longrightarrow\quad \eqref{eq:non-neg-ch}.
$$
If $\dim K_\Sigma=1$, the three conditions are equivalent, since $g(x)=g_p(1)\,x^p\,(1+o(1))$ as $x\to0$. This is consistent with the one-dimensional example in \cite[point (2) of Remark 1.20]{adamsimon}, which shows that the sign condition in \eqref{eq:ASp} cannot be omitted. If $\dim K_\Sigma\geq2$, neither implication can be reversed in general.
\begin{enumerate}
\item\label{ex:gap1}
Let $\dim K_\Sigma=2$ and $g(x)=-x_1^4+x_2^6$. Then $p=4$ and $g_4(x)=-x_1^4\leq0$, so that \eqref{eq:ASp} fails and \cite{adamsimon} does not apply. However, $g(0,x_2)>0$ for $x_2\ne0$. Thus $K_\Sigma$ is not sub-integrable, and \cref{thm1,rem:profile} yield a solution decaying strictly more slowly than $t^{-1/2}$.
 \item \label{ex:gap2}
Let $\dim K_\Sigma=2$ and $g(x)=-x_1^4-x_2^6$. Then $\max_{|x|=1}g_4(x)=0$, so that the non-negativity condition \eqref{eq:non-neg-ch} holds. However, $g\leq0$, so that $K_\Sigma$ is sub-integrable and, by \cref{thm:main}, every solution converging to zero decays exponentially.
\end{enumerate}

Both implications are strict even in the setting of minimal cones with isolated singularities. Indeed, the minimal cone of \cref{thm:intro-segre} below satisfies $\max_{x\in K_\Sigma,|x|=1}g_4(x)=0$, and has a sub-integrable kernel, as in case \eqref{ex:gap2}. Although the kernel is not integrable, every minimal submanifold converging to this cone in the sense of \cref{cor:cones} does so at a power rate.

For the other implication, \cref{subsec:torus-sketch} outlines a computer-assisted construction of a minimal cone
whose link is a flat three-dimensional torus in $\mathbb S^{20}\subset\R^{21}$. As in case \eqref{ex:gap1},
\eqref{eq:ASp} fails but the kernel is not sub-integrable. Positivity first appears at fifth order through a mixed
term coupling external Jacobi fields with integrable deformations of the torus.

\subsection{Applications}\label{subsec:intro-applications}
\cref{thm:main} applies to geometric problems whose asymptotic analysis near a critical point reduces to either equation \eqref{e:evolution-nonlinear-elliptic} or \eqref{e:evolution-nonlinear-parabolic}. 

In the elliptic setting, applications include isolated singularities of minimal submanifolds \cite{Simon,adamsimon} and
energy-minimizing harmonic maps into analytic targets \cite{Simon,Simon2,adamsimon}, as well as blow-up limits in
free boundary problems. In our companion paper \cite{CT2}, 
we use the sub-integrability of the limiting cone to
distinguish between logarithmic and power rates of convergence to blow-up limits in the Alt-Phillips problem (see
\cite[Theorem 1.3]{CT2}). For the uniqueness of second blow-ups and the fine regularity of
the singular set in this problem, see \cite{choikimlee2026}.
In the parabolic setting, our results apply to geometric gradient flows converging to a critical point, such as the volume-normalized Yamabe flow \cite{CCR} and the rescaled mean curvature flow near a compact shrinker \cite{schulze}. 

In \cref{sec:minimal-cones}, we investigate the consequences of \cref{thm:main} for minimal cones $\mathbf{C}$ with an isolated singularity. 
In this setting, 
$\Sigma:=\mathbf{C}\cap\mathbb S^{N-1}$ is the link of the cone and $ K_\Sigma$ is the space of Jacobi fields. 
Sub-integrability characterizes the cones for which all converging minimal graphs approach the cone at a power rate (see \cref{cor:cones}).

We show that sub-integrability is strictly weaker than integrability even in minimal surface theory. To our knowledge, the following theorem provides the first example of a non-integrable minimal cone for which every minimal submanifold converging to it does so at a power rate.

\begin{theorem}[Power rates without integrability]\label{thm:intro-segre}
Let $k\geq2$ be an even integer and set $n=k^2$. The determinantal cone
$$
\mathbf{C}:=\big\{(Z,0)\in\R^{n\times2}\times\R:\ \mathrm{rank}\,Z\leq1\big\}\subset\R^{2n+1}
$$
is an $(n+1)$-dimensional area-minimizing cone with an
isolated singularity, and the space of Jacobi fields of its
link is sub-integrable but not integrable. In particular, every minimal submanifold converging to $\mathbf{C}$, in
 the sense of \cref{cor:cones}, does so at a power rate.
\end{theorem}

For $k=2$, $\mathbf{C}$ is a five-dimensional cone in $\R^9$. The additional ambient dimension is essential: in $\R^{2n}$ the kernel is integrable, as all Jacobi fields are generated by rotations, whereas in $\mathbb R^{2n+1}$, there are two additional Jacobi fields which are not generated by rotations (see \cref{prop:fast-cone}, \cref{rem:fast-cone-g4} and \cref{rem:fast-cone-assumptions}).

\subsection{Strategy of the proof}
Since \cref{thm:main} is a consequence of \cref{thm1}, we now outline the construction of the slowly converging solution in \cref{thm1}, starting with the elliptic case \eqref{e:evolution-nonlinear-elliptic} for $m>0$, where the main difficulties arise. The modifications needed for $m<0$ and for the parabolic setting are discussed below. 

\subsubsection{The static and dynamic linearizations} Our approach relies on combining the static and dynamic linearizations of \eqref{e:evolution-nonlinear-elliptic} at $u=0$.
The \emph{static linearization} $L_\Sigma$ of $\mathcal{M}_\Sigma$ at the zero section induces the orthogonal splitting $L^2(\Sigma;\V)=K_\Sigma\oplus K_\Sigma^\perp$ (see \cref{sec:static-lin}). The Lyapunov-Schmidt reduction in \cref{lemma:Lyapunov-Schmidt} then yields an analytic map $H: K_\Sigma\to K_\Sigma^\perp$, defined in a neighborhood of the origin, such that
$$\begin{cases}
			    \Pi^\perp\big(\mathcal{M}_\Sigma(x+H(x))\big)=0,\\
                \Pi^{T}\big(\mathcal{M}_\Sigma(x+H(x))\big)=-m\nabla g(x),
			\end{cases}\quad\text{for every small } x\in K_\Sigma,$$
where $\Pi^\perp$ and $\Pi^T$ are the orthogonal projections onto $K_\Sigma^\perp$ and $K_\Sigma$, respectively.
On a time interval $I:=[-T,0]$, we therefore seek a solution of the form
$$
u=x+H(x)+v,\qquad\text{where}\quad x(t):=\Pi^Tu(t),\quad v(t)\in K_\Sigma^\perp,\quad\text{for every }t\in I,
$$
so that $H(x)$ provides the static correction, while $v$ accounts for the deviation from the Lyapunov-Schmidt manifold induced by the evolution.

On the other hand, the \emph{dynamic linearization}
$
\phi''-m\phi'+L_\Sigma\phi=0
$ determines both the central coordinate and the appropriate boundary conditions for the orthogonal component, as we now explain. 
Although $L_\Sigma$ vanishes on $K_\Sigma$, the restriction
of the dynamic linearization to $K_\Sigma$ admits both
constant and exponentially growing solutions. To isolate
the central dynamics from the unstable component, we
introduce the central coordinate
$$
z:=x-\frac1m x',\qquad\text{for which}\qquad
x''-mx'=-m z'.
$$
In terms of $(z,v) \in K_\Sigma \oplus K_\Sigma^\perp$, equation \eqref{e:evolution-nonlinear-elliptic} is equivalent to the coupled system
\be\label{eq:system}
\begin{cases}
z'+\nabla g(z)=E^T(z,v) &\quad \text{on }I,\\ 
v''-mv'+L_\Sigma v=E^\perp(z,v) &\quad \text{on }Q:=I\times \Sigma.
\end{cases}
\ee
Here $x$ is recovered from $z$ by solving $x'-mx=-mz$ with the terminal condition $x(0)=z(0)$
(see \cref{lem:average}).
The system \eqref{eq:system} couples a perturbed gradient flow of the normalized reduced functional $g$ to an elliptic equation on the cylinder for the orthogonal correction $v$, and the error terms $E^T$ and $E^\perp$ collect the nonlinear contributions (see \cref{sec:decomposed}).

On the finite cylinder $Q:=I\times \Sigma$, 
we determine the appropriate boundary conditions for the orthogonal equation, analyzing the dynamic linearization on $K_\Sigma^\perp$ mode by mode in the eigenbasis of $L_\Sigma$. 
In fact, the sign of each eigenvalue determines the choice of boundary conditions: Dirichlet conditions at both ends for the infinitely many saddle modes in $K_>$, and terminal Cauchy conditions for the finitely many unstable modes in $K_<$. These boundary conditions ensure unique solvability of the linear problem and yield weighted Schauder estimates independent of the length of the cylinder (see \cref{lem:elliptic}).

\subsubsection{Reference central curves on \texorpdfstring{$K_\Sigma$}{the kernel}}
In order to construct a solution $(z,v)\in K_\Sigma\oplus K_\Sigma^\perp$ of the system \eqref{eq:system}, we first introduce the family of reference central curves.

The failure of sub-integrability implies the existence of a sequence $\xi_j\to 0$ such that $g(\xi_j)>0$. We choose a sequence of times $T_j\to+\infty$ depending on $\xi_j$, and set $I_j:=[-T_j,0]$ (see \cref{sec:reference-central-curves}).
For each $q$ in the set $\mathcal{Q}_j$ of H\"older curves from $I_j$ to $K_\Sigma$, with uniformly bounded H\"older norm, we define the \emph{reference central curve} $z=z_q$ by 
$$
z'=\chi(z)\Bigl(-\nabla g(z)+|z||\nabla g(z)|q(t)\Bigr)\quad\text{on }I_j=[-T_j,0],\qquad z(0)=\xi_j.
$$ 
The cutoff $\chi$ ensures that all the reference central curves are defined on the common interval $I_j$, while the form of the perturbation ensures its smallness relative to $|\nabla g(z)|$, uniformly in $q\in\mathcal Q_j$. By the length estimate \eqref{eq:length}, every reference curve reaches the same positive energy level $\{g=g_0\}$ at a time $t_q$ while remaining in a small ball on which the cutoff is inactive (see \cref{lem:trovare-endpoint}). 

\subsubsection{The two fixed point arguments}  Since the central and orthogonal equations in \eqref{eq:system} cannot be solved independently, we adopt a strategy based on two fixed point arguments. First, for every fixed $q$, with associated reference central curve $z_q$, we solve the orthogonal equation for $v=v_q$ by a contraction mapping argument. Then, we apply Schauder's fixed point theorem to select $q$ in such a way that the central equation is also satisfied.

Precisely, for each $q\in\mathcal Q_j$, we solve the orthogonal equation in \eqref{eq:system} with $z=z_q$ and the boundary
conditions described above. A contraction argument in the weighted $C^{2,\alpha}$ space with weight 
$\eta:=|z_q|\,|\nabla g(z_q)|$ yields a solution $v_q$ with a uniform bound in this space (see \cref{prop:construction-of-vq}).
The correction $v_q$ produces a central error $E^T_q$ of the same order: to match this error with the perturbation in the reference
equation, we seek $q$ satisfying $E^T_q=|z_q||\nabla g(z_q)|q$. 
Equivalently, this choice of $q$ can be defined as a fixed point of the map $$\mathcal Sq:=\frac{E^T_q}{|z_q||\nabla g(z_q)|}.$$ We prove that $\mathcal{S}$ maps $\mathcal Q_j$ continuously into itself, and apply Schauder's fixed point theorem to obtain $q_j\in\mathcal{Q}_j$ such that $\mathcal{S}q_j=q_j$ (see \cref{lem:schauder-fixed2}). The resulting pair $(z_{q_j},v_{q_j})$ solves the coupled system \eqref{eq:system} on $[t_{q_j},0]$ (see \cref{prop:finite}).

\subsubsection{Conclusion} By translating each arc $z_{q_j}$ restricted to $[t_{q_j},0]$, we obtain a curve $\hat{z}_j=\hat{z}_{q_j}$ starting at the common energy level $\{g=g_0\}$. 
As the lengths of the translated intervals tend to infinity, a compactness argument yields a nontrivial limiting curve $\hat{z}$ defined on $[0,+\infty)$. 
Similarly, we obtain a limiting orthogonal component $\hat v$, and thus a solution $\hat u$ of \eqref{e:evolution-nonlinear-elliptic} on $(0,+\infty)$.
The length estimate \eqref{eq:length}, together with $\xi_j\to0$, ensures that $\hat u$ converges to zero as $t\to+\infty$, while the inequality $|\hat{z}'|\leq C|\hat{z}|^{p-1}$ yields the polynomial lower bound \eqref{eq:intro-lower} (see \cref{prop:ultima}). The results of Choi and Hung \cite{CH-Thom} are used only a posteriori to identify the asymptotic profile of the constructed solution (see \cref{rem:profile}).

The same strategy applies, with minor modifications, to the case $m<0$ (see \cref{remark:m<0}) and to the parabolic equation \eqref{e:evolution-nonlinear-parabolic} (see \cref{section-parabolic}). The parabolic case is simpler: there is no unstable direction in the kernel, so $x$ coincides with the central coordinate $z$. The weighted parabolic estimate of \cref{lem:parabolic} replaces its elliptic counterpart, while the structure of the argument is unchanged.

In both the elliptic and parabolic settings, the failure of sub-integrability is used directly only to choose the terminal points $\xi_j\to0$ with $g(\xi_j)>0$ for the reference central curves. Neither a preferred limiting direction nor the positivity of the leading homogeneous term $g_p$ is needed. All subsequent uses of the hypothesis are consequences of this choice; we refer to \cref{rem:role-hyp} for further details.

\subsection{Structure of the paper} In \cref{sec:prelim}, we introduce the setting, discuss the two linearizations, and derive the central and orthogonal equations. We construct the reference central curves on $K_\Sigma$ in \cref{sec:central-curve} and solve the linear elliptic problem on $K_\Sigma^\perp$ in \cref{sec:elliptic-v}. The two fixed point arguments
in \cref{section:construction} yield solutions on finite cylinders, and in \cref{sec6} we pass to the limit. 
We treat the parabolic case in \cref{section-parabolic}, completing the proofs of \cref{thm:main} and \cref{thm1}. Finally, in \cref{sec:minimal-cones}, we apply our results to minimal cones and prove \cref{thm:intro-segre}.

\subsection{Use of AI tools} We introduced the notion of sub-integrability in the first draft of our companion paper \cite{CT2}, while investigating the uniqueness of blow-ups at certain singular cones of the Alt-Phillips problem. 
The starting point of our construction was inspired by the analysis of slowly converging solutions of Choi and Hung \cite[\S 5]{CH-Thom}, who showed that the central coordinate of a slowly converging solution of the elliptic equation satisfies the finite-dimensional gradient flow
equation for $g$ up to a perturbation  
(see \cite[Proposition 5.1]{CH-Thom}).
During the development of the proof, we used Astra 6 to explore alternative arguments and to simplify several steps.

Astra 6.3 played an essential role in the construction of the two examples of non-integrable minimal cones discussed in \cref{sec:minimal-cones}. We have rewritten the entire proof for the determinantal cone. For the cone in $\R^{21}$, we omit the full proof and
the details of its arithmetic verification. Nevertheless, the argument presented in \cref{subsec:torus-sketch} allows one to reproduce the main steps of the verification that the kernel of this cone is not sub-integrable and that \eqref{eq:ASp} fails.

AI tools were also used for language editing and a final review of the manuscript.
The authors take full responsibility for the content of this paper.

\subsection{Acknowledgements} M.C. is grateful to Andrea Malchiodi for a stimulating discussion on the results of this paper.
M.C. acknowledges support from the European Research Council (ERC) via the project ERC FiRM - {\em Fine structure and regularity of stationary and moving free boundaries} (grant agreement No. 101230705). M.C. and G.T. are members of INdAM-GNAMPA. M.C. and G.T. acknowledge the support from the GNAMPA project E53C25002010001 - {\em Struttura fine e regolarità in problemi variazionali non-lineari}.

    \section{Preliminaries}\label{sec:prelim}
\subsection{Setting and notation}
Let $(\Sigma,g_\Sigma)$ be a closed $n$-dimensional Riemannian manifold without boundary. 
    Let $d\mu$ be a smooth volume form on $\Sigma$ which is mutually absolutely
continuous with respect to the volume form induced by the metric.
    Let $\V=\{\V_\omega\}$ be a smooth vector bundle over $\Sigma$ equipped with a smooth inner product $\langle\cdot,\cdot\rangle$. For $\omega\in\Sigma$, we denote by $\V_\omega$ the fiber over $\omega$. 
    Let $\nabla_\Sigma$ be a connection on $\V$ compatible with $\langle\cdot,\cdot\rangle$. For a section $u$ of $\V$, we set
$|u|^2:=\langle u,u\rangle$.
We denote by $L^2(\Sigma;\V)$ the space of $L^2$ sections of $\V$ with respect to $d\mu$, namely a section $u$ belongs to $L^2(\Sigma;\V)$ if \bea\label{eq:l2norm}\|u\|_{L^2(\Sigma)}^2:=\int_{\Sigma}|u|^2\,d\mu<+\infty.\eea
For an interval $I\subset \R$ and $Q:=I\times \Sigma$, we denote by $L^2(Q;\V)$ the space of square-integrable sections
on $Q=I\times\Sigma$, endowed with the norm
$$\norm{u}{L^2(Q;\V)}^2
:=\int_I\norm{u(t)}{L^2(\Sigma)}^2\,dt.$$ We also denote by $H^1(Q;\V)$ the Sobolev space of sections $u$ such that $u$, $\partial_t u$ and $\nabla_\Sigma u$ belong to $L^2(Q;\V)$, with derivatives understood in the weak sense.

Throughout the paper, we fix $\alpha\in(0,1)$.
We denote by $C^k(\Sigma;\V)$ the space of sections
$u$ of $\V$ whose derivatives
$\nabla_\Sigma^j u$ are continuous for every $j\in\N$ satisfying $0\leq j\leq k$, and by $C^{k,\alpha}(\Sigma;\V)$
the corresponding H\"older space.
We use the H\"older spaces $C^{k,\alpha}(Q;\V)$, involving all derivatives in the variables $(t,\omega)$ up to order $k$.
 For curves $q : I\to X$ with values in a normed space $(X,\|\cdot\|_X)$, we use the notation 
 $$\norm{q}{C^{k,\alpha}(I)} :=  \sum_{j=0}^{k}\sup_{t \in I}\norm{q^{(j)}(t)}{X}  + \sup_{t,s \in I,\, t\not=s}\frac{\norm{q^{(k)}(t)-q^{(k)}(s)}{X}}{\abs{t-s}^{\alpha}},\quad\text{for }k\in\N.$$
For $\tau \in I$ and $R>0$, set
\be\label{eq:IQR}
I(\tau,R):=(\tau-R, \tau+R)\cap I, \qquad
Q(\tau,R):=I(\tau,R)\times \Sigma,
\ee and write $I(\tau):=I(\tau,1)$ and
$Q(\tau):=Q(\tau,1)$.  
For a positive continuous weight $\eta:I\to(0,+\infty)$, we define the weighted $C^{k,\alpha}(Q;\V)$ H\"older norm by 
\begin{equation}\label{eq:wnorm}
\norm{v}{C_\eta^{k,\alpha}(Q)} :=\sup_{\tau\in I}\frac{\norm{v}{C^{k,\alpha}(Q(\tau))}}{\eta(\tau)}.
\end{equation}

\subsection{The equations} 
\label{subsec:equations}

For sections $u\in C^1(\Sigma;\V)$ sufficiently close to zero in $C^1$, we consider the functional
$$
\mathcal F_\Sigma(u):=\int_\Sigma F(\omega,u,\nabla_\Sigma u)\,d\mu ,
$$
where $F$ is a smooth real-valued function defined on an open neighborhood of the zero section in the vector
bundle $\V\oplus(T^*\Sigma\otimes\V)$, whose fiber over $\omega$ is 
$\V_\omega\times(T^*_\omega\Sigma\otimes\V_\omega)$. We write $F=F(\omega,z,p)$ with
$z\in\V_\omega$, $p\in T^*_\omega\Sigma\otimes\V_\omega$, and make the following assumptions:
\begin{enumerate}
\item[(i)] $F$ is real analytic in $(z,p)$ in a small neighborhood of $(0,0)$, uniformly in $\omega$;
\item[(ii)] $F$ satisfies the Legendre-Hadamard condition: there exists $c>0$ such that 
$$
D^2_pF(\omega,0,0)[\eta\otimes\xi,\eta\otimes\xi] \ge c|\eta|^2|\xi|^2\qquad\text{for every }\omega\in\Sigma,\ \eta\in T^*_\omega\Sigma,\ \xi\in\V_\omega.
$$
\end{enumerate}
For small $C^{2,\alpha}$ sections $u$, the negative Euler-Lagrange
operator $\mathcal M_\Sigma(u)\in C^{0,\alpha}(\Sigma;\V)$ is defined by 
\be\label{eq:MS}
\delta \mathcal{F}_\Sigma(u)[\varphi]:= \frac{d}{ds}\Big|_{s=0}\mathcal{F}_\Sigma(u+s\varphi) = -\int_{\Sigma}\langle\mathcal{M}_\Sigma(u),\varphi\rangle\,d\mu
\ee
for every $\varphi \in C^\infty(\Sigma;\V)$. We also assume that $0$ is a critical point, namely $\mathcal{M}_\Sigma(0)=0$. 

Let $D:=(\partial_t , \nabla_\Sigma)$ and write primes for time derivatives. For a fixed $m\not=0$, we study the nonlinear evolution equations 
\begin{align}
u''-mu'+\mathcal{M}_\Sigma(u)&=N_1(u),\qquad
 N_1(u):=a_1 \cdot D u'+a_{2}\,u'+a_{3}\,\mathcal{M}_\Sigma(u),&\label{eq:main}\\
u'-\mathcal{M}_\Sigma(u)&=N_2(u),\qquad
 N_2(u):=b_1\, \mathcal{M}_\Sigma(u),&\label{eq:main-parabolic}
\end{align}
where the coefficients are smooth bundle maps satisfying 
\be\label{eq:coeff}
\begin{aligned}
a_i&=a_i(\omega,u, Du),
& a_i(\omega,0,0)&=0\quad \text{for $i=1,3,$}\\
a_2&=a_2(\omega,u,Du, D^2 u)=c(\omega,u,Du)\cdot D^2u+d(\omega,u,Du),
&\quad d(\omega,0,0)&=0,\\
b_1&=b_1(\omega,u, \nabla_\Sigma u),&b_1(\omega,0,0)&=0
\end{aligned}
\ee
These equations fit into Simon's framework \cite{Simon}. More precisely, we use the structural assumptions of Choi
and Hung, which are slightly more general than those in \cite{Simon2,adamsimon}.
We stress that the affine
dependence of $a_2$ on $D^2u$ keeps \eqref{eq:main} quasilinear and uniformly elliptic for $|u|+|Du|$ sufficiently
small. It also allows us to treat the minimal surface equation near minimal cones with isolated singularities (see
\cite{Simon,adamsimon,CH-Thom}).

In the following, we study classical solutions of \eqref{eq:main} and \eqref{eq:main-parabolic} converging to zero in $C^1$, in the sense of \eqref{eq:u-conv-to-0}.
Elliptic and parabolic regularity then give convergence to zero in $C^k$ for every $k\in\N$. In particular, the convergence hypotheses of \cite[\S2]{CH-Thom} hold.

\subsection{The static linearization}\label{sec:static-lin}
Let $L_\Sigma$ be the linearization of $\mathcal{M}_\Sigma$ at $0$, defined as 
$$
\delta^2 \mathcal{F}_\Sigma(0)[u,v]
=
\frac{\partial^2}{\partial s_1\partial s_2}\Big|_{s_1=s_2=0}\mathcal{F}_\Sigma(s_1u+s_2v) = -\int_{\Sigma}\langle L_\Sigma u,v\rangle\,d\mu.
$$
By symmetry of the second variation and the Legendre-Hadamard condition,
$-L_\Sigma$ is a self-adjoint, strongly elliptic operator of second order with smooth coefficients
on $C^2(\Sigma;\V)$.
The operator $L_\Sigma$ corresponds to the \lq \lq static'' linearized operator, that is, the part of the linearization of \eqref{eq:main} at the zero section that contains no time derivatives. We can write  
\be\label{e:quasilinear}
\mathcal{M}_\Sigma (u) = L_\Sigma u + \sum_{k=0}^2 c_k(\omega,u,\nabla_\Sigma u)\cdot \nabla_\Sigma^k u\,,
\ee
where the coefficients $c_k = c_k(\omega,u,\nabla_\Sigma u)$ are smooth and satisfy $c_k(\omega,0,0)= 0$ for $k=0,1,2$ (see \cite[\S 2]{CH-Thom}).

By self-adjointness, ellipticity, and compactness of $\Sigma$, the eigenvalues of $-L_\Sigma$ form a sequence 
$\lambda_1\leq \ldots\leq\lambda_i\leq \ldots $, counted with multiplicity, such that 
\be\label{eq:spec}
-L_\Sigma\varphi_{i}=\lambda_{i}\varphi_{i},\qquad \lambda_{i}\to+\infty,
\ee
where $\{\varphi_{i}\}_i$ is an $L^{2}$-orthonormal basis of smooth eigenfunctions. Thus $L^2(\Sigma;\V)=K_\Sigma \oplus K_\Sigma^\perp$, where
$$
K_\Sigma :=\ker L_\Sigma,\qquad \text{with} \qquad N:=\text{dim}\,K_\Sigma<+\infty,
$$
and $K_\Sigma^\perp$ is the orthogonal complement of $K_\Sigma$ with respect to the $L^2$ inner product. We further decompose  $K_\Sigma^\perp= K_< \oplus K_>$ where
$$K_< :=\text{span}\{\varphi_{i}:\lambda_{i}<0\},\qquad K_> :=\overline{\text{span}}\{\varphi_{i}:\lambda_{i}>0\}.$$
By \eqref{eq:spec}, since the number of negative eigenvalues is finite, we infer that $K_<$ is finite dimensional. Let $\Pi^T$, $\Pi^\perp$, and $\Pi_{\gtrless}$ denote the orthogonal projections onto $K_\Sigma$, $K_\Sigma^{\perp}$, and $K_{\gtrless}$, respectively.
We observe that, since both $K_\Sigma, K_<$ are finite dimensional, both $\Pi^T, \Pi_<$ have finite rank and smooth range. Then, being $\Pi_{>} =\mathrm{Id}-\Pi_{<}-\Pi^T$, all these projections are bounded
in the H\"older norms used below, with bounds independent of the time interval.

Given $v \in K_\Sigma^\perp$ we often write $v_{\gtrless}:=\Pi_{\gtrless} v$. We denote by $\sigma:=\sigma(-L_\Sigma)$, $\sigma_<:=\sigma_<(-L_\Sigma)$, and $\sigma_>:=\sigma_>(-L_\Sigma)$ the spectrum of $-L_\Sigma$, the finite set of negative eigenvalues, and the set of the positive ones, respectively.  
\subsection{The Lyapunov-Schmidt reduction}
Let $\Phi_1,\dots,\Phi_N$ be an orthonormal basis of $K_\Sigma$. We identify $K_\Sigma$ with vectors of $\R^{N}$ via the following identification 
\bea\label{eq:identification}
x=(x_1,\dots,x_N) \in \R^N\,\, \longmapsto \,\,\Phi = \sum_{i=1}^N x_i \Phi_i \in K_\Sigma.
\eea 
The Euclidean norm $|x|$ agrees with the $L^{2}$-norm of the associated element $\Phi \in K_\Sigma$. Balls in $K_\Sigma$ are understood in this norm. 

The analytic implicit function theorem gives the following static Lyapunov-Schmidt reduction as in \cite[\S1]{adamsimon} or \cite[Proposition 2.1]{CH-Thom}. 

\begin{proposition}[Lyapunov-Schmidt reduction]\label[proposition]{lemma:Lyapunov-Schmidt} 
There exist $\rho_{LS}>0$ and a map $$H:K_\Sigma\cap B_{\rho_{LS}} \to K^\perp_\Sigma\cap C^{\infty}(\Sigma;\V)$$ 
which is analytic with values in $C^{k,\alpha}(\Sigma;\V)$ for every $k\ge2$ and satisfies $H(0)=0$, $D H(0)=0$, and     \be\label{eq:conditions-perp-tang}
			\begin{cases}
			    \Pi^\perp\big(\mathcal{M}_\Sigma(x+H(x))\big)=0,\\
                \Pi^{T}\big(\mathcal{M}_\Sigma(x+H(x))\big)=-\nabla f(x),
			\end{cases}\quad\text{for every } x\in K_\Sigma\cap B_{\rho_{LS}},
            \ee where $f:K_\Sigma\cap B_{\rho_{LS}}\to\R$ is the reduced functional $f(x):=\mathcal{F}_\Sigma(x+H(x))$. In particular, 
\be\label{e:eq:LS-manifold}
\mathcal{N}_{\mathrm{LS}} := \{x + H(x) : x \in K_\Sigma\cap B_{\rho_{LS}} \}
\ee
            is an $N$-dimensional real analytic manifold. 
		\end{proposition}
Throughout the paper we call $H$ and $\mathcal{N}_{\text{LS}}$ the Lyapunov-Schmidt map and the Lyapunov-Schmidt manifold, respectively. Since $f$ is real analytic and
$|\nabla f(0)|=|\nabla^2 f(0)|=0$, after decreasing $\rho_{LS}$ if necessary, we have
$$
\text{either}\qquad f(x)\equiv f(0)\qquad \text{or}\qquad
f(x)=f(0)+\sum_{j\ge p}f_j(x),\quad \text{for every } x \in K_\Sigma \cap B_{\rho_{LS}}, 
$$
where each $f_j$ is a $j$-homogeneous polynomial and $f_p\not\equiv0$ for some $p\geq 3$. 
We define the normalized reduced functional by
\be\label{eq:def-g}
g(x):=\frac{1}{m}\left(f(x)-f(0)\right) = \frac{1}{m} \left(\mathcal{F}_\Sigma(x+H(x))-\mathcal{F}_\Sigma(0)\right), 
\ee
where $m\not=0$ is the constant appearing in the elliptic equation \eqref{eq:main}, while we set $m=1$ in the parabolic case \eqref{eq:main-parabolic}.
Note that $g$ is real analytic with $g(0)=|\nabla g(0)|=|\nabla^2 g(0)|=0$, and
\be\label{eq:mnablag}
\mathcal{M}_\Sigma(x+H(x))=-m\nabla g(x)\in K_\Sigma.
\ee
In particular, either $g\equiv0$ on $K_\Sigma \cap B_{\rho_{LS}}$ or there exists $p\geq 3$ such that
\be\label{eq:expansion}
g(x)= \sum_{j\ge p}g_{j}(x),\quad
|{\nabla g(x)}|\leq C |x|^{p-1},\quad |{\nabla^{2}g(x)}|\leq C|x|^{p-2},\quad \text{for every }x\in K_\Sigma\cap B_{\rho_{LS}},
\ee
where each $g_j$ is a $j$-homogeneous polynomial and $g_p\not\equiv 0$. 
 
Since $H(0)=0$ and $DH(0)=0$, the analyticity of $H$ gives, for each $k\in\N$, a constant $C_k>0$ such that
\be\label{eq:estimatesH}
            \begin{aligned}
            \norm{H(x)}{C^{k,\alpha}(\Sigma)}&\leq C_{k}\abs x^{2},\\
            \norm{DH(x)[h_1]}{C^{k,\alpha}(\Sigma)}&\leq C_{k}\abs x
            |h_1|,\\
            \norm{D^2H(x)[h_1,h_2]}{C^{k,\alpha}(\Sigma)}&\leq C_{k}
            |h_1||h_2|
            \end{aligned}\ee
            for every $x\in K_\Sigma\cap B_{\rho_{LS}}$ and $h_1,h_2 \in K_\Sigma$.

\subsection{Integrability and sub-integrability} 
We recall the following integrability condition from \cite{adamsimon}.
\begin{definition}
    We say that $K_\Sigma$ is integrable if, for every $v\in {K}_\Sigma$, there exists a one-parameter family $\{u_s\}_{s\in(0,1)}\subset C^2(\Sigma;\V)$ such that
    $$
    u_s\to0\text{ in }C^2(\Sigma;\V),\qquad \mathcal{M}_\Sigma(u_s)=0\qquad\text{and}\qquad\lim_{s\to0}\frac{u_s}{s}=v\text{ in }L^2(\Sigma;\V).
    $$
\end{definition}
Equivalently (see \cite[Lemma 1]{adamsimon}), we say that $K_\Sigma$ is integrable if the normalized reduced functional $g$ defined in \eqref{eq:def-g} satisfies $g\equiv 0$ in a neighborhood of the origin.

We introduce the notion of sub-integrability.
    \begin{definition}
         We say that $K_\Sigma$ is sub-integrable if the normalized reduced functional $g$ defined in \eqref{eq:def-g} satisfies $g\leq 0$ in a neighborhood of the origin.
    \end{definition}
   The following consequence of \cite{CH-Thom} explains the dynamical significance of this weaker condition in terms of fast convergence.
   \begin{proposition}\label[proposition]{prop:sub-implica-exp}
       Assume that $K_\Sigma$ is sub-integrable and let $u$ be a solution of \eqref{eq:main} or \eqref{eq:main-parabolic} converging to zero at infinity, in the sense of \eqref{eq:u-conv-to-0}.  
       Then $u$ converges exponentially to zero: there exist $\delta>0$ and $C>0$ such that $$\|u(t)\|_{L^2(\Sigma)}\le Ce^{-\delta t}\qquad \text{for every sufficiently large $t\ge0$.}$$
   \end{proposition}
   \begin{proof}
       Suppose by contradiction that $u$ does not decay exponentially. If $g\equiv0$, this contradicts the classical result for integrable kernels (see \cite{adamsimon} or \cite{CH-Thom}). Otherwise, setting 
    $x(t):=\Pi^T u(t)$, we define
    $$
    z(t):=
    \begin{cases}
        x(t)-\frac1m x'(t) & \text{in the elliptic case \eqref{eq:main}},\\
        x(t) & \text{in the parabolic case \eqref{eq:main-parabolic}}.
    \end{cases}
    $$ By \cite[Propositions 5.1 and 6.1]{CH-Thom}, $z$ satisfies assumptions A1-A2 of \cite[\S7]{CH-Thom}. Hence $g(z(t))>0$ for all sufficiently large $t$ by \cite[Lemma 7.10]{CH-Thom}. Since $z(t)\to 0$ as $t\to+\infty$, this contradicts the sub-integrability of $K_\Sigma$.
   \end{proof}

      As a consequence of the previous result, to prove \cref{thm:main}, it therefore remains to construct a slowly converging solution whenever $K_\Sigma$ is not
 sub-integrable.

\begin{remark}
 We first treat the construction of a slowly converging solution to the elliptic equation \eqref{eq:main} with $m>0$. The modifications for $m<0$ and for the parabolic
  equation \eqref{eq:main-parabolic} are described in \cref{remark:m<0} and \cref{section-parabolic}, respectively.
 \end{remark}
\subsection{The dynamic linearization}\label{sec:dyn-lin}
The linearization of \eqref{eq:main} at the zero section is
\be\label{eq:lin-dyn}
\phi''-m \phi' + L_\Sigma \phi = 0.
\ee
We now discuss how the spectral decomposition of the static operator $L_\Sigma$ relates to the dynamics of the linearized evolution equation. For simplicity, we assume that $m>0$. 
The projections of \eqref{eq:lin-dyn} onto $K_\Sigma$ and $K_\Sigma^\perp$ satisfy the system
\bea
\begin{pmatrix}\Pi^T \phi\\\Pi^T \phi'\end{pmatrix}'=\begin{pmatrix}0&\mathrm{Id}\\0&m\,\mathrm{Id}\end{pmatrix}
\begin{pmatrix}\Pi^T \phi\\\Pi^T \phi'\end{pmatrix},
\qquad
\begin{pmatrix}\Pi^\perp \phi\\ \Pi^\perp \phi'\end{pmatrix}'=\begin{pmatrix}0&\mathrm{Id}\\-L_\Sigma&m\,\mathrm{Id}\end{pmatrix}
\begin{pmatrix}\Pi^\perp \phi\\ \Pi^\perp \phi' \end{pmatrix}.
\eea
On each kernel mode, the first system has eigenvalues $0$ and $m$ with eigenvectors $(1,0)$ and $(1,m)$, respectively. This motivates the coordinates $z, \overline{z} \in \R^N$ defined by 
$$
(\Pi^T \phi,\Pi^T \phi') = z (1,0) - \overline{z} (1,m),\quad \text{namely }\quad z:= \Pi^T\left(\phi - \frac{1}{m}\phi'\right),\ \overline{z}:= - \frac{1}{m}\Pi^T \phi'.
$$
From a dynamical point of view, the variable $z \in \R^N$ parametrizes the central directions of the system, whereas $\overline{z} \in \R^N$ corresponds to the unstable directions.

On the other hand, given $\lambda \in \sigma \setminus \{0\}$, the characteristic roots of the corresponding block of the second system are 
$$
\Gamma^{\pm}=\Gamma^{\pm}(\lambda) := \frac{m}{2}\pm \sqrt{\frac{m^2}{4}+\lambda},\quad \text{such that }\,\Gamma^+ \Gamma^- = -\lambda,\ \Gamma^+ + \Gamma^- = m.
$$
Indeed, solutions 
$\phi$ of \eqref{eq:lin-dyn} satisfying
$\phi(t)\in K_\Sigma^\perp$ for every $t\in[-T,0]$ are of the form $\phi = \sum_{\lambda_i\not=0}y_i(t)\varphi_i$, where $\varphi_i$ are normalized eigenfunctions of $-L_\Sigma$ corresponding to the eigenvalues $\lambda_i\not=0$, and $y_i(t)$ satisfies $y''_i -my'_i -\lambda_i y_i = 0.$

The sign of $\lambda_i$ determines the dynamical behavior of the corresponding modes and motivates the choice of boundary conditions for the associated inhomogeneous equation
\be\label{e:kill-them-all}
y_i''-my_i'-\lambda_i y_i=F_i
\quad \text{in } [-T,0].
\ee
More precisely, we choose the boundary conditions so as to 
ensure unique solvability with estimates uniform with respect to $T$. We distinguish two cases.
\begin{itemize}
    \item[(i)] If $\lambda_i<0$ (i.e., $\varphi_i \in K_<$), then $\mathrm{Re}\, \Gamma^\pm(\lambda_i)>0$, since $m>0$. Thus all the corresponding modes are  unstable and decay backward 
    in time. It is therefore natural to impose the terminal 
    Cauchy conditions
    $$
    y_i(0)=y_i'(0)=0.
    $$
    This choice also avoids possible resonances: indeed, 
    if $\lambda_i+m^2/4<0$, the characteristic roots are 
    complex and the homogeneous Dirichlet problem admits 
    nontrivial solutions for a discrete set of values of $T$. 
    \item[(ii)] If $\lambda_i >0$ (i.e., $\varphi_i \in K_>$), then $\Gamma^-(\lambda_i) < 0  < \Gamma^+(\lambda_i)$, 
    so the dynamics is of saddle type, with stable exponent $\Gamma^-$ and unstable exponent $\Gamma^+$. In this case, imposing terminal Cauchy conditions would in general lead to exponential growth of the solution backward in time. We therefore impose the homogeneous Dirichlet conditions 
    $$
    y_i(0)=y_i(-T)=0,
    $$ 
    which allow uniform control of both the stable and unstable modes with respect to $T$.
    
\end{itemize}
In either case, the only solution of \eqref{e:kill-them-all} with $F_i=0$ and the prescribed boundary conditions is
the trivial one.
\subsection{The decomposed equation}\label{sec:decomposed}
Let $u$ be a solution of \eqref{eq:main} sufficiently close to zero in $C^1$. Using the notation introduced above, we can write the solution $u$ in terms of its deviation from the Lyapunov-Schmidt manifold $\mathcal{N}_{\text{LS}}$  defined in \eqref{e:eq:LS-manifold}. Precisely, let $H: K_\Sigma \cap B_{\rho_{LS}} \to K_\Sigma^\perp$ be the Lyapunov-Schmidt map defined in \cref{lemma:Lyapunov-Schmidt}, then
$$
u = x + H(x) + v
$$
where
\be\label{eq:recalling-decomp}
x:= \Pi^T u \in K_\Sigma \cap B_{\rho_{LS}} \qquad \text{and}\qquad v:= u - (x + H(x))\in K_\Sigma^\perp.
\ee
Equivalently, $v=\Pi^\perp u - H(x)$.  
Following the dynamic decomposition discussed above, we introduce the central coordinate $z\in K_\Sigma$ associated with $u$ by 
    $$
    z:=\Pi^T\left(u - \frac{1}{m}u'\right) = x - \frac{1}{m}x'.
    $$
In the following lemma we recover $x$ from the central direction $z$ by solving the corresponding ODE.
In the case $m>0$ we solve this equation backward
in time, imposing the terminal condition $x(0)=z(0)$. 
The following formulas transfer estimates for $z$ and $z'$ to $x$ and $x'$.
\begin{lemma}\label[lemma]{lem:average}
Let $z\in C^{0}([-S,0];\R^N)$, with $z(0)=a$, for some $S>0$ and $a\in\R^N$. Then, the unique solution of
$$
x'-mx=-mz,\qquad
x(0)=a
$$
is
\be\label{eq:expresion-x-from-z}
x(t):=e^{mt}a+m\int_{t}^{0}e^{m(t-s)}z(s)\,ds.
\ee
Moreover, if $z$ is of class $C^{1}$, we have
\be\label{eq:xprime}
x'(t)=m\int_{t}^{0}e^{m(t-s)}z'(s)\,ds,\qquad x'(0)=0,\qquad x''=mx'-mz' .
\ee
\end{lemma}

\begin{proof}
The proof of \eqref{eq:expresion-x-from-z} follows by multiplying the ODE by $e^{-mt}$ and integrating from $t$ to $0$. Then,  differentiating we obtain
$$x'(t)=me^{mt}a+m^2e^{mt}\int_t^0e^{-ms}z(s)\,ds-mz(t).$$
Integrating by parts in the last integral and using that $z(0)=a$, we obtain \eqref{eq:xprime}.
\end{proof}
Before rewriting the nonlinear equation \eqref{eq:main} in the variables $(z,v)$, we write $N_1(u)=\hat{N}_1(u,u')$, where 
\be\label{e:hat-N}
\hat{N}_1(u,w):=a_{1}(\omega,u,Du)\cdot Dw +a_{2}(\omega,u,Du,D^2u)\,w + a_{3}(\omega,u,Du)\,\mathcal{M}_\Sigma(u).
\ee
Differentiating the decomposition \eqref{eq:recalling-decomp} gives
$$u'=x'+DH(x)[x']+v'\quad\text{and}\quad u''=x''+D^2H(x)[x',x']+DH(x)[x'']+v''.$$
Then, by projecting the equation
\bea\label{e:equation-Nhat}
u'' - mu' + \mathcal{M}_\Sigma (u) = \hat{N}_1(u,u')
\eea
onto $K_\Sigma$ and $K_\Sigma^\perp$ (see \eqref{e:hat-N} for the definition of $\hat{N}_1$), we get
\be\label{e:twoeq}
\begin{cases}
    x''-mx'+ \Pi^T (\mathcal{M}_\Sigma (x+H(x)+v)) =\Pi^T\hat{N}_1(u,u'),\\
    v'' - m v' + D^2H(x) [x', x'] + DH(x)[x''-m x']+ \Pi^\perp (\mathcal{M}_\Sigma(x+H(x)+v)) = \Pi^\perp \hat{N}_1(u,u'),
\end{cases}
\ee
in a neighborhood of the zero section. We define
\be\label{e:remainder-M}
R(x,v):=\mathcal{M}_\Sigma(x+H(x)+v)-\mathcal{M}_\Sigma(x+H(x)) - L_\Sigma v,\qquad x \in K_\Sigma,\ v \in K_\Sigma^\perp,
\ee
so that, by \eqref{eq:mnablag},
\be\label{e:expansion-M}
\begin{aligned}
\mathcal{M}_\Sigma (x+H(x)+v) &= \mathcal{M}_\Sigma(x+H(x)) + L_\Sigma v  + R(x,v) \\
&= - m\nabla g(x) + L_\Sigma v  + R(x,v),
\end{aligned}
\ee
where $\nabla g(x) \in K_\Sigma$ and $L_\Sigma v \in K_\Sigma^\perp.$ We now split the equation, according to the dynamic linearization, into a perturbed gradient flow on $K_\Sigma$ and a linear elliptic problem on the cylinder $Q:=I\times \Sigma$ for the orthogonal component.
The resulting error terms are controlled using two quantities:
\begin{enumerate}[(i)]
\item[(i)] $r(t):=|z(t)|$, which measures the size of the central coordinate;\label{size1}
\item[(ii)] $A(t):=|\nabla g(z(t))|$, which measures the size of the gradient of the reduced functional.\label{size2}
\end{enumerate}

\subsubsection{The central equation} By projecting \eqref{e:expansion-M} on $K_\Sigma$ and using $\nabla g(x) \in K_\Sigma$, we get
$$
\Pi^T (\mathcal{M}_\Sigma (x+H(x)+v)) = -m\nabla g(x) +  
 \Pi^T R(x,v).
$$
Then, substituting $x''- mx'=-m z'$ into the first equation of \eqref{e:twoeq}, we obtain a perturbed gradient flow
\be\label{e:proto-z}
z' + \nabla g(z) = E^T(z,v)\quad \text{on }I,
\ee
where the error term $E^T(z,v)$ is defined as
$$
E^T(z,v):= \frac{1}{m}\Pi^T\left( R(x,v) -  \hat{N}_1(x+H(x)+v,u')\right) + \nabla g(z)-\nabla g(x).
$$
Notice that, with the terminal condition $x(0)=z(0)$ fixed, $x$ is fully determined by $z$, and so we can omit the dependence of $E^T$ on $x$.
In \cref{sec:central-curve} we study perturbed gradient flows of the form \eqref{e:proto-z}, with a prescribed bound on the relative error.
\subsubsection{The orthogonal problem}
Projecting \eqref{e:expansion-M} onto $K_\Sigma^\perp$ and using $L_\Sigma v \in K_\Sigma^\perp$, gives
$$
\Pi^\perp (\mathcal{M}_\Sigma (x+H(x)+v)) = L_\Sigma v  + \Pi^\perp R(x,v). 
$$
Thus, by direct substitution, we infer that the second equation of \eqref{e:twoeq} becomes
\be\label{e:proto-v}
v''-mv' + L_\Sigma v = E^\perp(z,v)\quad \text{on }Q:=I\times \Sigma,
\ee
where the error term $E^\perp(z,v)$ is defined as
$$
E^\perp(z,v) := \Pi^\perp\left( \hat{N}_1(x+H(x)+v,u') - R(x,v)\right) - D^2H(x) [x', x'] +m DH(x) [z'].
$$ 
As for $E^T$, the dependence of $E^\perp$ on $x$ is omitted.
In \cref{sec:elliptic-v} we establish estimates for the linear elliptic problem associated with \eqref{e:proto-v}.

\section{Reference central curves on \texorpdfstring{$K_\Sigma$}{KSigma}}
\label{sec:central-curve}
In this section, we construct reference central curves on $K_\Sigma$ as perturbations of the gradient flow of the reduced functional $g$. The analyticity of $g$ allows us to control their length and, ultimately, the solution of the equation on $K_\Sigma^\perp$.
The main tool is the \L ojasiewicz inequality, which is recalled below.

\begin{lemma}[\L ojasiewicz inequality]\label[lemma]{lemma:loj}
    Let $g$ be the normalized reduced functional in \eqref{eq:def-g}. There exist $\theta\in(0,\frac12)$, $\rho_L>0$, $c_L>0$ such that
    \be\label{eq:Loj}
\abs{\nabla g(x)} \geq c_{L}\abs{g(x)}^{1-\theta}\qquad \text{for every }x\in B_{\rho_L}.
\ee
\end{lemma}
\begin{proof}
    Since $g$ is real analytic and $g(0)=0$, the \L ojasiewicz inequality \cite{lojasiewicz} gives \eqref{eq:Loj} for some $\theta\in(0,\frac12]$, $\rho_L>0$, and $c_L>0$. If $g$ vanishes identically near the origin, any
  $\theta\in(0,\frac12)$ works. Otherwise, since the first nontrivial term in the expansion in \eqref{eq:expansion} is of order $p\geq 3$, necessarily 
$\theta\le \frac1p<\frac12$, concluding the proof.
\end{proof}
By applying the \L ojasiewicz inequality in \eqref{eq:Loj}, it is possible to deduce the following length estimate for every central curve with sufficiently small relative error.

\begin{corollary}\label[corollary]{lem:length}
Let $g$ be the normalized reduced functional in \eqref{eq:def-g}, let $\theta, \rho_L, c_L$ be as in \cref{lemma:loj} and let $z\in C^1([a,b];K_\Sigma\cap B_{\rho_{L}})$ satisfy
$$
z'(t) + \nabla g(z(t)) = E(t),\qquad\text{where}\qquad |E(t)|\leq\frac12A(t),\quad A(t):=|\nabla g(z(t))|.
$$
Then
\be\label{eq:energy}
-(g(z(t)))'\geq\frac12A(t)^{2},\qquad |z'(t)|\leq\frac32A(t),\ee
and, if $g(z(t))>0$ for every $t\in [a,b]$, then 
\be\label{eq:length}
\int_{a}^{b}|z'(t)|\,dt \leq \frac{3}{c_{L}\theta}\Big(g(z(a))^{\theta}-g(z(b))^{\theta}\Big).
\ee
\end{corollary}

\begin{proof}
The equation gives \eqref{eq:energy} directly, indeed, 
$$-(g(z(t)))'= |\nabla g(z(t))|^{2}-\nabla g(z(t))\cdot E(t)\ge\frac12 A(t)^{2}\quad \text{and}\quad\abs{z'(t)}\leq A(t)+|E(t)|\leq\frac32A(t).
$$
On the other hand, by \eqref{eq:energy} and \eqref{eq:Loj}, 
$$
|z'(t)|\leq \frac32 A(t) \leq \frac{3}{2 c_L} A(t)^2 |g(z(t))|^{-(1-\theta)} \leq - \frac{3}{c_L}|g(z(t))|^{-(1-\theta)} (g(z(t)))'.
$$
 Integrating over $[a,b]$ yields the length estimate \eqref{eq:length}. 
\end{proof}
The estimate in \cref{lem:length} has two distinct uses: in \cref{lem:trovare-endpoint} it prevents a central curve from
leaving a ball before reaching a prescribed energy level of $g$, while in Step 3 of the proof of \cref{prop:ultima}
 it forces the limiting curve to converge to the prescribed endpoint $0$.

\subsection{The reference central curves}\label{sec:reference-central-curves} 
The construction of the central curve is a key part of our argument. We consider the elliptic equation \eqref{eq:main} and assume that $K_\Sigma$ is not sub-integrable, i.e., that \eqref{eq:intro-hyp} holds. For the sake of clarity, we fix the following parameters and notation. Let 
\begin{enumerate}[(1)]
    \item $m>0$ and $\theta$, $\rho_L$, $c_L$ be the constants associated to the \L ojasiewicz inequality in \cref{lemma:loj}.\label{assumption-1}
    \item $\Lambda>0$ be a constant to be fixed large enough (see \cref{lem:schauder-fixed2} below for the precise choice of $\Lambda$), and let $\rho\in(0,\rho_0)$ be chosen sufficiently small, in particular so that 
\be\label{eq:rho}
\Lambda\rho\leq \frac14,
\ee
where $\rho_0>0$ is a small constant to be chosen later.
\label{assumption-2}
\item $g_0>0$ be a constant, which will be an energy level of $g$, satisfying \be\label{eq:e0}
 \frac{3}{c_{L}\theta} g_0^{\theta}<\rho/4.
\ee\label{assumption-3}
\item $\{\xi_j\}\subset B_{\rho/4}$ be a sequence of points such that $\xi_j\to 0$ and $0< g_j := g(\xi_j) <g_0$; the existence of such a sequence follows from the failure of sub-integrability in \eqref{eq:intro-hyp}. \label{assumption:xi_j}
\item $\chi \in C^\infty_c(B_{2\rho})$ be a cutoff function of the form $\chi(x)=\chi_0(x/\rho)$, where
$\chi_0\in C^\infty_c(B_2)$ is fixed, with $0\leq\chi_0\leq 1$ and $\chi_0=1$ in $B_1$; in particular, $0\leq\chi\leq 1$, $\chi=1$ in $B_\rho$, and $|\nabla\chi|\leq C/\rho$, where $C$ depends only on $\chi_0$.\label{ass5}

\item $I_j:=[-T_j,0]$ be the domain of the central curve, where \be\label{eq:Sj}
T_{j}:=4+\frac{2 g_{0}}{c_{L}^{2}g_{j}^{2(1-\theta)}},\quad\text{and let}\quad
\mathcal{Q}_{j}:=\left\{q\in C^{0,\alpha}(I_{j};K_\Sigma):\ \norm{q}{C^{0,\alpha}(I_{j})}\leq\Lambda\right\}.
\ee\label{assumption-6}
\end{enumerate}
Throughout the paper, we may decrease $\rho$ whenever necessary, without changing notation. All smallness requirements on $\rho$ are imposed before choosing $g_0$, $\{\xi_j\}$, $\chi$ and $T_j$ depending on $\rho$.
See \cref{rem:order} for a precise discussion of the order of these choices in the final construction.

\begin{remark}[The role of non-sub-integrability]
The only direct use of \eqref{eq:intro-hyp} in the construction is the choice of the endpoints $\xi_j$ in item \ref{assumption:xi_j}. This hypothesis supplies $g_j>0$ and the energy monotonicity then propagates this sign to the entire central curve. See also \cref{rem:role-hyp} for a final detailed discussion.
\end{remark}

\begin{definition}[Universal constants]\label[definition]{remark:universal}
    Throughout the paper, a constant $C>0$ is called universal if it depends only on the fixed geometric data $(\Sigma,g_\Sigma)$, the vector bundle $\V$, the inner product $\langle\cdot,\cdot\rangle$, the connection $\nabla_\Sigma$, the volume form $d\mu$, the functional $\mathcal F_\Sigma$, the constant $m$, the coefficients $a_1,a_2,a_3,b_1$, the exponent $\alpha$ and the cutoff $\chi_0$. 
    
      In particular, it is independent of $j,T_j,\Lambda,g_0,\rho,\rho_0$, the choice of the sequence $\{\xi_j\}$, the perturbation $q\in\mathcal{Q}_j$, and the center $\tau\in I_j$ of each local interval $I_j(\tau)$. 
\end{definition}

Under assumptions \ref{assumption-1}-\ref{assumption-6}, for every $q\in\mathcal{Q}_{j}$ we define the \emph{reference central curve} $z=z_{q}: I_j \to K_\Sigma$ as the solution of the ODE
\be\label{eq:zODE}
z'(t)=\chi(z(t))\Bigl(-\nabla g(z(t))+ |z(t)| |\nabla g(z(t))|\,q(t)\Bigr)\quad \text{in }I_j,\qquad z(0)=\xi_j.
\ee
After extension by zero outside $B_{2\rho}$, the vector field is bounded and globally Lipschitz in the spatial variable, uniformly in time for each fixed $q$. Hence \eqref{eq:zODE} has a unique solution on $I_j$ by the Cauchy-Lipschitz theorem.

\begin{lemma}\label[lemma]{lem:trovare-endpoint}
Under assumptions \ref{assumption-1}-\ref{assumption-6}, let $z=z_q: I_j \to K_\Sigma$ be a reference central curve for some $q \in \mathcal{Q}_j$.
Then
\be\label{eq:rcompreso}
r(t):=|z(t)| \in (0,2\rho)\quad \text{for every }t \in I_j,
\ee
and there exists a time $t_q \in (-T_j+4,0) \subset I_j$ such that \be\label{eq:eq45}g(z(t_q))=g_0\qquad\text{and}\qquad
r(t)< \frac{\rho}{2}\quad \text{for every } t \in [t_q,0].
\ee
In particular, $\chi(z(t)) = 1$ for every $t \in [t_q,0]$.
 \end{lemma}
 \begin{proof}
 First, we show \eqref{eq:rcompreso}, namely $0<r<2\rho$ on $I_j$. Since $\mathrm{supp}\chi \subset {B_{2\rho}}$, 
 every point outside $B_{2\rho}$ is an equilibrium of the extended equation. As $z(0)=\xi_j\in B_{\rho/4}$, uniqueness prevents $z$ from reaching $\partial B_{2\rho}$ in finite time. Thus $r<2\rho$ on $I_j$.

 On the other hand, by \eqref{eq:rho}, $r(t)|q(t)|\le 2\rho\Lambda\le 1/2$ for every $t \in I_j$. Writing $A(t):=|\nabla g(z(t))|$, we infer that the energy along the curve satisfies 
\bea
(g\circ z)' = \chi(z)\Big(-|\nabla g(z)|^2+ |z| |\nabla g(z)|(q\cdot \nabla g(z))\Big)\leq -\frac12 \chi(z) A^2 \leq 0\qquad\text{on }I_{j}.
\eea
Hence \be\label{eq:gpositive}g(z(t))\geq g(z(0)) = g_j>0\quad\text{for every }t \in I_{j},\ee and consequently $r(t)>0$ for $t \in I_j$, since $g(0)=0$. 
This concludes the proof of \eqref{eq:rcompreso}.

In order to prove \eqref{eq:eq45}, we show that the curve $z$ reaches either the level set
$\{g=g_0\}$ or
  $\partial B_\rho$ at some time in $(-T_j+4,0)$. 
  Notice that neither set is reached at $t=0$, since $z(0)=\xi_j\in B_{\rho/4}$ and $g(z(0))=g_j<g_0$.
We claim that if it does not reach $\partial B_\rho$ in this interval, then it must reach the level set $\{g=g_0\}$.
In this case, $\chi(z)=1$ on $(-T_j+4,0)$, and so
\be\label{eq:equationE}
z'(t)+\nabla g(z(t)) = E(t),\quad \text{where}\quad E(t):=  r(t)A(t)q(t),\ee for every $t$ in this interval. 
By choosing $2\rho<\rho_L$, the \L ojasiewicz inequality \eqref{eq:Loj} gives
\be\label{eq:ineq-lojA}
A(t)\ge c_Lg(z(t))^{1-\theta}\qquad \text{for every }t \in I_j.
\ee
Therefore, since $|E(t)|\leq \rho A(t)\Lambda \leq A(t)/4$, by \eqref{eq:energy} we infer that, for $t\in (-T_j+4,0)$,
\be\label{e:byinte}
-(g(z(t)))' \geq \frac12 A(t)^2 \geq \frac12 c_L^2 g(z(t))^{2(1-\theta)}\geq \frac12 c_L^2 g_j^{2(1-\theta)},
\ee
where in the last inequality we used \eqref{eq:gpositive}.
By integrating \eqref{e:byinte} on $(-T_j+4,0)$ and using the definition of $T_j$ in \eqref{eq:Sj}, we get
$$
g(z(-T_j+4)) \geq g(z(0))-\frac12 c_L^2 g_j^{2(1-\theta)} (-T_j+4) = g_j +g_0>g_0 .
$$
Since $g(z(0))=g_j<g_0$, by continuity the curve must
reach the level set $\{g=g_0\}$ at some time
in the interval, as claimed.

Let $t_q \in (-T_j+4,0)$ be the first time, going backward from $0$, at which the curve $z$ reaches either the level set $\{g=g_0\}$ or $\partial B_{\rho}$. Then, $g(z(t))\leq g_0$ and $r(t)\leq\rho$ for $t\in[t_q,0]$. In particular, $\chi(z)=1$, and so $z$ solves \eqref{eq:equationE} on $[t_q,0]$. Since $|E(t)|\le A(t)/4$ on $[t_q,0]$, by \eqref{eq:gpositive}, we can apply the length estimate \eqref{eq:length} on $[t,0]$ and use \eqref{eq:e0} to obtain
$$
|z(t)-\xi_j|\leq  \frac{3}{c_{L}\theta}\left(g(z(t))^{\theta}-g_{j}^{\theta}\right)\leq  \frac{3}{c_{L}\theta}g_{0}^{\theta}<\rho/4 \qquad \text{for every }t \in [t_q,0].
$$ 
Since $z(0)=\xi_j \in B_{\rho/4}$, it follows that $r(t)=|z(t)|<\rho/2$ on $[t_q,0]$, and so $\partial B_{\rho}$ is not reached first. Thus $z(t_q)$ must lie on $\{g=g_0\}$, concluding the proof of \eqref{eq:eq45}.
\end{proof}

\begin{remark}\label[remark]{rem:Arpositive}
 For every reference central curve $z=z_q:I_j\to K_\Sigma$ with  $q\in\mathcal{Q}_j$, we have that \bea\label{eq:remARpositive}r(t):=|z(t)|>0 \quad\text{and}\quad A(t):=|\nabla g(z(t))|>0\quad\text{for every }t\in I_j.\eea
    Indeed, $r>0$ on $I_j$ by \eqref{eq:rcompreso}, while $A>0$ on $I_j$, by \eqref{eq:gpositive} and \eqref{eq:ineq-lojA}.
\end{remark}
The next lemma controls the variation of $r$ and $A$. In particular, on each interval $I_j(\tau)$ defined in
\eqref{eq:IQR}, these quantities are comparable to their values at $\tau$, uniformly in $j$. These local comparisons will be used to study the orthogonal equation on $K_\Sigma^\perp$.

\begin{lemma}\label[lemma]{lem:slow}
There exists a universal constant $C>0$ (see \cref{remark:universal}) such that the following holds.
Under assumptions \ref{assumption-1}-\ref{assumption-6}, let $z=z_q: I_j \to K_\Sigma$ be a reference central curve for some $q \in \mathcal{Q}_j$. Then on $I_{j}$ we have 
\be
\abs{z'}\leq\tfrac32A,\qquad \abs{r'}\le Cr^{2},\qquad \abs{A'}\leq CrA,
\qquad \abs{(\log r)'}+\abs{(\log A)'}\leq C\rho,\label{eq:slow1}
\ee
and
\be\label{eq:slow2}
e^{-C\rho\abs{s-t}}\leq\frac{r(s)}{r(t)}\leq e^{C\rho\abs{s-t}},\qquad
e^{-C\rho\abs{s-t}}\leq\frac{A(s)}{A(t)}\leq e^{C\rho\abs{s-t}},\qquad \text{for }s,t \in I_j.
\ee
Moreover, given $\tau \in I_j$, we have 
\be\label{eq:slow3}
\|z\|_{C^{0,\alpha}(I_j(\tau))}\leq C r(\tau),\qquad \|z'\|_{C^{0,\alpha}(I_j(\tau))}\leq C A(\tau)
\ee
\end{lemma}

\begin{proof}
Since $p\geq3$, \eqref{eq:expansion} yields $A\leq C r^{p-1}\leq C r^2$ and $|\nabla^2 g(z)|\leq C r^{p-2} \leq C r$, for every time $t \in I_j$. Now, by exploiting assumptions \ref{assumption-1}-\ref{assumption-6} in \eqref{eq:zODE} and using that $r\leq 2\rho$ by \eqref{eq:rcompreso}, we infer that
$$
\abs{z'}\leq A + r A|q| \leq\frac32A,\qquad |r'| = \left|\frac{z}{|z|}\cdot z'\right| \leq |z'| \leq Cr^{2}, \qquad 
|A'| \leq |\nabla^2 g(z)\cdot z'| \leq C r A. 
$$
Using again \eqref{eq:rcompreso}, the last two inequalities imply the last estimate in \eqref{eq:slow1}. By \cref{rem:Arpositive}, we may divide the last two estimates by $r$ and $A$, respectively. Since $r\le2\rho$,
  this gives the logarithmic bound in \eqref{eq:slow1}. Integrating between $s$ and $t$ yields \eqref{eq:slow2}.

To prove \eqref{eq:slow3}, we use $|I_j(\tau)|\le2$, the first three bounds in \eqref{eq:slow1}, and \eqref{eq:slow2} to obtain
\be\label{eq:4bounds}\begin{aligned}
{[z]}_{C^{0,\alpha}(I_j(\tau))}& \leq  C \|z'\|_{L^\infty(I_j(\tau))} \leq C A(\tau),\\
[\nabla g(z)]_{C^{0,\alpha}(I_j(\tau))} &\leq C \|\nabla^2g(z)z'\|_{L^\infty(I_j(\tau))} \leq C \rho A(\tau),\\
[r A]_{C^{0,\alpha}(I_j(\tau))} &\leq C \|(rA)'\|_{L^\infty(I_j(\tau))} \leq C \rho r(\tau)A(\tau),\\
[\chi(z)]_{C^{0,\alpha}(I_j(\tau))} &\leq C\|\nabla\chi(z)z'\|_{L^\infty(I_j(\tau))} \leq C A(\tau)/\rho.
\end{aligned}\ee
The first estimate in \eqref{eq:4bounds} and $A\leq Cr^{2}$ imply that $[z]_{C^{0,\alpha}(I_j(\tau))}\le Cr(\tau)$. Combining this with the bound \be\label{eq:boundzz}\|z\|_{L^\infty(I_j(\tau))}=\sup_{t\in I_j(\tau)}r(t)\le  Cr(\tau),\ee which follows from \eqref{eq:slow2}, we obtain the first bound in \eqref{eq:slow3}. 

In order to prove the second bound in \eqref{eq:slow3}, 
we apply the product estimate for H\"older seminorms to \eqref{eq:zODE} and use \eqref{eq:4bounds}. Precisely,
\bea 
{[z']}_{C^{0,\alpha}(I_j(\tau))} &\leq [\chi(z)]_{C^{0,\alpha}(I_j(\tau))}\Big(\|A\|_{L^\infty(I_j(\tau))}+\|rA\|_{L^\infty(I_j(\tau))}\|q\|_{L^\infty(I_j(\tau))}\Big)
\\&\qquad+\|\chi(z)\|_{L^\infty(I_j(\tau))}\Big([\nabla g(z)]_{C^{0,\alpha}(I_j(\tau))}+[rA]_{C^{0,\alpha}(I_j(\tau))}\|q\|_{L^\infty(I_j(\tau))}\\
&\qquad\qquad+\|rA\|_{L^\infty(I_j(\tau))}[q]_{C^{0,\alpha}(I_j(\tau))}\Big)
\\&\le
C\frac{A(\tau)}{\rho}\Big(A(\tau)+\Lambda r(\tau) A(\tau)\Big)+C\rho A(\tau)+C\Lambda\rho r(\tau)A(\tau)+C\Lambda r(\tau)A(\tau)
\\&\leq C A(\tau),
\eea
where the last line follows from $A\leq Cr^2\le C\rho^{2}$ by \eqref{eq:rcompreso}, and $\Lambda r(\tau)\leq 2\Lambda\rho\leq\frac12$, by \eqref{eq:rho}. Combining with the bound $\|z'\|_{L^\infty(I_j(\tau))}\le CA(\tau)$ from \eqref{eq:slow1}-\eqref{eq:slow2}, this proves
  \eqref{eq:slow3}. 
\end{proof}

We now transfer the estimates of the previous lemma to the associated curves $x$, using their characterization in \cref{lem:average}.

\begin{lemma}\label[lemma]{lem:xest}
There exists a universal constant $C>0$ (see \cref{remark:universal}) such that the following holds.
Under assumptions \ref{assumption-1}-\ref{assumption-6}, let $z=z_q: I_j \to K_\Sigma$ be a reference central curve for some $q \in \mathcal{Q}_j$, and let $x=x_q: I_j \to K_\Sigma$ be the unique solution of 
$$
x' - m x= -m z,\qquad x(0)=\xi_j.
$$
Then, for every $\tau\in I_j$, we have 
\be\label{eq:stima-x_q}
\|{x'}\|_{C^{1,\alpha}(I_j(\tau))}
+ \|{x-z}\|_{C^{1,\alpha}(I_j(\tau))} \leq C A(\tau), \qquad \|{x}\|_{C^{2,\alpha}(I_j(\tau))}\leq C r(\tau)
\ee
and
\be\label{eq:stimanabla-nabla}
\|\nabla g(x)-\nabla g(z)\|_{C^{0,\alpha}(I_j(\tau))}\leq C r(\tau)A(\tau).
\ee
\end{lemma}
\begin{proof}
The representation formula \eqref{eq:xprime} in \cref{lem:average} and estimates \eqref{eq:slow1}-\eqref{eq:slow2} give, for every $t\in I_j(\tau)$,
\bea
|x'(t)|&\leq C\int_{t}^{0}e^{-m(s-t)}A(s)\,ds\leq CA(t)\int_{t}^0 e^{-(m-C\rho)(s-t)}\,ds
\le
CA(\tau)\int_{0}^{\infty}e^{-(m-C\rho)s}\,ds
\\&\leq CA(\tau),
\eea
after decreasing $\rho$ if necessary so that $C\rho\le m/2$.
Thus, by \eqref{eq:slow3}, the relations $x-z=x'/m$ and $x''=m(x'-z')$ imply 
\be\label{eq:relation1}\|x-z\|_{L^\infty(I_j(\tau))}+\|x'\|_{L^\infty(I_j(\tau))}+\|x''\|_{L^\infty(I_j(\tau))}\leq CA(\tau)\leq Cr(\tau),\ee
where in the last inequality we used that $A\le Cr^{p-1}\le Cr$, by \eqref{eq:expansion} and \eqref{eq:rcompreso}.
Therefore, \eqref{eq:boundzz} gives \be\label{eq:relation2}\|x\|_{L^\infty(I_j(\tau))}\leq \|x-z\|_{L^\infty(I_j(\tau))}+\|z\|_{L^\infty(I_j(\tau))}\leq Cr(\tau).\ee
Moreover, by \eqref{eq:slow3}, we get
$$ 
[x'']_{C^{0,\alpha}(I_j(\tau))}\leq m[x']_{C^{0,\alpha}(I_j(\tau))}
+m[z']_{C^{0,\alpha}(I_j(\tau))}\leq 
C\|x''\|_{L^\infty(I_j(\tau))}+ CA(\tau)
\leq CA(\tau).
$$
Combining this bound with \eqref{eq:relation1}-\eqref{eq:relation2} and the relation $x-z=x'/m$, we conclude the proof of \eqref{eq:stima-x_q}. 

Next, we prove \eqref{eq:stimanabla-nabla}. First, we observe that, by \eqref{eq:boundzz} and \eqref{eq:relation2},
$$
\nabla g(x)-\nabla g(z)=\int_{0}^{1}\nabla ^{2}g(z+s(x-z))(x-z)\,ds,\quad\text{and}\quad \|z+s(x-z)\|_{L^\infty(I_j(\tau))}\leq Cr(\tau),
$$ for every $s\in[0,1]$. 
Therefore, by \eqref{eq:expansion} and \eqref{eq:relation1}, we obtain $$
\|{\nabla g(x)-\nabla g(z)}\|_{L^\infty(I_j(\tau))}\leq \|{\nabla^2 g}\|_{L^\infty(B_{Cr(\tau)})}\norm{x-z}{L^\infty(I_j(\tau))}\leq C r(\tau)A(\tau),
$$
after decreasing $\rho$ if necessary so that, by \eqref{eq:rcompreso}, $Cr(\tau)\le C\rho\le \rho_{LS}$.
To estimate the H\"older seminorm, we first observe that
\bea
{[\nabla g(x)-\nabla g(z)]}_{C^{0,\alpha}(I_j(\tau))}&\leq
C\|\nabla^2 g(x)x'-\nabla^2g(z)z'\|_{L^\infty(I_j(\tau))}
\eea
Moreover, by \eqref{eq:expansion}, \eqref{eq:boundzz}, and \eqref{eq:relation2}, we have 
$\|\nabla^2 g(x)\|_{L^\infty(I_j(\tau))}+\|\nabla^2 g(z)\|_{L^\infty(I_j(\tau))}\leq Cr(\tau).$ Then, by the triangle inequality, \eqref{eq:slow3} and \eqref{eq:relation1}, we obtain
\bea
\|\nabla^2 g(x)&x'-\nabla^2 g(z)z'\|_{L^\infty(I_j(\tau))}\\
&\qquad\leq
\|\nabla^2 g(x)\|_{L^\infty(I_j(\tau))}
\|x'\|_{L^\infty(I_j(\tau))}
+\|\nabla^2 g(z)\|_{L^\infty(I_j(\tau))}
\|z'\|_{L^\infty(I_j(\tau))}\\
&\qquad\leq Cr(\tau)A(\tau).
\eea
The bounds for the H\"older seminorm and the $L^\infty$ norm give the claimed inequality \eqref{eq:stimanabla-nabla}.
\end{proof}
\section{The elliptic problem on \texorpdfstring{$K_\Sigma^\perp$}{KSigmaperp}}\label{sec:elliptic-v}
In this section we establish solvability and a weighted Schauder estimate for the linear part of \eqref{e:proto-v}. In
\cref{prop:construction-of-vq} we use these results to construct a solution $v_q$ of the orthogonal component of \eqref{eq:main}, for every $q\in\mathcal{Q}_j$.

\subsection{Boundary conditions and weighted norms}
Assume that $m>0$. Let $T\geq 4$, $I:=[-T,0]$ be an interval and $Q:= I \times \Sigma$ be a cylinder. Fix 
a constant $\gamma_0>0$ satisfying \be\label{e:condizione-gamma0}
\gamma_0 < \mathrm{Re}\, \Gamma^\pm(\lambda)\quad\text{for every }\lambda \in \sigma_<\qquad \text{and}\qquad
\gamma_0 <\sqrt{\frac{m^2}{4}+\lambda} - \frac{m}{2}\quad \text{for every }\lambda \in \sigma_>.
\ee 
We choose $\gamma_0$ in terms of $m$ and the spectrum alone, for instance by taking half the smallest of the
bounds above. Thus $\gamma_0$ is universal in the sense of \cref{remark:universal}. 

Given $v \in H^1(Q;\V)$, with $v(t)\in  K_\Sigma^{\perp}$ for every $t \in I$, we write
$v_{\gtrless} := \Pi_{\gtrless} v \in K_{\gtrless}$. 
Motivated by the dynamic linearization in \cref{sec:dyn-lin}, we seek a solution of the orthogonal equation \eqref{e:proto-v} satisfying the boundary conditions 
\begin{equation}\label{eq:bcv}
v_>(-T)= v_>(0)=0,\qquad v_<(0) = v_<'(0)=0 .
\end{equation}

In the following proposition, we prove an existence result for elliptic equations of the form \eqref{e:proto-v}, with boundary conditions \eqref{eq:bcv}. The following estimate uses the weighted norm defined in \eqref{eq:wnorm}.

\begin{proposition}\label[proposition]{lem:elliptic}
Let $m>0$ and fix $\gamma_0>0$ as above (see
\eqref{e:condizione-gamma0}).
For every $F\in C^{0,\alpha}(Q;\V)$ with $F(t)\in K_\Sigma^\perp$ for every $t \in I$, the problem
\be\label{equation:v}
v'' - m v' + L_\Sigma v = F\quad \text{on }Q, 
\qquad v_>(-T)= v_>(0)=0,\qquad v_<(0) = v_<'(0)=0,
\ee
admits a unique solution $v\in C^{2,\alpha}(Q;\V)$ with $v(t)\in K_\Sigma^\perp$ for every $t \in I$. 
Moreover, if $\eta \in C^1(I;\R)$ is a positive weight satisfying 
\be\label{eq:weight}
\abs{\eta'(t)}\leq\frac{\gamma_{0}}{2}\eta(t) \quad \text{for every }t \in I,
\ee then 
\be\label{eq:ellest}
\norm{v}{C^{2,\alpha}_\eta(Q)}\leq C_{\rm S}\norm{F}{C^{0,\alpha}_\eta(Q)},
\ee
for some universal constant $C_{\rm S}>0$ (see \cref{remark:universal}). In particular, the estimate is uniform in $T$ and in all positive weights satisfying the logarithmic bound \eqref{eq:weight}.
\end{proposition}

\begin{proof}
Expanding $F$ in the orthonormal basis $\{\varphi_i\}_i$ of
eigenfunctions of $-L_\Sigma$, we can write $$F(t) = \sum_{\lambda_i\not=0 }F_{i}(t) \varphi_{i}.$$ Let $y_i$ be the unique solution of 
$$y_i''-my_i'-\lambda_i y_i=F_i\quad\text{on }I,\qquad\begin{cases}
    y_i(-T)=y_i(0)=0&\quad\text{if }\lambda_i>0,\\
    y_i(0)=y_i'(0)=0&\quad\text{if }\lambda_i<0.
\end{cases}$$ 
We divide the rest of the proof into three steps.

\smallskip
\noindent\textit{Step 1. Estimates on $y_i$.}
We claim that, for every $\lambda_i\neq 0$,
\be\label{eq:estyi}
|y_i(t)|\leq C\int_{-T}^0e^{-\gamma_0|t-s|}|F_i(s)|\,ds \quad\text{for every }t\in I
\ee
for some universal constant $C>0$.
In order to prove \eqref{eq:estyi}, we distinguish the two cases $\lambda_i>0$ and $\lambda_i<0$.

For $\lambda_i>0$, the Dirichlet boundary conditions $y_i(-T)= y_i (0) = 0$ give
$$
y_i(t) = \int_{-T}^0 G_i(t,s)F_i (s)\,ds
$$
where $G_i(t,s)$ is the associated Dirichlet Green function. 
Precisely, by setting 
$w_i(t):=e^{-mt/2}y_i(t)$, $\nu_i:=\sqrt{m^{2}/4+\lambda_i}$ and using the
fundamental solutions $\sinh(\nu_i(t+T))$
and $\sinh(-\nu_i t)$ of the resulting
homogeneous equation of $w_i$, we can compute
$$
G_i(t,s) :=-e^{m(t-s)/2}\,\frac{\sinh(\nu_i(\min\{t,s\}+T))\,\sinh(-\nu_i \max\{t,s\})}
{\nu_i\sinh(\nu_i T)}.
$$
By the choice of $\gamma_0$ in \eqref{e:condizione-gamma0} and the definition of $\sinh$, we infer that 
$$
|G_i(t,s)|\le \frac{e^{m(t-s)/2}}{\nu_i}\frac{e^{-\nu_i|t-s|}}{2}
\leq\frac{1}{2\nu_i}
       e^{-(\nu_i-m/2)|t-s|}
\leq Ce^{-\gamma_0|t-s|}.
$$
This implies the estimate \eqref{eq:estyi} for $\lambda_i>0$.

For $\lambda_i <0$, both the characteristic roots $\Gamma^{\pm}(\lambda_i)$ have positive real part. The terminal conditions $y_i(0)=y_i'(0)=0$ lead to the system 
$$
\begin{pmatrix}y_i \\y_i'\end{pmatrix}' = 
\begin{pmatrix}0&1\\\lambda_i&m\end{pmatrix}\begin{pmatrix}y_i \\y_i'\end{pmatrix}+
\begin{pmatrix}0 \\F_i\end{pmatrix},\qquad \begin{pmatrix}y_i(0) \\y_i'(0)\end{pmatrix} = \begin{pmatrix}0 \\0\end{pmatrix}.
$$
If we denote by $Y_i$ the coefficient matrix above, then the explicit solution of inhomogeneous ODE systems gives 
$$
\begin{pmatrix}y_i(t) \\y_i'(t)\end{pmatrix}=-\int_t^0e^{-(s-t){Y_i}}
                   \begin{pmatrix}0\\F_i(s)\end{pmatrix}\,ds.
$$
We write ${Y}_i=P_i(D_i+N_i)P_i^{-1}$ in Jordan form, with $D_i$ diagonal
and $N_i$ nilpotent, so that $N_i^2=0$.
Since the eigenvalues of ${Y}_i$ are precisely the characteristic roots $\Gamma^\pm(\lambda_i)$, they all have positive real part. Thus, by our choice of $\gamma_0$ in \eqref{e:condizione-gamma0}, we obtain
$$\|e^{-\tau Y_i}\|
\leq C\|e^{-\tau D_i}\|\|e^{-\tau N_i}\|
\leq C(1+\tau)e^{-\tau\min_{\mu\in\sigma(Y_i)}\mathrm{Re}(\mu)}
\leq Ce^{-\gamma_0\tau}
$$
for every $\tau\geq 0$, where we used that $D_iN_i=N_iD_i$, so that $e^{-\tau (D_i+N_i)}=e^{-\tau D_i}e^{-\tau N_i}$. Here, the constant $C$ is independent
of $i$, since $\sigma_<$ is finite. This proves \eqref{eq:estyi} for $\lambda_i<0$.

\smallskip
\noindent\textit{Step 2. Definition of $v$.}
We define the function $$v(t):=\sum_{\lambda_i\neq0}y_i(t)\varphi_i.$$ 
Applying \eqref{eq:estyi}, Parseval's identity and Minkowski's integral inequality, we obtain
\be\label{eq:estv-l2}
\begin{aligned}
\norm{v(t)}{L^{2}(\Sigma)}&=\bigg(\sum_{\lambda_i\in\sigma\setminus\{0\}}|y_i(t)|^2\bigg)^\frac12\leq C\int_{-T}^0 e^{-\gamma_0|t-s|}
\bigg(\sum_{\lambda_i\in\sigma\setminus\{0\}}|F_i(s)|^2\bigg)^\frac12\,ds
\\&= C\int_{-T}^{0}e^{-\gamma_{0}\abs{t-s}}\norm{F(s)}{L^{2}(\Sigma)}\,ds.
\end{aligned}
\ee
In particular, $v$ is well-defined in $L^2(Q;\V)$ and,
by construction, solves \eqref{equation:v} in the
distributional sense. Applying standard elliptic Dirichlet
estimates to the partial sums of $v_>$, we deduce that
$v_>\in H^2(Q;\V)$ with zero boundary values.
By elliptic regularity and the finite dimensionality
of $K_<$, we conclude that $v\in C^{2,\alpha}(Q;\V)$
and satisfies the prescribed boundary conditions. Uniqueness follows from the uniqueness of the scalar ODEs.

\smallskip
\noindent\textit{Step 3. Schauder estimates.} We now prove \eqref{eq:ellest} for both $v_>$ and $v_<$. Integrating the logarithmic bound \eqref{eq:weight} for $\eta$ gives, for $s,t\in I$,  
$$e^{-\frac{\gamma_0}2|t-s|}\eta(t)\le\eta(s)\leq e^{\frac{\gamma_0}2|t-s|}\eta(t).$$ 
Thus, the definition of the weighted norm in \eqref{eq:wnorm}, implies 
\bea
\norm{F(s)}{L^2(\Sigma)}\le 
C\norm{F}{C^{0,\alpha}(Q(s))}
\leq C \norm{F}{C^{0,\alpha}_\eta(Q)}\eta(s)\le C\norm{F}{C^{0,\alpha}_\eta(Q)}\eta(t)e^{\frac{\gamma_0}2|t-s|}.
\eea
Therefore, substituting into \eqref{eq:estv-l2}, we find
\be\label{e:versione-weih}
\begin{aligned}
\|v(t)\|_{L^2(\Sigma)}
&\leq C \norm{F}{C^{0,\alpha}_\eta(Q)} \eta(t) \int_{-T}^0 e^{-\frac{\gamma_0}2|t-s|}\,ds  \leq C  \norm{F}{C^{0,\alpha}_\eta(Q)}\eta(t).
\end{aligned}
\ee
For every $\tau\in I$, the values of $\eta$ on $I(\tau,2)$ (see \eqref{eq:IQR}) are comparable to $\eta(\tau)$ by \eqref{eq:weight}.
Thus, covering $Q(\tau,2)$ by a uniformly bounded number of overlapping unit cylinders and using the boundedness of
  $\Pi_>$, \eqref{eq:wnorm}, and \eqref{e:versione-weih}, we obtain
$$
\norm{F_>}{C^{0,\alpha}(Q(\tau,2))}
+\norm{v_>}{L^2(Q(\tau,2))}
\leq C  \norm{F}{C^{0,\alpha}_\eta(Q)}\eta(\tau).
$$
Interior and Dirichlet boundary Schauder estimates for
elliptic systems therefore give
\be\label{eq:tttt}
\norm{v_>}{C^{2,\alpha}(Q(\tau))}
\leq C\left(
\norm{F_>}{C^{0,\alpha}(Q(\tau,2))}
+\norm{v_>}{L^2(Q(\tau,2))}
\right)
\leq C \norm{F}{C^{0,\alpha}_\eta(Q)}\eta(\tau).
\ee
Since the cylinder sizes are fixed and $T\geq4$, the previous constants are independent of $T$. This concludes the weighted Schauder estimate \eqref{eq:ellest} for $v_>$.

In order to prove \eqref{eq:ellest} for $v_<$, we use that $K_<$ is finite dimensional, so that all spatial norms are equivalent.  
For every $\varepsilon>0$, the interpolation inequality
$$
\norm{y_i}{C^{1,\alpha}(I(\tau))}
\leq \varepsilon\norm{y_i}{C^{2,\alpha}(I(\tau))}
+C_\varepsilon\norm{y_i}{L^2(I(\tau))}
$$
holds with $C_\varepsilon$ independent of $\tau$ and $T$, since $1\leq |I(\tau)|\leq 2$. 
Using the equation
$v_<''=mv_<'-L_\Sigma v_<+F_<$ and choosing $\eps$ sufficiently small, we obtain
$$\norm{y_i}{C^{2,\alpha}(I(\tau))}\leq C\left(\norm{F_i}{C^{0,\alpha}(I(\tau))}+\norm{y_i}{L^2(I(\tau))}\right)$$
for every $\lambda_i\in\sigma_<$. By the finite dimensionality of $K_<$, we deduce that
$$\norm{v_<}{C^{2,\alpha}(Q(\tau))}\leq C\left(\norm{F_<}{C^{0,\alpha}(Q(\tau))}+\norm{v_<}{L^2(Q(\tau))}\right).$$
Hence, by the definition of the weighted norm,
\eqref{e:versione-weih} and the local comparability of $\eta$,
we get
$$
\norm{v_<}{C^{2,\alpha}(Q(\tau))}
\leq C\norm{F}{C^{0,\alpha}_\eta(Q)}\eta(\tau).
$$
Combining this estimate with \eqref{eq:tttt}, dividing by
$\eta(\tau)$ and taking the supremum over $\tau\in I$,
we conclude the proof of \eqref{eq:ellest}.
\end{proof}

\section{The fixed point arguments}\label{section:construction}

In this section, we solve \eqref{eq:main} on finite backward cylinders using two fixed point arguments (see \cref{prop:finite}).
First, the contraction mapping theorem allows us to solve the orthogonal elliptic problem for every $q\in\mathcal{Q}_j$ (see \cref{prop:construction-of-vq} below).
We then use Schauder's fixed point theorem to choose
$q$ so that the central equation also holds (see \cref{lem:schauder-fixed2} below).

\subsection{The orthogonal equation and the admissible weight}\label{section:construction-introduction}
Let us recall the assumptions \ref{assumption-1}-\ref{assumption-6} introduced in  \cref{sec:reference-central-curves}. We set $Q_j:=I_j\times \Sigma$ and $Q_j(\tau):=I_j(\tau)\times\Sigma$ for $\tau\in I_j$, where $I_j(\tau)$ is defined in \eqref{eq:IQR}.  
For every $q \in \mathcal{Q}_j$, let $z_q :I_j \to K_\Sigma$ be the reference central curve associated with $q$, namely the solution of \eqref{eq:zODE}. Let $x_q: I_j \to K_\Sigma$ be the unique solution of 
$$
x_q' - m x_q= -m z_q,\qquad x_q(0)=\xi_j.
$$
By \eqref{e:proto-v}, we seek an orthogonal correction $v=v_q:Q_j\to \V$ such that $v(t) \in K_\Sigma^\perp$ for $t \in I_j$ and 
\be\label{e:proto-v-construction}
v''-mv' + L_\Sigma v = E^\perp_q(v)\quad \text{on }Q_j, 
\qquad v_>(-T_j)= v_>(0)=0,\qquad v_<(0) = v_<'(0)=0,
\ee
where
\be\label{eq:err-q-v}
E^\perp_q(v) := \Pi^\perp\left( \hat{N}_1(x_q+H(x_q)+v,w_q(v)) - R(x_q,v)\right) - D^2H(x_q) [x'_q, x'_q] +m DH(x_q) [z'_q],
\ee
and $w_q(v):=x'_q + DH(x_q)[x'_q] + v'$. See \eqref{e:hat-N} and \eqref{e:remainder-M} for the definitions of $\hat{N}_1$ and $R$. 
After decreasing $\rho$ if necessary, \eqref{eq:stima-x_q} and \eqref{eq:rcompreso} give $\|x_q\|_{L^\infty(I_j)}\le C\rho<\rho_{LS}$. Thus $H(x_q(t))$ is well-defined for every $t\in I_j$.

Now, let $\gamma_0>0$ be the constant in \eqref{e:condizione-gamma0}. We apply \cref{lem:elliptic} with the weight 
\be\label{eq:eta}
\eta(t) := r_q(t)A_q(t)= |z_q(t)| |\nabla g(z_q(t))|.
\ee 

Since $z_q\in C^1(I_j;K_\Sigma)$ and $r_q,A_q>0$, by \cref{rem:Arpositive} $\eta$ is positive and of class $C^1$. Moreover, \eqref{eq:slow1} and \eqref{eq:rcompreso} give
\be\label{eq:eta'}|\eta'|=\abs{(r_q A_q)'}\leq Cr_q^{2}A_q\leq C\rho\,\eta.\ee
Hence \eqref{eq:weight} holds if $C\rho\le\gamma_0/2$. 

\subsection{Construction of \texorpdfstring{$v_q$}{the orthogonal correction}} In the next proposition we prove the existence of a solution $v_q$ of \eqref{e:proto-v-construction}, and its uniqueness within a suitable weighted ball.

\begin{proposition}\label[proposition]{prop:construction-of-vq}
Under assumptions \ref{assumption-1}-\ref{assumption-6}, for every $q\in \mathcal{Q}_j$, the problem \eqref{e:proto-v-construction} admits a unique solution $v_q\in C^{2,\alpha}(Q_j;\V)$ satisfying $v_q(t) \in K_\Sigma^\perp$ for every $t \in I_j$ and \be\label{eq:estimate-sc}\|v_q\|_{C^{2,\alpha}(Q_j(\tau))}\leq R r_q(\tau) A_q(\tau),\quad\text{for every }\tau \in I_j,\ee 
for some universal constant $ R>0$ (see \cref{remark:universal}).
\end{proposition}

To prove \cref{prop:construction-of-vq}, we proceed by providing an estimate of the error term $E^\perp_q(0)$. 

\begin{lemma}\label[lemma]{lem:err-secondjets}
Under assumptions \ref{assumption-1}-\ref{assumption-6}, there exists a universal constant $C_1>0$ (see \cref{remark:universal}) such that, for every $q\in\mathcal{Q}_j$, the map $E^\perp_q(v)$ defined in \eqref{eq:err-q-v} satisfies
\be\label{eq:control-C1}
\norm{E^\perp_q(0)}{C^{0,\alpha}(Q_j(\tau))}
\leq C_1r_q(\tau)A_q(\tau)\quad\text{for every }\tau\in I_j.
\ee
\end{lemma}
\begin{proof}
Fix $\tau \in I_j$ and, for the sake of simplicity, we omit the dependence of $z, x, v, r, A$ on $q$. 
We first explain how the estimates on $H$ in \eqref{eq:estimatesH} extend to curves in $K_\Sigma$.
Notice that, by \eqref{eq:stima-x_q}, \eqref{eq:rcompreso} and the finite dimensionality
of $K_\Sigma$, we have $\|x\|_{C^{2,\alpha}(Q_j(\tau))}\le Cr(\tau)\le C\rho$. 
After decreasing $\rho$ if necessary, the bounds in \eqref{eq:estimatesH}, the analyticity of $H$, the chain rule and product estimates in H\"older spaces give
\begin{equation}\label{eq:H-curve}
\begin{aligned}
\|H(x)\|_{C^{2,\alpha}(Q_j(\tau))}&\leq C\|x\|_{C^{2,\alpha}(Q_j(\tau))}^2,\\
\|DH(x)[h_1]\|_{C^{k,\alpha}(Q_j(\tau))}
&\leq C\|x\|_{C^{k,\alpha}(Q_j(\tau))}
       \|h_1\|_{C^{k,\alpha}(Q_j(\tau))},\quad\text{for }k=0,1,\\
\|D^2H(x)[h_1,h_2]\|_{C^{0,\alpha}(Q_j(\tau))}
&\leq C\|h_1\|_{C^{0,\alpha}(Q_j(\tau))}
       \|h_2\|_{C^{0,\alpha}(Q_j(\tau))},
\end{aligned}
\end{equation}
for curves $h_1,h_2:I_j(\tau)\to K_\Sigma$ with the
regularity required by the corresponding norms. In particular, the analyticity of $H$ provides the bounds on its higher derivatives needed to control the time H\"older seminorms. We claim that
\be
\begin{aligned}\label{eq:u0}
&\norm{x+H(x)}{C^{2,\alpha}(Q_j(\tau))}\leq C r(\tau),\qquad\norm{w(0)}{C^{1,\alpha}(Q_{j}(\tau))}\leq CA(\tau).
\end{aligned}
\ee
Indeed, the first estimate in \eqref{eq:u0} follows from \eqref{eq:H-curve} and \eqref{eq:stima-x_q}.
For the second, we differentiate $w(0)=x' + DH(x)[x']$ in time, obtaining that 
\begin{align*}
w'(0) &= (\mathrm{Id}+DH(x))[x'']
             +D^2H(x)[x',x'].
\end{align*}
  Since $\nabla_\Sigma w(0)=\nabla_\Sigma x'+(\nabla_\Sigma DH(x))[x']$ and $x''=m(x'-z')$, estimates
  \eqref{eq:H-curve}, \eqref{eq:slow3}, and \eqref{eq:stima-x_q} give
\be\label{e:servedopo}
\begin{aligned}
\norm{(\mathrm{Id}+DH(x))[x'']}{C^{0,\alpha}(Q_j(\tau))}&\leq CA(\tau),\\
\norm{D^2H(x)[x', x']}{C^{0,\alpha}(Q_j(\tau))}&\leq CA(\tau)^2\leq Cr(\tau)A(\tau),\\
\norm{(\mathrm{Id}+DH(x))[x']}{C^{1,\alpha}(Q_j(\tau))}&\leq CA(\tau),
\end{aligned}
\ee where we used the finite dimensionality of $K_\Sigma$
and the bound $A\le Cr^{p-1}\le Cr$ from
  \eqref{eq:expansion} and \eqref{eq:rcompreso}. This concludes the proof of the second inequality in \eqref{eq:u0}, and thus of the claim.

In particular, the first estimate in \eqref{eq:u0} implies that
\be\label{eq:global-estimate-second-jet}
\norm{(x+H(x),D(x+H(x)),D^2(x+H(x)))}{C^{0,\alpha}(Q_j(\tau))}\leq C r(\tau).
\ee

We now estimate the $C^{0,\alpha}$-norm of $\mathcal{M}_\Sigma(x+H(x))$. First, the Lyapunov-Schmidt identity \eqref{eq:mnablag} gives $\mathcal{M}_\Sigma(x+H(x))=-m\nabla g(x)$. Moreover, by \eqref{eq:stimanabla-nabla} and the bound
$\norm{\nabla g(z)}{C^{0,\alpha}(I_j(\tau))}\leq C A(\tau)$ which follows from \eqref{eq:4bounds}, we deduce that
\be\label{eq:Mu0}
\begin{aligned}
\norm{\mathcal{M}_\Sigma(x+H(x))}{C^{0,\alpha}(Q_{j}(\tau))}&\leq C \norm{\nabla g(x)}{C^{0,\alpha}(Q_j(\tau))}\leq C \norm{\nabla g(x)}{C^{0,\alpha}(I_j(\tau))}\\&\le
C \norm{\nabla g(x)-\nabla g(z)}{C^{0,\alpha}(I_j(\tau))}+C \norm{\nabla g(z)}{C^{0,\alpha}(I_j(\tau))}
\\&\leq  CA(\tau),
\end{aligned}
\ee
where in the second inequality we used the equivalence of norms on the finite-dimensional space $K_\Sigma$. Since the coefficients $a_i$ are smooth and vanish at the zero section, \eqref{eq:global-estimate-second-jet} implies
\be\label{eq:coeffest}
\begin{aligned}
\norm{a_i(\omega,x+H(x),D(x+H(x)))}{C^{0,\alpha}(Q_j(\tau))}
&\leq Cr(\tau),\qquad \text{for }i=1,3,\\
\norm{a_2(\omega,x+H(x),D(x+H(x)),
D^2(x+H(x)))}{C^{0,\alpha}(Q_j(\tau))}
&\leq Cr(\tau).
\end{aligned}\ee
  Substituting \eqref{eq:u0}, \eqref{eq:Mu0}, and \eqref{eq:coeffest} into \eqref{e:hat-N} yields
\be\label{eq:stimaNvera}
\begin{aligned}
&\norm{\hat{N}_1(x+H(x),w(0))}{C^{0,\alpha}(Q_j(\tau))}\\
&\qquad\qquad\leq Cr(\tau)\Big(\norm{D w(0)}{C^{0,\alpha}(Q_j(\tau))}+ \norm{w(0)}{C^{0,\alpha}(Q_j(\tau))} + \norm{\mathcal{M}_\Sigma(x+H(x))}{C^{0,\alpha}(Q_j(\tau))}\Big)\\
&\qquad\qquad\leq C r(\tau)A(\tau).
\end{aligned}
\ee
Moreover, by the estimates on $H$ in \eqref{eq:H-curve} and by \eqref{eq:slow3}, we deduce that
\bea \norm{DH(x)[z']}{C^{0,\alpha}(Q_j(\tau))}
&\leq C\norm{x}{C^{0,\alpha}(Q_j(\tau))}\norm{z'}{C^{0,\alpha}(Q_j(\tau))}\le Cr(\tau)A(\tau).\eea
Finally, in order to estimate the $C^{0,\alpha}$-norm of $E_q^\perp(0)$, we combine this bound with \eqref{e:servedopo}, \eqref{eq:stimaNvera} and the fact that $R(x,0)\equiv0$. The boundedness of $\Pi^\perp$ in H\"older spaces then gives \eqref{eq:control-C1}.
\end{proof}
We next prove a local H\"{o}lder estimate for $E^\perp_q$. Together with the weighted Schauder estimate, it will
yield a contraction in $C^{2,\alpha}_\eta$, with $\eta$ as in \eqref{eq:eta}.

\begin{lemma}\label[lemma]{lem:err-secondjets2}
Under assumptions \ref{assumption-1}-\ref{assumption-6}, there exist universal constants $C_2>0$ and $\delta_2>0$ (see \cref{remark:universal}) with the
following property. Fix $q\in\mathcal{Q}_j$ and $\tau\in I_j$. Let $v_i\in C^{2,\alpha}(Q_j;\V)$ satisfy $v_i(t)\in
  K_\Sigma^\perp$ for every $t\in I_j$ and $\norm{v_i}{C^{2,\alpha}(Q_j(\tau))}\le\delta_2$, for $i=1,2$. Then
\be\label{eq:control-C2}
\|E^\perp_q(v_1)-E^\perp_q(v_2)\|_{C^{0,\alpha}(Q_j(\tau))}\leq C_2\left(r_q(\tau)+
       \sum_{i=1}^2\norm{v_i}{C^{2,\alpha}(Q_j(\tau))}\right)
       \norm{v_1-v_2}{C^{2,\alpha}(Q_j(\tau))}.
\ee

\end{lemma}
\begin{proof}
For the sake of simplicity, we omit the dependence of $z, x, v, r, A$ on $q$. Fix $\tau \in I_j$ and choose $\delta_2>0$ sufficiently small so that the arguments of the coefficients $a_i$ remain in a fixed neighborhood of the origin on which these functions are smooth.

Given $v_1,v_2$ satisfying the hypotheses, we have
\begin{align*}
E^\perp_q(v_1)-E^\perp_q(v_2) = &\,\Pi^\perp\left( \hat{N}_1(x+H(x)+v_1,w(v_1))-\hat{N}_1(x+H(x)+v_2,w(v_2))\right)\\
&-\Pi^\perp \left(R(x,v_1) - R(x,v_2)\right). 
\end{align*}
In order to estimate these terms, we first consider the remainder $R(x,v)$. For $k=0,1,2$, we write the coefficients $c_k$ in \eqref{e:quasilinear} as $c_k(x,v):=c_k(\omega,x+H(x)+v,\nabla_\Sigma(x+H(x)+v))$.
 Then \eqref{e:remainder-M} and \eqref{e:quasilinear} give 
\begin{align*}
R(x,v_1) -R(x,v_2) &= 
\mathcal{M}_\Sigma(x+H(x)+v_1)-L_\Sigma v_1-\Big(\mathcal{M}_\Sigma(x+H(x)+v_2)-L_\Sigma v_2\Big)
\\&=\sum_{k=0}^2 c_k(x,v_1)\cdot \nabla_\Sigma^k (x+H(x)+v_1) - \sum_{k=0}^2 c_k(x,v_2) \cdot \nabla_\Sigma^k (x+H(x)+v_2)\\
&= \sum_{k=0}^2 \Big(c_k(x,v_1)\nabla_\Sigma^k (v_1-v_2) + \left(c_k(x,v_1)-c_k(x,v_2)\right)\nabla_\Sigma^k (x+H(x)+v_2)\Big).
\end{align*}
By the first bound in \eqref{eq:u0}, we infer that
$$
\sum_{k=0}^2 \norm{\nabla_\Sigma^k(x+H(x)+v_i)}{C^{0,\alpha}(Q_j(\tau))}\leq C \left(r(\tau)+ \norm{v_i}{C^{2,\alpha}(Q_j(\tau))}\right)\qquad \text{for }i=1,2.
$$
Therefore, using again the first bound in \eqref{eq:u0} together with \eqref{eq:stima-x_q}, the smoothness of the coefficients $c_k$ gives that for $i=1,2$ and $k=0,1,2$
\begin{align*}
\|c_k(x,v_i)\|_{C^{0,\alpha}(Q_j(\tau))}&\leq C(r(\tau) + \|v_i\|_{C^{2,\alpha}(Q_j(\tau))}),\\[1ex]
\|c_k(x,v_1)-c_k(x,v_2)\|_{C^{0,\alpha}(Q_j(\tau))}&\leq C\|v_1-v_2\|_{C^{2,\alpha}(Q_j(\tau))}.
\end{align*}
Moreover, we have $\| \nabla_\Sigma^k (v_1-v_2)\|_{C^{0,\alpha}(Q_j(\tau))} \leq C \|v_1-v_2\|_{C^{2,\alpha}(Q_j(\tau))}$, for $k=0,1,2$. Combining all the previous estimates, we get 
\be\label{eq:stimaR}
\|R(x,v_1)- R(x,v_2)\|_{C^{0,\alpha}(Q_j(\tau))}
\leq C\left( r(\tau)+\sum_{i=1}^2\norm{v_i}{C^{2,\alpha}(Q_j(\tau))} \right) \norm{v_1-v_2}{C^{2,\alpha}(Q_j(\tau))},
\ee
concluding the estimate of the remainder $R(x,v)$.

We next turn to the nonlinear term $\hat N_1$. Set
\begin{align*}
a_i(x,v)&:=a_i(\omega,x+H(x)+v,D(x+H(x)+v)),\quad \text{for $i=1,3$},\\
a_2(x,v)&:=a_2(\omega,x+H(x)+v,D(x+H(x)+v), D^2(x+H(x)+v)).
\end{align*}
  By the definition $\hat N_1(u,w)=a_1\cdot Dw+a_2w+a_3\mathcal M_\Sigma(u)$ in \eqref{e:hat-N},
\be\label{eq:expansion-hat-N}
\begin{aligned}
\hat{N}_1(&x+H(x)+v_1, w(v_1)) - \hat{N}_1(x+H(x)+v_2,w(v_2))
\\&= (a_1(x,v_1)-a_1(x,v_2))\cdot D w(v_2) +  \left(a_3(x,v_1)-a_3(x,v_2)\right)\mathcal{M}_\Sigma(x+H(x)+v_2)\\
&\quad + a_1(x,v_1)\cdot D(w(v_1)-w(v_2)) + a_3(x,v_1)(\mathcal{M}_\Sigma(x+H(x)+v_1) - \mathcal{M}_\Sigma(x+H(x)+v_2))\\
&\quad + \left(a_2(x,v_1)-a_2(x,v_2)\right)w(v_2) +a_2(x,v_1)(w(v_1)- w(v_2)).
\end{aligned}
\ee
Since the coefficients $a_i$ are smooth and vanish at the zero section, \eqref{eq:global-estimate-second-jet} and the smallness of $v_1$ and $v_2$ imply that, for $i=1,2,3$ and $\ell=1,2$,
\begin{align*}
\norm{a_{i}(x,v_\ell)}{C^{0,\alpha}(Q_j(\tau))}&\leq C(r(\tau) + \norm{v_\ell}{C^{2,\alpha}(Q_j(\tau))}),\\
\norm{a_{i}(x,v_1)-a_i(x,v_2)}{C^{0,\alpha}(Q_j(\tau))} &\leq C \norm{v_1-v_2}{C^{2,\alpha}(Q_j(\tau))}.
\end{align*} 
By the local Lipschitz bound for $\mathcal{M}_\Sigma: C^{2,\alpha}\to C^{0,\alpha}$ (see \eqref{e:quasilinear}), and since $w(v_1)-w(v_2)=v_1'-v_2'$, we get
\begin{align*}
\norm{\mathcal{M}_\Sigma(x+H(x)+v_1) - \mathcal{M}_\Sigma(x+H(x)+v_2)}{C^{0,\alpha}(Q_j(\tau))}&\leq C \norm{v_1-v_2}{C^{2,\alpha}(Q_j(\tau))},\\
\norm{w(v_1)-w(v_2)}{C^{1,\alpha}(Q_j(\tau))}&\leq C \norm{v_1-v_2}{C^{2,\alpha}(Q_j(\tau))}.
\end{align*}
Exploiting the previous estimates for $v=0$ and using \eqref{eq:u0}, \eqref{eq:Mu0}, together with $w(v_i)=w(0)+v_i'$, by the triangle inequality we deduce that
\bea 
\|\mathcal M_\Sigma(x+H(x)+v_i)\|_{C^{0,\alpha}(Q_j(\tau))}
+ \|w(v_i)\|_{C^{1,\alpha}(Q_j(\tau))} \leq C\Big(A(\tau)+\norm{v_i}{C^{2,\alpha}(Q_j(\tau))}\Big).
\eea
 Substituting these estimates into \eqref{eq:expansion-hat-N}, we obtain 
\be\label{eq:stimaNvera2}
\begin{aligned}
\| \hat{N}_1(x+H(x)+v_1,w(v_1))&- \hat{N}_1(x+H(x)+v_2,w(v_2)) \|_{C^{0,\alpha}(Q_j(\tau))}\\
&\leq C \Big( r(\tau) + \norm{v_1}{C^{2,\alpha}(Q_j(\tau))} + \norm{v_2}{C^{2,\alpha}(Q_j(\tau))} \Big) \norm{v_1-v_2}{C^{2,\alpha}(Q_j(\tau))},
\end{aligned}
\ee
where we used that $A\leq C r^{p-1}\le Cr$ by \eqref{eq:expansion} and \eqref{eq:rcompreso}. 
Combining \eqref{eq:stimaR} and \eqref{eq:stimaNvera2}, and using the boundedness of $\Pi^\perp$ in H\"older spaces, we conclude \eqref{eq:control-C2}. 
\end{proof}

By combining \cref{lem:err-secondjets} and \cref{lem:err-secondjets2}, we can prove \cref{prop:construction-of-vq}.
\begin{proof}[Proof of \cref{prop:construction-of-vq}]
    Let $\eta$ be as in \eqref{eq:eta} and let $G_j$ be the linear operator given by the inverse of the problem \eqref{equation:v} with $T=T_j$, namely $G_j F=v$ if and only if $v$ solves \eqref{equation:v}.
     Set $R:=2C_{\rm S}C_1$, with $C_{\rm S}$ and $C_1$ as in \cref{lem:elliptic,lem:err-secondjets}, respectively. 
    We want to apply the contraction mapping theorem to  $\mathcal{T}_q(v):=G_jE^\perp_q(v)$ on the closed ball
    \be\label{e:space-contraction}
    \mathcal{B}_R:=\{ v \in C^{2,\alpha}(Q_j; \V) : v(t)\in K_\Sigma^\perp, \,\ \text{$v$ satisfies \eqref{eq:bcv} and   $\|v\|_{C^{2,\alpha}_\eta(Q_j)}\leq R$} \},
    \ee 
    endowed with the metric induced by the $C^{2,\alpha}_\eta(Q_j)$-norm. For fixed $j$ and $q$, $\eta$ has a positive minimum and a
  finite maximum on $I_j$. Hence this norm is equivalent to the usual H\"older norm and $\mathcal B_R$ is complete.
   
    In fact, if we show that $\mathcal{T}_q$ is a contraction map on $\mathcal{B}_R$, the contraction mapping theorem implies the existence of a unique fixed point $v_q\in\mathcal{B}_R$ such that $$v_q=\mathcal{T}_q(v_q)=G_jE^\perp_q(v_q),$$ equivalently $v_q$ solves \eqref{e:proto-v-construction} and satisfies \eqref{eq:estimate-sc}. 
    
    We proceed by checking the contraction assumption on $\mathcal{T}_q$. First, if $v\in\mathcal{B}_R$, then the definition of the $C^{2,\alpha}_\eta$-norm in \eqref{eq:wnorm} gives, for every $\tau \in I_j$, $$\|v\|_{C^{2,\alpha}(Q_j(\tau))}\leq \|v\|_{C^{2,\alpha}_\eta(Q_j)}\eta(\tau)\le  R\eta(\tau)=Rr_q(\tau)A_q(\tau)\leq CR\rho^3,$$ 
where we used that $A_q\leq Cr_q^2$ by \eqref{eq:expansion} and that $r_q\le 2\rho$ by \eqref{eq:rcompreso}. For
  $v_1,v_2\in\mathcal B_R$, we divide \eqref{eq:control-C2} by $\eta(\tau)$ and take the supremum over $\tau\in I_j$
  to obtain 
$$\|E^\perp_q(v_1)- E^\perp_q(v_2)\|_{C_\eta^{0,\alpha}(Q_j)}\leq C_{2}( 2\rho+2CR\rho^3 )\norm{v_1-v_2}{C_\eta^{2,\alpha}(Q_j)}.$$
Here we can use \eqref{eq:control-C2} since, upon decreasing $\rho$ if necessary, $\|v_i\|_{C^{2,\alpha}(Q_j(\tau))}\le CR\rho^3\le \delta_2$ for every $\tau\in I_j$.
Therefore, by the Schauder estimates \eqref{eq:ellest}, we obtain
\bea
\|\mathcal{T}_q(v_1)- \mathcal{T}_q(v_2)\|_{C_\eta^{2,\alpha}(Q_j)}&\leq C_{\rm S}\|E^\perp_q(v_1)- E^\perp_q(v_2)\|_{C_\eta^{0,\alpha}(Q_j)}.
\eea
Combining the previous estimates and decreasing $\rho$ further if necessary, so that $C_{\rm S}C_2(2\rho+2CR\rho^3)\le 1/2$, we obtain
\be\label{eq:contraction}
\|\mathcal{T}_q(v_1)- \mathcal{T}_q(v_2)\|_{C^{2,\alpha}_\eta(Q_j)} \leq \frac12\norm{v_1-v_2}{C^{2,\alpha}_\eta(Q_j)}.
\ee
On the other hand, by \eqref{eq:ellest} and \eqref{eq:control-C1}, we get $$\|\mathcal{T}_q(0)\|_{C^{2,\alpha}_\eta(Q_j)}\leq C_{\rm S}\|E^\perp_q(0)\|_{C^{0,\alpha}_\eta(Q_j)}\leq C_{\rm S}C_1=\frac R2.$$ 
Thus, for every $v\in\mathcal{B}_R$, we infer that 
\bea
\|\mathcal{T}_q(v)\|_{C^{2,\alpha}_\eta(Q_j)}\leq \|\mathcal{T}_q(v)-\mathcal{T}_q(0)\|_{C^{2,\alpha}_\eta(Q_j)}+\|\mathcal{T}_q(0)\|_{C^{2,\alpha}_\eta(Q_j)}\leq \frac12 \norm{v}{C^{2,\alpha}_\eta(Q_j)}+\frac R2\leq R,\eea
Since the operator $G_j$ preserves the required orthogonality and imposes the boundary conditions, $\mathcal{T}_q$ maps $\mathcal{B}_R$ into itself. Therefore, by \eqref{eq:contraction}, $\mathcal{T}_q$ is a contracting map on $\mathcal{B}_R$, as we claimed.
\end{proof}
\subsection{The central error induced by the orthogonal construction}
Given $q\in\mathcal{Q}_j$, let $v_q$ be the function constructed in \cref{prop:construction-of-vq}, and consider $z_q, x_q, r_q$ and $A_q$ as above. Let us recall the central error arising from the decomposition in \cref{sec:decomposed}
\be\label{e:central-error}
E^T_q:= \frac{1}{m}\Pi^T\left( R(x_q,v_q) -  \hat{N}_1(x_q+H(x_q)+v_q,w_q(v_q))\right) + \nabla g(z_q)-\nabla g(x_q),
\ee
where $w_q(v):=x'_q + DH(x_q)[x'_q] + v'$, while $R$ and $\hat{N}_1$ are defined in \eqref{e:remainder-M} and \eqref{e:hat-N} respectively. By combining  \eqref{eq:stimaR} with $R(x_q,0)\equiv0$, we get 
$$\|R(x_q,v_q)\|_{C^{0,\alpha}(Q_j(\tau))}\leq C\Big(r_q(\tau)+\|v_q\|_{C^{2,\alpha}(Q_j(\tau))}\Big)\|v_q\|_{C^{2,\alpha}(Q_j(\tau))}\quad \text{for every }\tau \in I_j.$$
Similarly, \eqref{eq:stimaNvera} and \eqref{eq:stimaNvera2} give, for every $\tau \in I_j$,
\begin{align*}
\|\hat{N}_1(x_q+H(x_q)+v_q,&\, w_q(v_q))\|_{C^{0,\alpha}(Q_j(\tau))}\\
&\leq C\Big(r_q(\tau)+\|v_q\|_{C^{2,\alpha}(Q_j(\tau))}\Big)\|v_q\|_{C^{2,\alpha}(Q_j(\tau))}+Cr_q(\tau)A_q(\tau)\\
&\leq Cr_q(\tau)A_q(\tau),
\end{align*}
where the second inequality follows from 
$\|v_q\|_{C^{2,\alpha}(Q_j(\tau))}\leq Rr_q(\tau)A_q(\tau)$, by \eqref{eq:estimate-sc}. 
For the remaining gradient difference in \eqref{e:central-error}, finite dimensionality and \eqref{eq:stimanabla-nabla} give, for every $\tau\in I_j$,
$$
\|\nabla g(x_q)-\nabla g(z_q)\|_{C^{0,\alpha}(Q_j(\tau))}
\leq C\|\nabla g(x_q)-\nabla g(z_q)\|_{C^{0,\alpha}(I_j(\tau);K_\Sigma)}
\leq Cr_q(\tau)A_q(\tau).
$$
By combining the above three estimates, we conclude that
\be\label{e:conclusion-errz}
\|E^T_q\|_{C^{0,\alpha}(Q_j(\tau))}\leq C_\ast r_q(\tau)A_q(\tau),\quad\text{for every }\tau \in I_j,\ee 
for some universal constant $C_\ast>0$ (see \cref{remark:universal}).
Here we used the boundedness of $\Pi^T$ and the equivalence of the corresponding norms on $K_\Sigma$.

\subsection{Choosing the perturbation \texorpdfstring{$q\in\mathcal{Q}_j$}{q}}
Given $q\in\mathcal{Q}_j$, we set
\be\label{eq:map-s}(\mathcal{S} q)(t):=\frac{E^T_q(t)}{r_q(t)A_q(t)},\qquad \text{for }t\in I_j.\ee 
Notice that the denominator above is strictly positive by \cref{rem:Arpositive}.

We now prove that $\mathcal S$ has a fixed point. The identity $\mathcal Sq=q$ is equivalent to $r_qA_q q=E^T_q$ on $I_j$.
In particular, for such a choice of $q$, the equation \eqref{eq:zODE} associated to the reference central curve agrees with the central equation \eqref{e:proto-z} wherever $\chi(z_q)=1$. Together with the orthogonal equation, this yields a solution of \eqref{eq:main} on that region (see \cref{s:finite-cylinder} below).

In the following lemma, we establish a uniform H\"older bound for $\mathcal{S}q$.

\begin{lemma}\label[lemma]{lem:schauder-fixed}
Under assumptions \ref{assumption-1}-\ref{assumption-6}, let $z_q, x_q, r_q, A_q$ be as above and let $v_q$ be as in \cref{prop:construction-of-vq}. Then, there exists a universal constant $M>0$ (see \cref{remark:universal}) such that
$$\|\mathcal{S}q\|_{C^{0,\alpha}(I_{j})}\leq M,
\quad\text{for every $q\in\mathcal{Q}_{j}$.}
$$
\end{lemma}
\begin{proof}
Let $\eta$ be as in \eqref{eq:eta} and fix $\tau \in I_j$. By \eqref{eq:eta'}, we have
$$
\abs{(\eta^{-1})'}=\frac{\abs{\eta'}}{\eta^{2}}\le
\frac{C\rho}{\eta}\quad \text{on } I_j(\tau).
$$
 By \eqref{eq:slow2}, $\eta$ is comparable to $\eta(\tau)$ on $I_j(\tau)$, so
$$\norm{\eta^{-1}}{C^{0,\alpha}(I_j(\tau))}\leq \frac{C}{\eta(\tau)}.$$ By combining this H\"{o}lder estimate with \eqref{e:conclusion-errz}, it follows that 
$$\norm{\mathcal{S}q}{C^{0,\alpha}(I_j(\tau))}\leq CC_\ast$$ by a simple product rule in H\"{o}lder spaces. 
The conclusion follows once we extend this local estimate to the whole interval $I_j$. 
First, $$\norm{\mathcal{S} q}{L^\infty(I_j)}=\sup_{\tau \in I_j}\norm{\mathcal{S} q}{L^\infty(I_j(\tau))}\le CC_\ast.$$
Second, if $\tau,s\in I_j$ satisfy $\abs{\tau-s}<1$, then both times belong to $I_j(\tau)$ and the local H\"{o}lder estimate applies; if $\abs{\tau-s}\ge1$, then
$$
|(\mathcal{S}q)(\tau)-(\mathcal{S}q)(s)| \leq 2 \norm{\mathcal{S} q}{L^\infty(I_j)} \leq 2 CC_\ast |\tau-s|^\alpha.
$$
Thus, the conclusion follows by taking $M:=3CC_\ast$.
\end{proof}

\begin{remark}[Order of choice of constants]\label[remark]{rem:order}
Recalling the definition of universal constant from \cref{remark:universal}, the constants arising in the previous sections are fixed in the following order.
\begin{enumerate}
\item[(i)] Take the constants $\theta$, $\rho_L$, $c_L$ from \cref{lemma:loj}, the constants in the bounds for $g$, $H$ in \eqref{eq:expansion} and \eqref{eq:estimatesH}, the spectral
gap $\gamma_0$ from \eqref{e:condizione-gamma0}, and the elliptic constant $C_{\rm S}$ from \eqref{eq:ellest}.

\item[(ii)] Determine the universal constants $C_1,C_2,\delta_2$ from \cref{lem:err-secondjets} and \cref{lem:err-secondjets2}. Set $R:=2C_{\rm S}C_1$, and determine $C_\ast$ from \eqref{e:conclusion-errz} and $M$ from \cref{lem:schauder-fixed}. These constants are independent of the choices of $\rho$ and $\Lambda$, provided that $0<\rho <\rho_0$, $\Lambda>0$ and
$\Lambda\rho\le\frac14$, where $\rho_0$ is a universal constant.

\item[(iii)] Set $\Lambda :=M$ and choose $0<\rho\le\rho_0$ such that $\Lambda\rho\le \frac14$, in accordance with \eqref{eq:rho} in assumption \ref{assumption-2}. 
\item[(iv)] Choose the energy level $g_0$, the terminal points $\xi_j$, the cutoff $\chi$, and the time $T_j$ in accordance with assumptions \ref{assumption-3}, \ref{assumption:xi_j}, \ref{ass5} and \ref{assumption-6}.
\end{enumerate}
\end{remark}

In the next proposition we prove that $\mathcal{S}$ has a fixed point.
\begin{proposition}\label[proposition]{lem:schauder-fixed2}
With the choices in \cref{rem:order}, in particular $\Lambda=M $, the map $\mathcal{S}$ defined by \eqref{eq:map-s}
  has a fixed point $q_j\in\mathcal{Q}_j$. 
\end{proposition}

\begin{proof}
    With the choice $\Lambda=M$ in the definition of $\mathcal{Q}_j$ (see assumption \ref{assumption-6}), by \cref{lem:schauder-fixed} we have 
$\|\mathcal{S}q\|_{C^{0,\alpha}(I_{j})}\leq M= \Lambda$ for every $q\in\mathcal{Q}_{j}$. In particular, $\mathcal{S}(\mathcal{Q}_j)\subset \mathcal{Q}_j$.  
The set $\mathcal{Q}_j$ is a non-empty and convex subset of $C^0(I_j;K_\Sigma)$ endowed with the uniform norm. The uniform $C^{0,\alpha}$ bound implies that $\mathcal Q_j$ is bounded and equicontinuous. Since the $C^{0,\alpha}$ norm is lower semicontinuous with respect to uniform convergence, $\mathcal Q_j$ is also closed in $C^0(I_j;K_\Sigma)$.

Thus, since $K_\Sigma$ is finite dimensional, by the Ascoli-Arzel\`a theorem, $\mathcal Q_j$ is compact in $C^0(I_j;K_\Sigma)$.
 To apply Schauder's fixed point theorem, it
  remains to prove continuity in the uniform topology.

To prove this continuity, let $q_n\to q$ uniformly on $I_j$, with $q_n,q\in\mathcal Q_j$. We need to prove that $\mathcal{S}q_n\to \mathcal{S}q$ uniformly in $I_j$.
For simplicity, we denote by $z_n,x_n,r_n,A_n,v_n,\eta_n$ the quantities associated with $q_n$, and by $z,x,r,A,v,\eta$ those associated with $q$. We divide the analysis according to the different variables of the equation.
\begin{enumerate}
\item[(i)] Central curve $z_n$. Since $\|q_n\|_{L^\infty(I_j)}\le \Lambda$ for every $n$, the corresponding right-hand sides in \eqref{eq:zODE} are uniformly Lipschitz in the spatial variable and converge uniformly as $n\to+\infty$. Gr\"onwall's lemma applied backward from the common terminal value $z_n(0)=z(0)=\xi_j$ yields $z_{n}\to z$ uniformly on $I_{j}$. The equation \eqref{eq:zODE} then gives $z_{n}'\to z'$ uniformly, and consequently $r_{n},A_{n}, \eta_n$ converge to $r,A,\eta$ uniformly as well.
\item[(ii)]
The variable $x_n$. By the definition of $x_n$ and $x$ through the formula \eqref{eq:expresion-x-from-z}, the uniform convergence $z_n\to z$ implies that $x_{n}\to x$ uniformly on $I_j$. Moreover, since $x_{n}'=m(x_{n}-z_{n})$ and
$x_{n}''=m(x_{n}'-z_{n}')$, we conclude that $x_n\to x$ in $C^{2}(I_{j})$.
\item[(iii)]
The orthogonal variable $v_n$. By \eqref{eq:estimate-sc} and the convergence of $r_n,A_n$ to $r,A$, we get that $v_n$ is bounded in $C^{2,\alpha}(Q_j(\tau))$, for every $\tau\in I_j$. Therefore, for $\beta \in (0,\alpha)$, there exists a subsequence of $\{v_n\}$ which converges to some $\widetilde v$ in $C^{2,\beta}(Q_j)$. Moreover, since $x_n\to x$ in $C^2(I_j)$, the analyticity of $H$ implies that $x_n+H(x_n)+v_n\to x+H(x)+\widetilde v$ in $C^2(Q_j)$. 
The smoothness of the coefficients $a_i$ allows us to pass to the limit in \eqref{e:proto-v-construction}. Thus
    $\widetilde v$ solves the limiting equation, satisfies \eqref{eq:bcv}, and $\widetilde v(t)\in K_\Sigma^\perp$ for every $t\in I_j$. 

Given $\tau \in I_j$, on each cylinder $Q_j(\tau)$ we can use \eqref{eq:estimate-sc}. Thus, the uniform convergence of second order derivatives and the lower semicontinuity of the H\"older seminorm imply 
$$\norm{\widetilde v}{C^{2,\alpha}(Q_j(\tau))}\le  \liminf_{n\to+\infty}\norm{v_n}{C^{2,\alpha} (Q_j(\tau))}\le \liminf_{n\to+\infty}R\eta_n(\tau) =R\eta(\tau),$$
since $\eta_n \to \eta$ uniformly. By the arbitrariness of $\tau$, we obtain that $\widetilde v\in\mathcal B_{R}$ (see \eqref{e:space-contraction}). 
Uniqueness in the ball associated with $q$, proved in \cref{prop:construction-of-vq}, gives $\widetilde v\equiv v$. This implies the convergence of the whole sequence $\{v_n\}$ to $v$ in $C^{2,\beta}(Q_j)$.
\item[(iv)] The central errors. Recalling the definition of the central error term in \eqref{e:central-error}, the previous convergence results imply $E^T_{q_n} \to E^T_q$ uniformly on $I_j$. For fixed $j$,
    the continuous function $\eta$ is strictly positive on the compact interval $I_j$ by \cref{rem:Arpositive}. Hence
    $\min_{I_j}\eta_n\ge\tfrac12\min_{I_j}\eta>0$ for all large $n$, and $\eta_n^{-1}\to\eta^{-1}$ uniformly. It
    follows that
$$
\mathcal{S}q_{n}= E^T_{q_{n}}\eta_{n}^{-1}\to E^T_q\eta^{-1}=\mathcal{S}q\quad \text{uniformly on $I_j$}.
$$
Notice that no uniform lower bound on $\eta$ with respect to $j$ is needed.
\end{enumerate}
This proves the continuity of $\mathcal S$ and concludes
the proof.
\end{proof}

\subsection{Solutions on finite backward cylinders}\label{s:finite-cylinder}
The following corollary combines the two fixed point arguments in \cref{prop:construction-of-vq} and \cref{lem:schauder-fixed2} to construct solutions of \eqref{eq:main} on finite backward cylinders. Notice that the terminal point $\xi_j$ of the central curve $z_j$ is prescribed, whereas \cref{lem:trovare-endpoint} selects a time $t_j$ at which the central curve reaches the level $g=g_0$.

\begin{corollary}\label[corollary]{prop:finite}
 With the choices in \cref{rem:order},
  for every $j\in\N$ there exist $q_{j}\in\mathcal{Q}_{j}$ and $t_{j}\in(-T_{j}+4,0)$ such that the following holds.
Let $z_j,x_j,r_j,A_j$ be the functions associated with $q_j$ in \cref{section:construction-introduction}, and let
$v_j$ be as in \cref{prop:construction-of-vq}. Then $u_{j}:=x_j+H(x_j)+v_{j}$ is a
$C^{2,\alpha}$ solution of the elliptic equation \eqref{eq:main} on $[t_{j},0]\times\Sigma$. Moreover:
\begin{enumerate}[(i)]
\item $g(z_{j}(t_{j}))=g_{0}$ and $z_{j}(0)=\xi_j$;\label{point1} 
\item $z_{j}'=-\nabla g(z_{j})+ E^T_{q_j}$ on $[t_{j},0]$, where $E^T_{q_j}=r_jA_jq_j$ is the central error in 
\eqref{e:central-error};\label{point2}
\item \label{point3} \eqref{eq:slow1}, 
\eqref{eq:slow3}, \eqref{eq:stima-x_q} and 
\eqref{eq:estimate-sc} hold, with constants independent of $j$, and \be\label{eq:normqjboudned}\norm{q_j}{C^{0,\alpha}(I_j)}\leq\Lambda.\ee 
\end{enumerate}
\end{corollary}
\begin{proof}
For every $j\in\N$, use \cref{lem:schauder-fixed2} to choose
$q_j\in\mathcal{Q}_j$ such that $\mathcal{S} q_j=q_j$, and set $t_j:=t_{q_j}$ as in
\cref{lem:trovare-endpoint}. In particular, $t_j\in(-T_j+4,0)$.

By \eqref{eq:zODE}, we have $z_j(0)=\xi_j$. 
Moreover, by \cref{lem:trovare-endpoint}, $g(z_j(t_j))=g_0$ and $r_j<\rho/2$ on $[t_{j},0]$. In particular, point \ref{point1} holds. 

On the other hand, since $z_j(t)\in B_{\rho}$ for every $t\in[t_j,0]$, we have $\chi(z_j)=1$ on $[t_{j},0]$. 
Since $\mathcal{S}q_j=q_j$, the equation \eqref{eq:zODE} gives
$$
z_{j}'=-\nabla g(z_{j})+r_{j}A_{j}q_{j}=-\nabla g(z_{j})+ E^T_{q_j} \quad \text{on $[t_{j},0]$},
$$
which proves point \ref{point2}.

By \cref{prop:construction-of-vq}, $v_j$ satisfies the orthogonal equation \eqref{e:proto-v} on $I_j\times\Sigma$. Together with the central equation \eqref{e:proto-z} satisfied by $z_j$ on $[t_j,0]$, the decomposition in \cref{sec:decomposed} shows that $u_j:=x_j+H(x_j)+v_j$ solves \eqref{eq:main} on $[t_j,0]\times\Sigma$.
Finally, the estimates in point \ref{point3} follow from the corresponding estimates applied to $q_j$, while the bound \eqref{eq:normqjboudned} follows from $q_j\in\mathcal{Q}_j$ and the definition of $\mathcal{Q}_j$ in \eqref{eq:Sj}.
\end{proof}
\section{Conclusion of the construction}\label{sec6}
In this section we construct a slowly converging solution of the elliptic equation \eqref{eq:main}, which establishes \cref{thm1} in the elliptic case. We show the following proposition.
\begin{proposition}\label[proposition]{prop1}
    If $K_\Sigma$ is not sub-integrable, then \eqref{eq:main} admits a smooth solution satisfying \eqref{eq:u-conv-to-0} and \eqref{eq:intro-lower}.
\end{proposition}

\subsection{Construction of a slowly converging solution}\label{sec:conclusion}
In the following lemma we show that, after translating the solutions $u_j$ constructed in \cref{prop:finite}, we obtain a smooth solution of \eqref{eq:main} that converges slowly to zero at infinity.

\begin{lemma}\label[lemma]{prop:ultima}
    Under assumptions \ref{assumption-1}-\ref{assumption-6}, let $u_j$ and $t_j$ be as in \cref{prop:finite}, and set $\hat u_j(t):=u_j(t-\hat t_j)$, where $\hat t_j:=-t_j$. Then, after passing to a subsequence, for every $\beta\in(0,\alpha)$ we have  $$\hat u_j\to \hat u\quad\text{in }C^{2,\beta}_{\text{loc}}([0,+\infty)\times \Sigma;\V),\quad\text{as }j\to+\infty,$$ where $\hat u\in C^{\infty}((0,+\infty)\times \Sigma;\V)$ solves \eqref{eq:main} on $(0,+\infty)$. Moreover, $\hat u(t)\to 0$  in the sense of \eqref{eq:u-conv-to-0}, and, for some constant $c>0$, we have
    \begin{equation}\label{eq:lowerbound}
\lVert \hat u(t)\rVert_{L^2(\Sigma)}\ge c(1+t)^{-1/(p-2)}\qquad\text{for every }t\geq 0.
\end{equation} In particular, $\hat u$ does not decay exponentially.
\end{lemma}
 \begin{proof}
    We divide the proof into four steps. 

    \smallskip
    \noindent\textit{Step 1. Time translation and interval lengths.} First, for every $j\in\N$, let $q_j\in\mathcal{Q}_j$, $t_j\in(-T_j+4,0)$, and $z_j, x_j, r_j, A_j,v_j$ be as in \cref{prop:finite}.

We proceed by translating the time interval $[t_j,0]$ onto $[0,\hat{t}_j]$, with $\hat{t}_j:=-t_j$, by setting $\hat q_j(t):=q_j(t-\hat t_j)$, and define $\hat z_j,\hat x_j,\hat v_j,\hat r_j,\hat A_j$ analogously. 
Since \eqref{eq:main} is autonomous, $\hat u_j$ solves the same equation on the translated cylinder.

By point \ref{point1} in \cref{prop:finite}, we know that \be\label{eq:translated-bc}
g(\hat{z}_{j}(0))=g_{0}>0\qquad \text{and}\qquad \hat{z}_j(\hat{t}_j)=\xi_j.
\ee In particular, since $g$ is continuous and $g(0)=0$, there exists a constant $\delta_0>0$ such that  
$$
\hat{r}_j(0)=|\hat z_j(0)|\ge \delta_0\quad\text{for every }j\in\N.
$$
Combining \eqref{eq:expansion} with \eqref{eq:slow1}, gives 
\bea\label{eq:ode-j-r}
|\hat{r}_j'|\leq |\hat{z}_j'| \leq \frac32 \hat{A}_j \leq C \hat{r}_j^{p-1}\qquad \text{on $[0,\hat{t}_j]$}.
\eea
Thus, for any $t \in [0, \hat{t}_j]$, integrating the inequality $\hat{r}_j'\geq -C \hat{r}_j^{p-1}$ over the interval $[0,t]$ and using that $\hat{r}_j(0)\ge\delta_0>0$, we obtain
\be\label{eq:asym}
\hat{r}_j(t)\geq \big(\delta_0^{-(p-2)}+C(p-2)t\big)^{-1/{(p-2)}}\quad\text{for $t\in[0,\hat t_j]$},\ee  
for every $j\in\N$. By \eqref{eq:translated-bc}, $\hat r_j(\hat t_j)=|\hat z_{j}(\hat t_j)|=|\xi_j|\to 0$ as $j \to +\infty$. Thus, evaluating \eqref{eq:asym} at $t=\hat t_j$, we obtain 
\be\label{eq:limitt}\hat t_j\to+\infty\quad\text{as }j\to+\infty.\ee
    
    \smallskip
    \noindent\textit{Step 2. Compactness and regularity.} 
  
      By \eqref{eq:rcompreso}, \eqref{eq:expansion}, point \ref{point3} of \cref{prop:finite}, the translated functions
  have uniform local H\"older bounds. In view of \eqref{eq:limitt}, a diagonal argument gives a single subsequence such that, for every $0<\beta<\alpha$, the following holds.
    \begin{itemize}
        \item The sequence $\{\hat{q}_j\}$ is uniformly bounded in $C^{0,\alpha}([0,\hat{t}_j];K_\Sigma)$ by \eqref{eq:normqjboudned}, then $\hat q_j \to \hat q$ in $C^{0,\beta}_{\text{loc}}([0,+\infty);K_\Sigma)$, for some $\hat q\in C^{0,\alpha}_{\text{loc}}([0,+\infty);K_\Sigma)$.
        \item The sequence $\{\hat{z}_j\}$ is uniformly bounded in $C^{1,\alpha}([0,\hat{t}_j];K_\Sigma)$ by \eqref{eq:slow3}, then $\hat{z}_j\to \hat{z}$ in $C^{1,\beta}_{\text{loc}}([0,+\infty);K_\Sigma)$, for some $\hat z\in C^{1,\alpha}_{\text{loc}}([0,+\infty);K_\Sigma)$.
        \item The sequence $\{\hat x_j\}$ is uniformly bounded in $C^{2,\alpha}([0,\hat{t}_j];K_\Sigma)$ by \eqref{eq:stima-x_q}, then $\hat x_j\to \hat x$ in $C^{2,\beta}_{\text{loc}}([0,+\infty);K_\Sigma)$, for some $\hat x\in C^{2,\alpha}_{\text{loc}}([0,+\infty);K_\Sigma)$. 
        \item The sequence $\{\hat v_j\}$ is uniformly bounded in $C^{2,\alpha}([0,\hat{t}_j]\times \Sigma;\V)$ by \eqref{eq:estimate-sc}, then $\hat v_j\to \hat v$ in $C^{2,\beta}_{\text{loc}}([0,+\infty)\times \Sigma; \V)$, for some $\hat v\in C^{2,\alpha}_{\text{loc}}([0,+\infty)\times \Sigma; \V)$.
    \end{itemize}
 By lower-semicontinuity of the H\"{o}lder seminorm, the limiting functions 
 inherit the same regularity as the approximating sequences. Moreover, passing to the limit as $j\to+\infty$, 
 the estimates \eqref{eq:normqjboudned}, \eqref{eq:slow3}, \eqref{eq:stima-x_q}, \eqref{eq:estimate-sc} hold for the limiting functions on $[0,+\infty)$ with the same constants, with the intervals $I_j(\tau)$ replaced by
$(\tau-1,\tau+1)\cap[0,+\infty)$.
 Denoting by $\hat{r}:=|\hat z|$ and $\hat{A}:=|\nabla g(\hat z)|$ the sizes associated to $\hat z$. Passing to the limit in points \ref{point1} and \ref{point2} in \cref{prop:finite}, we also obtain that $\hat z'=-\nabla g(\hat z)+\hat r \hat A \hat{q}$ and $g(\hat z(0))=g_0>0$.

 The convergence of $\hat x_j$ and $\hat v_j$, together with the smoothness of $H$, gives $$\hat u_j\to\hat u:=\hat{x}+ H(\hat{x})+\hat{v}\quad\text{in }C^{2,\beta}_{\text{loc}}([0,+\infty)\times \Sigma;\V),$$ where $
    \hat{u}\in C^{2,\alpha}_{\text{loc}}([0,+\infty)\times \Sigma;\V)$. 
    Since each $\hat u_j$ solves \eqref{eq:main} on $[0,\hat t_j]$ (see \cref{prop:finite}), passing to the limit in the equation implies that $\hat u$ is also a solution of \eqref{eq:main} on $[0,+\infty)\times\Sigma$.

  The uniform smallness of $\hat u_j$ in $C^{2,\alpha}$ on unit cylinders passes to the limit. For $\rho$
  sufficiently small, the linearization at $\hat u$ is therefore uniformly elliptic. Interior Schauder estimates and
  bootstrapping yield $\hat u\in C^\infty((0,\infty)\times\Sigma;\V)$.

    \smallskip
    \noindent\textit{Step 3. Convergence to zero.} 
    Estimate \eqref{eq:stima-x_q} gives $|\hat x|\le C\hat r$ and $|\hat x'|\le C\hat A$. Combining these bounds with the finite dimensionality of $K_\Sigma$, \eqref{eq:estimate-sc} and \eqref{eq:estimatesH}, we obtain
\begin{equation*}
\lVert \hat u(t)\rVert_{C^{1}(\Sigma)}\le C \hat r(t),\qquad \lVert \hat u'(t)\rVert_{C^{0}(\Sigma)}\le C \hat A(t).
\end{equation*}
Since $\hat A \leq C \hat r^{p-1}$ by \eqref{eq:expansion}, in order to prove that $\hat u(t)\to0$ in the sense of \eqref{eq:u-conv-to-0}, it suffices to show that $\hat r(t)\to 0$ as $t\to+\infty$.  
    By point \ref{point2} of \cref{prop:finite}, the translated curve $\hat z_j$ satisfies
$\hat z_j'=-\nabla g(\hat z_j)
+\hat r_j\hat A_j\hat q_j$ on $[0,\hat t_j]$. Then, since $|\hat q_j|\le \Lambda$ on $[0,\hat t_j]$ (by \eqref{eq:normqjboudned}), and $\hat r_j\le2\rho$ (by \eqref{eq:rcompreso}), and $\Lambda\rho\le \frac14$ (by \eqref{eq:rho}), we deduce that the error term $\hat r_j\hat A_j\hat q_j$ satisfies 
$$
|\hat r_j(t) \hat A_j(t) \hat q_j(t) | \leq 2\rho \Lambda \hat A_j(t) \leq \frac12 \hat A_j(t) \quad \text{for every $t\in[0,\hat t_j]$}.
$$  
      As $g(\hat z_j)\ge g_j>0$  on $[0,\hat t_j]$ by \eqref{eq:gpositive}, we may apply \cref{lem:length}. Using the \L ojasiewicz inequality in \eqref{eq:Loj}, \eqref{eq:energy}, \eqref{eq:length} and $\hat z_j(\hat t_j)=\xi_j$, we obtain
$$(g(\hat z_j(t)))'\leq -\frac12 \hat A_j(t)^{2}\le-\frac12c_{L}^{2}(g(\hat z_j(t)))^{2(1-\theta)}\quad\text{for every }t\in[0,\hat t_j]$$
    and
\be\label{eq:secondapassa}|\hat z_j(t)-\xi_j|
\le \int_t^{\hat t_j}|\hat z_j'(s)|\,ds
\le C_L\bigl(g(\hat z_j(t))^\theta-g_j^\theta\bigr)
\quad\text{for every }t\in[0,\hat t_j],\ee where $C_L:=\frac{3}{c_L\theta}>0$.
Integrating the first inequality and using
$g(\hat z_j(0))=g_0$, we obtain
\be\label{eq:primapassa}g(\hat z_j(t))\le\Big(g_0^{-(1-2\theta)}+\tfrac12c_L^2(1-2\theta)t\Big)^{-1/(1-2\theta)}\quad\text{for every }t\in[0,\hat t_j].\ee
Now we pass to the limit as $j\to+\infty$ in \eqref{eq:secondapassa} and \eqref{eq:primapassa}: using that $\hat t_j\to+\infty$ by \eqref{eq:limitt} and that $\xi_j, g_j\to0$ by assumption \ref{assumption:xi_j}, we deduce
\begin{equation}\label{eq:zlength}
\abs{\hat z(t)}\le C_{L}\,g(\hat z(t))^{\theta}\quad\text{for every }t\ge0
\end{equation} and
\begin{equation}\label{eq:decay}
g(\hat z(t))\le\Big(g_{0}^{-(1-2\theta)}+\tfrac12c_{L}^{2}(1-2\theta)\,t\Big)^{-1/(1-2\theta)}\quad\text{for every }t\ge0.
\end{equation} 
The right-hand side in \eqref{eq:decay} converges to zero as $t\to +\infty$. 
The energy decay in \eqref{eq:decay}, together with the length estimate \eqref{eq:zlength}, yields $\hat r(t)\to0$ as $t \to +\infty$, with the polynomial upper bound 
\bea\label{eq:upperbound}
\hat{r}(t) \leq C(1+t)^{-\frac{\theta}{1-2\theta}}.
\eea
This concludes the proof of the convergence of $\hat u$ to zero.

    \smallskip
    \noindent\textit{Step 4. Slow convergence lower bound.} Finally, we conclude by showing that there exists a constant $c>0$ such that \eqref{eq:lowerbound} holds.
Recalling that \eqref{eq:stima-x_q} also holds for the limiting functions, we get $$|\hat x(t)-\hat z(t)|\le C\hat A(t)\le C\hat r(t)^2\quad\text{for every }t\in[0,+\infty),$$
where we used that $\hat A\le C\hat r^{p-1}\le C\hat r^2$ by \eqref{eq:expansion} and \eqref{eq:rcompreso}.
Since $\hat x(t) \in K_\Sigma$, $H(\hat x(t))\in K_\Sigma^\perp$, $\hat v(t) \in K_\Sigma^\perp$ for every $t\ge0$, we have $\Pi^T\hat u=\hat x$. Therefore, after decreasing $\rho$ if necessary,
$$
\lVert \hat u(t)\rVert_{L^2(\Sigma)} \geq |\hat x(t)|\ge |\hat z(t)|-|\hat x(t)-\hat z(t)| \geq \hat r(t) - C\hat r(t)^2 \geq \frac12 \hat{r}(t),
$$
where we used that $\hat r\le 2\rho$ by \eqref{eq:rcompreso}. Passing to the limit in \eqref{eq:asym}, we obtain 
$$
\hat r(t)\ge\big(\delta_0^{-(p-2)}+C(p-2)t\big)^{-1/(p-2)}\qquad \text{for every $t\geq 0$}.
$$
Combining the last two estimates, we conclude the proof of \eqref{eq:lowerbound}.
\end{proof}

\begin{remark}[The case $m<0$]\label[remark]{remark:m<0}
The construction in the previous sections extends to the case $m<0$ with minor modifications. For $m<0$, we use $g=(f-f(0))/m$ in \eqref{eq:zODE}. Given the reference central
curves $z=z_q$ as in \eqref{eq:zODE}, we recover $x=x_q$ by solving the equation $x'-mx=-mz$ forward in time, with the initial condition $x(-T_j)=z(-T_j)$. Arguing as in \cref{lem:average}, we obtain
  \begin{align*}
    x(t)&=e^{m(t+T_j)}z(-T_j)-m\int_{-T_j}^t e^{m(t-s)}z(s)\,ds,\\
    x'(t)&=-m\int_{-T_j}^t e^{m(t-s)}z'(s)\,ds.
  \end{align*}
Since $m<0$, the estimates in \cref{lem:xest} follow by the same
argument, provided that $\rho$ is sufficiently small with
respect to $|m|$.

Concerning the orthogonal elliptic problem \eqref{e:proto-v}, all the modes associated with $K_<$ are now stable (see \cref{sec:dyn-lin}). Accordingly, we replace
the terminal Cauchy conditions with
$$v_<(-T)=v_<'(-T)=0,$$ while keeping the Dirichlet conditions on $v_>$ unchanged.
By reflecting the time variable through $t\mapsto -T-t$, the problem reduces to the corresponding one with $|m|$. Then, the weighted Schauder estimate in \cref{lem:elliptic} applies with these boundary conditions and with $\gamma_0$ chosen according to \eqref{e:condizione-gamma0}, with $|m|$ in place of $m$.

With these modifications, the fixed point arguments in \cref{section:construction}
and the limiting argument in \cref{sec6} remain unchanged.
\end{remark}
Now we are ready to prove \cref{prop1}.
\begin{proof}[Proof of \cref{prop1}]
  The failure of sub-integrability provides the terminal points  $\xi_j$ as in \ref{assumption:xi_j}. Choose the parameters as in \cref{rem:order}, with the modifications in \cref{remark:m<0} if $m<0$. By \cref{prop:ultima}, the time translate
  $u(t):=\hat u(t+1)$ is smooth for $t\ge0$ and satisfies \eqref{eq:u-conv-to-0} and \eqref{eq:intro-lower}, with a
  possibly smaller constant $c$.
     \end{proof}

\begin{remark}[The role of non-sub-integrability]\label[remark]{rem:role-hyp}
The failure of sub-integrability enters the existence proof directly only through the choice of the terminal points $\xi_j\to0$, with $g_0>g_j:=g(\xi_j)>0$, of the reference central curves. Neither a preferred limiting direction nor the positivity of the leading homogeneous term $g_p$ is required, and all the subsequent uses of the hypothesis are consequences of this choice, as we now summarize.

\smallskip
\noindent\textit{(i) Propagation along the reference curves.} Since $g$ is not increasing along every reference central curve, the positivity of the terminal energy propagates to the whole interval, $g(z_q)\geq g_j>0$ on $I_j$ (see \eqref{eq:gpositive}). This has two consequences. First, the curves stay away from the critical points of $g$, which in $B_{\rho_L}$ have critical value zero by the \L ojasiewicz inequality: thus $r_q>0$ and $A_q>0$ on $I_j$ (\cref{rem:Arpositive}), so that the weight $\eta=r_qA_q$ in the orthogonal problem is positive and the map $\mathcal S$ in \eqref{eq:map-s} is well defined. Second, going backwards from $\xi_j$, each curve reaches the level $\{g=g_0\}$ before leaving $B_\rho$, by the length estimate of \cref{lem:length}, which selects a useful arc on which the cutoff is inactive, uniformly in $q$ (\cref{lem:trovare-endpoint}).

\smallskip
\noindent\textit{(ii) Nontriviality of the limit.} After the translation in Step 1 of the proof of \cref{prop:ultima}, the common level $g(\hat z_j(0))=g_0>0$ keeps the central components uniformly away from the origin at the initial time, while their terminal values $\xi_j$ tend to zero. Together with $|z'|\leq C|z|^{p-1}$, this forces the lengths $\hat t_j$ of the translated intervals to diverge (see \eqref{eq:asym} and \eqref{eq:limitt}), and the limit satisfies $g(\hat z(0))=g_0$. In particular, $\hat{z}$ is nontrivial.

\smallskip
\noindent\textit{(iii) Identification of the limit.} Compactness alone does not identify the limit of $\hat z(t)$ as $t\to+\infty$: the energy decay and the \L ojasiewicz inequality only show that $\hat z(t)$ approaches the set of critical points of $g$ with critical value zero, which may contain points other than the origin. The information $\xi_j\to0$ is retained through the length estimate up to the terminal point, \eqref{eq:secondapassa}, which in the limit gives $|\hat z(t)|\leq C_L\,g(\hat z(t))^\theta$ (see \eqref{eq:zlength}). Combined with the energy decay \eqref{eq:decay}, this forces $\hat z(t)\to0$, without assuming that the origin is an isolated critical point of $g$.

\smallskip

The static reduction and the linear estimates on $K_\Sigma^\perp$ require no sign assumption on $g$. The opposite condition, $g\le0$ near zero, is used only in the proof that sub-integrable kernels force exponential decay (\cref{prop:sub-implica-exp}).
\end{remark}

\section{The parabolic case}\label{section-parabolic}
In this section we adapt the construction of a slowly converging solution to the parabolic equation \eqref{eq:main-parabolic}, for which $g=f-f(0)$. The main result is the following proposition, which establishes \cref{thm1} in the parabolic case.
\begin{proposition}\label[proposition]{prop2}
    If $K_\Sigma$ is not sub-integrable, then \eqref{eq:main-parabolic} admits a smooth solution satisfying
  \eqref{eq:u-conv-to-0} and \eqref{eq:intro-lower}.
\end{proposition}
In order to prove \cref{prop2}, we discuss the main changes with the analogous construction for the elliptic equation \eqref{eq:main} (see \cref{prop1}).
\subsection{The dynamic linearization}
The first difference concerns the dynamic linearization discussed in \cref{sec:dyn-lin}. For the parabolic equation \eqref{eq:main-parabolic}, the linearization at zero is  
\bea\label{eq:lin-dyn-par}
\phi'-L_\Sigma \phi=0.
\eea
On $K_\Sigma^\perp$, write $\phi(t)=\sum_{\lambda_i\ne0} y_i(t)\varphi_i$ in the orthonormal eigenbasis of
$-L_\Sigma$. Each coefficient satisfies $y_i'+\lambda_i y_i=0$, so $y_i(t)=c_i e^{-\lambda_i t}$. For the
inhomogeneous equation
\bea
y_i'+\lambda_i y_i=F_i
\quad \text{in } [-T,0],
\eea we distinguish two cases:
if $\lambda_i<0$, the corresponding modes are unstable, and we impose the boundary conditions $y_i(0)=0$; if $\lambda_i>0$, the corresponding modes are stable, and we impose the boundary conditions $y_i(-T)=0$.
\subsection{The decomposed equation}
We seek a solution of \eqref{eq:main-parabolic} of the form $u=x+H(x)+v$, where $x:=\Pi^Tu$. In contrast to the elliptic case, the associated central coordinate is simply $z:=x$. Moreover, since the right-hand side $N_2(u):=b_1 \mathcal{M}_\Sigma(u)$ is independent of $u'$, no analogue of the auxiliary operator
in \eqref{e:hat-N} is required. 

By projecting the parabolic equation \eqref{eq:main-parabolic} onto $K_\Sigma$ and $K_\Sigma^\perp$, we obtain
$$\begin{cases}
    z' + \nabla g(z) = E^T(z,v)&\quad \text{on }I,\\
    v' - L_\Sigma v = E^\perp(z,v)&\quad \text{on }Q:=I\times \Sigma,
\end{cases}$$
where, with $R$ as in \eqref{e:remainder-M}, \begin{align*}
    E^T(z,v)&:=\Pi^T (R(x,v)+N_2(x+H(x)+v)),\\
    E^\perp(z,v)&:=\Pi^\perp(R(x,v)+N_2(x+H(x)+v))-DH(x)[x'].
\end{align*}

\subsection{Reference central curves on \texorpdfstring{$K_\Sigma$}{KSigma}}
We now describe the modifications needed in the arguments of \cref{sec:central-curve}.
Assume that $K_\Sigma$ is not sub-integrable and choose
the parameters as in \cref{sec:reference-central-curves}, with $m=1$ and
$\alpha$ replaced by $\alpha/2$ in the time norms. Now, consider
$$\mathcal{Q}_j:=\left\{q\in C^{0,\alpha/2}(I_{j};K_\Sigma):\ \norm{q}{C^{0,\alpha/2}(I_{j})}\leq\Lambda\right\}.$$
For $q\in\mathcal{Q}_j$, we construct the reference central curve $z=z_{q}: I_j \to K_\Sigma$ as the solution of the ODE \eqref{eq:zODE}. Then the results of \cref{lem:trovare-endpoint} and \cref{lem:slow} remain valid, with $\alpha$ replaced by $\alpha/2$. Since $x=z$ in the parabolic case,
\cref{lem:xest} is no longer needed. 
\subsection{The parabolic problem on \texorpdfstring{$K_\Sigma^\perp$}{KSigmaperp}}
As in \cref{sec:elliptic-v}, let $T\geq4$,
$I:=[-T,0]$, and $Q:=I\times\Sigma$.
Fix once and for all a constant $\gamma_0>0$ satisfying \be\label{e:condizione-gamma0-parabolic}
\gamma_0 < \min_{\lambda\in\sigma\setminus\{0\}}|\lambda|.
\ee 
For $\beta>0$ and $\beta\not\in\N$, we denote by $C^{\beta,\beta/2}(Q;\V)$ the standard parabolic H\"older space with regularity $\beta$ in space and $\beta/2$ in time. Similarly, for a positive continuous weight $\eta: I\to (0,+\infty)$, we define the weighted norm
\begin{equation*}
\norm{v}{C_\eta^{\beta,\beta/2}(Q)} :=\sup_{\tau\in I}\frac{\norm{v}{C^{\beta,\beta/2}(Q(\tau))}}{\eta(\tau)}.
\end{equation*} 
We next show the parabolic version of \cref{lem:elliptic}.
\begin{proposition}\label[proposition]{lem:parabolic}
   Let $\gamma_0>0$ satisfy
\eqref{e:condizione-gamma0-parabolic}. 
For every $F\in C^{\alpha,\alpha/2}(Q;\V)$ with $F(t)\in K_\Sigma^\perp$ for every $t \in I$, the problem
\be\label{e:proto-v-construction-par}
v' - L_\Sigma v = F\quad \text{on }Q, 
\qquad v_>(-T)=0,\qquad v_<(0) =0,
\ee
admits a unique solution $v\in C^{2+\alpha,1+\alpha/2}(Q;\V)$, with $v(t)\in K_\Sigma^\perp$ for every $t \in I$. 
Moreover, if $\eta \in C^1(I;\R)$ is a positive weight satisfying 
\be\label{eq:log-bound}
\abs{\eta'(t)}\leq\frac{\gamma_{0}}{2}\eta(t) \quad \text{for every }t \in I,
\ee then 
\be\label{eq:sch-par}
\norm{v}{C^{2+\alpha,1+\alpha/2}_\eta(Q)}\leq C_{\rm S}\norm{F}{C^{\alpha,\alpha/2}_\eta(Q)}.
\ee
for some universal constant $C_{\rm S}>0$ (see \cref{remark:universal}). In particular, the estimate is uniform in $T$ and in all positive weights satisfying the logarithmic bound \eqref{eq:log-bound}.
\end{proposition}
\begin{proof}
     Write $F=\sum_{\lambda_i\ne0}F_i(t)\varphi_i$ as in the elliptic case. For each $\lambda_i\ne0$, let $y_i$ solve
     $$y_i'+\lambda_i y_i=F_i\quad\text{on }I,\qquad\begin{cases}
    y_i(-T)=0&\quad\text{if }\lambda_i>0,\\
    y_i(0)=0&\quad\text{if }\lambda_i<0,
\end{cases}$$ 
so that 
$$y_i(t)=\int_{-T}^t
e^{-\lambda_i(t-s)}F_i(s)\,ds \quad\text{if }\lambda_i>0,\qquad\text{and}\qquad y_i(t)=\int_{0}^te^{-\lambda_i(t-s)}F_i(s)\,ds\quad \text{if }\lambda_i<0.$$ In both cases, we have $-\lambda_i(t-s)=-|\lambda_i||t-s|$ on the corresponding interval of integration. Hence, by the choice of $\gamma_0$ in \eqref{e:condizione-gamma0-parabolic}, we obtain
$$
|y_i(t)|\leq\int_{-T}^0e^{-\gamma_0|t-s|}|F_i(s)|\,ds\quad\text{for every }t\in I.
$$ Arguing as in the proof of \cref{lem:elliptic}, we deduce that the function $v(t)=\sum_{\lambda_i\neq0}y_i(t)\varphi_i$ is well-defined in $L^2(Q;\V)$ and satisfies
$$
\norm{v(t)}{L^2(\Sigma)}\leq C\norm{F}{C^{\alpha,\alpha/2}_\eta(Q)}\eta(t)\quad\text{for every }t\in I.
$$
By standard parabolic regularity theory for $v_>$ with zero initial data and the finite dimensionality of $K_<$, we deduce that $v\in C^{2+\alpha,1+\alpha/2}(Q;\V)$ and solves \eqref{e:proto-v-construction-par}. By interior and initial-time parabolic Schauder estimates for $v_>$, and by the finite dimensionality of $K_<$ and standard ODE estimates for $v_<$, we obtain
$$
\begin{aligned}
\norm{v_>}{C^{2+\alpha,1+\alpha/2}(Q(\tau))}&\leq C\left(\norm{F_>}{C^{\alpha,\alpha/2}(Q(\tau,2))}+\norm{v_>}{L^2(Q(\tau,2))}\right),\\
\norm{v_<}{C^{2+\alpha,1+\alpha/2}(Q(\tau))}&\leq C\left(\norm{F_<}{C^{\alpha,\alpha/2}(Q(\tau))}+\norm{v_<}{L^2(Q(\tau))}\right).
\end{aligned}
$$
Local comparability of $\eta$ and the preceding $L^2(\Sigma)$ bound now give \eqref{eq:sch-par} as in \cref{lem:elliptic}.
\end{proof}
\subsection{The fixed point arguments} We now explain how the fixed point arguments in \cref{section:construction} apply to the parabolic case.
Fix $q\in\mathcal{Q}_j$, set $E_q^\perp(v):=E^\perp(z_q,v)$, and consider the weight $\eta:=r_qA_q$.
By \eqref{eq:eta'}, this weight is admissible for sufficiently small $\rho$. The estimates of
\cref{lem:err-secondjets,lem:err-secondjets2} remain valid in the
parabolic setting, with the corresponding parabolic
H\"older norms. More precisely, we have  \begin{align*}\norm{E^\perp_q(0)}{C^{\alpha,\alpha/2}(Q_j(\tau))}
&\leq C_1r_q(\tau)A_q(\tau),\end{align*}
and for $v_1,v_2$ sufficiently small in the
indicated parabolic norm
\begin{align*}
\|E^\perp_q(v_1)-&E^\perp_q(v_2)\|_{C^{\alpha,\alpha/2}(Q_j(\tau))}\\&\leq  C_2\left(r_q(\tau)+
       \sum_{i=1}^2\norm{v_i}{C^{2+\alpha,1+\alpha/2}(Q_j(\tau))}\right)
       \norm{v_1-v_2}{C^{2+\alpha,1+\alpha/2}(Q_j(\tau))}.
\end{align*}
Combining these bounds with the Schauder estimate \eqref{eq:sch-par}, the contraction mapping
argument in the proof of \cref{prop:construction-of-vq} applies.
In particular, for every $q\in\mathcal{Q}_j$, the problem
$$
v'-L_\Sigma v=E_q^\perp(v)\quad\text{on }Q_j,\qquad v_>(-T_j)=0,\qquad v_<(0)=0,
$$
admits a unique solution $v_q\in C^{2+\alpha,1+\alpha/2}(Q_j;\V)$, with $v_q(t)\in K_\Sigma^\perp$ for every $t\in I_j$, satisfying
\bea\norm{v_q}{C^{2+\alpha,1+\alpha/2}(Q_j(\tau))}\leq Rr_q(\tau)A_q(\tau),\quad\text{for every }\tau\in I_j,
\eea
where $R:=2C_{\rm S}C_1$ is universal.

Denoting by $E_q^T:=E^T(z_q,v_q)$ the central error and arguing as in \eqref{e:conclusion-errz}, we obtain $$\|E^T_q\|_{C^{\alpha,\alpha/2}(Q_j(\tau))}\leq C_\ast r_q(\tau)A_q(\tau),\quad\text{for every }\tau \in I_j.$$  
By the equivalence of norms on $K_\Sigma$, the above 
estimate also holds in $C^{0,\alpha/2}(I_j(\tau);K_\Sigma)$.
As in the elliptic case, we define the map $\mathcal{S}$ by  \eqref{eq:map-s}, and arguing as in \cref{lem:schauder-fixed}, we obtain $$\|\mathcal{S}q\|_{C^{0,\alpha/2}(I_{j})}\leq M,
\quad\text{for every $q\in\mathcal{Q}_{j}$.}
$$
Therefore, choosing the constants in the order specified in \cref{rem:order}, we set $\Lambda=M$ and choose $\rho>0$ sufficiently small
so that the preceding parabolic estimates hold and
$\Lambda\rho\leq 1/4$. Thus $\mathcal S$ maps
$\mathcal Q_j$ into itself. For fixed $j$, the compact embedding into
$C^{2+\beta,1+\beta/2}(Q_j;\V)$ for $0<\beta<\alpha$, together with uniqueness in the weighted ball, gives
continuity of $\mathcal S$ in the uniform topology as in \cref{lem:schauder-fixed2}. Schauder's fixed point theorem yields a
fixed point $q_j\in\mathcal Q_j$. 
\subsection{Conclusion of the proof} We finally combine the previous results to construct a slowly converging solution in the parabolic case, concluding the construction in \cref{thm1}.

\begin{proof}[Proof of \cref{prop2}]
    For every $j$, let $q_j$ be the fixed point of $\mathcal{S}$ constructed above and let $t_j:=t_{q_j}$ be as in \cref{lem:trovare-endpoint}. Setting $z_j:=z_{q_j}$ and $v_j:=v_{q_j}$, we obtain a solution $u_j:=z_j+H(z_j)+v_j$ of \eqref{eq:main-parabolic} on $[t_j,0]\times\Sigma$, as in \cref{prop:finite}. The rest of the construction follows as in the proof of \cref{prop:ultima}, using parabolic compactness and regularity estimates.
\end{proof}
\begin{proof}[Proof of \cref{thm1}]
    The result follows from \cref{prop1} and \cref{prop2}.
\end{proof}
\begin{proof}[Proof of \cref{thm:main}]
    The result follows by combining \cref{prop:sub-implica-exp} and \cref{thm1}.
\end{proof}

\section{Minimal cones with an isolated singularity}\label{sec:minimal-cones}

In this section we apply our results to minimal submanifolds near an isolated singularity.  Throughout this section, $N$
denotes the ambient Euclidean dimension. We then construct a family of minimal cones whose links have
sub-integrable but non-integrable Jacobi kernels, proving \cref{thm:intro-segre}.

\subsection{Spherical graphs}\label{sec:spherical-graphs}
Let $\Sigma\subset\mathbb S^{N-1}$ be a closed, embedded, $n$-dimensional minimal submanifold, and let $\mathbf C$ be the cone over $\Sigma$, which is minimal and smooth away from the origin. At every point $\omega\in\Sigma$ we have the orthogonal decomposition
\bea
\R^N = \R\omega\, \oplus\, T_\omega \Sigma \,\oplus\, \V_\omega, \qquad\text{with }\quad
\V_\omega:=T_\omega\mathbb S^{N-1}\cap(T_\omega\Sigma)^\perp.
\eea
We denote by $\V$ the normal bundle of $\Sigma$ in $\mathbb S^{N-1}$, with fibers $\V_\omega$, endowed with the Euclidean inner product and with the normal connection $\nabla^\perp$, given by $\nabla^\perp_Yw:=P^\V (D_Y w)$, where $D$ is the Euclidean derivative and $P^{\V}$ is the orthogonal projection onto $\V$. We denote by $d\mu$ the Riemannian volume form of $\Sigma$.
Following \cite{Simon} and \cite[\S 5]{adamsimon}, for a section $u\in C^1(\Sigma;\V)$ with small $C^1$ norm we define its \emph{spherical graph} and the corresponding area functional by
$$
G_\Sigma(u):=\left\{\frac{\omega+u(\omega)}{\sqrt{1+|u(\omega)|^2}}:\ \omega\in\Sigma\right\}\subset\mathbb S^{N-1},
\qquad
\mathcal F_\Sigma(u):=\mathcal H^n\big(G_\Sigma(u)\big).
$$
The functional $\mathcal F_\Sigma$ is of the form considered in \cref{sec:prelim}, with an integrand which is real analytic in $(u,\nabla_\Sigma u)$. In this context, the linearization at $u=0$ of its negative Euler-Lagrange operator is the Jacobi operator 
\be\label{eq:jacobi}
L_\Sigma w:=\Delta_\Sigma^\perp w+\sum_{i,j=1}^n\langle B(e_i,e_j),w\rangle B(e_i,e_j)+nw,
\ee
where $\Delta_\Sigma^\perp$ is the Laplacian of the normal connection, $B(Y_1,Y_2):=P^{\V}( D_{Y_1} Y_2)$ is the
second fundamental form of $\Sigma\subset\mathbb S^{N-1}$ and $\{e_i\}_{i=1}^n$ is a local
orthonormal frame of $T\Sigma$ (see \cite[(5.2)]{adamsimon}). In particular, the kernel $K_\Sigma=\ker L_\Sigma$ is the space of Jacobi fields of $\Sigma$, and $K_\Sigma$ is integrable in the sense of \cref{sec:prelim} if and only if every Jacobi field is generated by a one-parameter family of minimal submanifolds of $\mathbb S^{N-1}$.

We consider minimal submanifolds $\mathbf M\subset\R^N$ which, in a punctured ball, are spherical graphs over $\mathbf C$: there exists a section $u=u(t,\omega)$ of $\V$, defined for $t>0$, such that
\be\label{eq:spherical-graph}
\mathbf M\cap(B_1\setminus\{0\})=\left\{r\,\frac{\omega+u(t,\omega)}{\sqrt{1+|u(t,\omega)|^2}}:\ \omega\in\Sigma,\ 0<r<1,\ t=-\log r\right\}.
\ee
Equivalently, $\mathbf M\cap\partial B_r=r\,G_\Sigma(u(-\log r,\cdot))$ for every $r\in(0,1)$. Since the area element of $\mathbf C$ in polar coordinates is $r^n\,dr\,d\mu$ and $r=e^{-t}$, the area of $\mathbf M\cap(B_1\setminus B_{e^{-T}})$ takes the form
$$
\mathcal{H}^{n+1}(\mathbf M\cap(B_1\setminus B_{e^{-T}}))=\int_0^T e^{-(n+1)t}\int_\Sigma F(\omega,u,\nabla_\Sigma u,u')\,d\mu\,dt,
$$
where $F(\omega,u,\nabla_\Sigma u,0)$ is the integrand of $\mathcal F_\Sigma$. As shown in \cite{Simon,adamsimon} (see also \cite{CH-Thom}), the Euler-Lagrange equation of this functional is of the form \eqref{eq:main}, with
$
m:=n+1
$
and coefficients satisfying \eqref{eq:coeff}. 
Since $m>0$, the normalized reduced functional $g:=(f-f(0))/m$ has the same sign as $f-f(0)$, where $f(x):=\mathcal F_\Sigma(x+H(x))$ for $x \in K_\Sigma$. 

The following dichotomy is a direct consequence of  \cref{thm:main} and \cref{thm1}.

\begin{corollary}\label[corollary]{cor:cones}
Let $\Sigma$ and $\mathbf C$ be as above.
\begin{enumerate}[(i)]
\item\label{casei} If $K_\Sigma$ is sub-integrable, then every minimal submanifold $\mathbf M$ of the form \eqref{eq:spherical-graph}, with $u$ converging to zero at infinity in the sense of \eqref{eq:u-conv-to-0}, approaches $\mathbf C$ at a power rate: there exist $\delta>0$ and $C>0$ such that $$
\|u(-\log r)\|_{L^2(\Sigma)}\leq Cr^\delta\qquad\text{for sufficiently small }r>0.
$$
\item\label{caseii} If $K_\Sigma$ is not sub-integrable, then there exists a minimal submanifold $\mathbf M$ of the form \eqref{eq:spherical-graph}, with $u$ converging to zero at infinity in the sense of \eqref{eq:u-conv-to-0}, such that 
$$
\|u(-\log r)\|_{L^2(\Sigma)}\geq c\,|\log r|^{-1/(p-2)}\qquad\text{for sufficiently small }r>0
$$
and for some $c>0$.
\end{enumerate}
\end{corollary}

Note that in \ref{casei}, we assume only stationarity of $\mathbf M$, in addition to the stated graphical and convergence
hypotheses. Similarly, the submanifold constructed in \ref{caseii} is stationary but need not be area-minimizing, even if the cone $\mathbf C$ is area-minimizing.

\subsection{Jacobi fields generated by rotations}\label{sec:rotations}
Every $N\times N$ skew-symmetric matrix $A\in\mathfrak{so}(N)$ generates a one-parameter family of minimal submanifolds $\{e^{sA}\Sigma\}_{s\in\R}$ of $\mathbb S^{N-1}$, so that the normal component $\omega\mapsto(A\omega)^\perp$ of the corresponding velocity field is a Jacobi field. We set
$$
K_\Sigma^{\rm rot}:= \left\{\omega\mapsto(A\omega)^\perp:  A\in\mathfrak{so}(N)\right\}\subset K_\Sigma,
\qquad
K_\Sigma^{\rm ess}:= K_\Sigma\cap\big(K_\Sigma^{\rm rot}\big)^\perp,
$$
the space of Jacobi fields generated by rotations and its $L^2$-orthogonal complement in $K_\Sigma$, respectively. The idea of removing the Jacobi fields generated by rotations is classical; see \cite{AA81,Simon,CES,ESV} and \cite[Corollary 7.3]{CT2}.

The following lemma characterizes both integrability and sub-integrability in terms of the restriction of the reduced functional to $K_\Sigma^{\rm ess}$.
We include a short proof for completeness.

\begin{lemma}\label[lemma]{lem:rotations}
Let $g$ be the normalized reduced functional associated with $\mathcal F_\Sigma$. Then 
$K_\Sigma$ is sub-integrable (resp.~integrable) if and only if $g\leq0$ (resp.~$g\equiv 0$) near the origin in $K_\Sigma^{\rm ess}$.
\end{lemma}

\begin{proof}
Fix $A\in\mathfrak{so}(N)$ and set $P(\omega,z) :=(\omega+z)/\sqrt{1+|z|^2}$. The map $P$ is a
diffeomorphism from a neighborhood of the zero section in $\V$ onto a neighborhood of
$\Sigma \subset \mathbb S^{N-1}$. Thus, for $u \in C^{2,\alpha}(\Sigma;\V)$ and $s \in \R$ sufficiently small, the rotated submanifold $e^{sA}G_\Sigma(u)$ is
a spherical graph over $\Sigma$ for a unique small section $R^A_s(u)\in C^{2,\alpha}(\Sigma;\V)$. 

Reparametrizing by the base projection of $P^{-1}$ shows that $s\mapsto R^A_s(u)$ is differentiable at zero with
  values in $C^{1}(\Sigma;\V)$. The initial velocity $Y_A(u):=\partial_sR^A_s(u)|_{s=0}\in C^{1,\alpha}(\Sigma;\V)$ is characterized as
the unique section of $\V$ satisfying
\be\label{eq:YA}
D_z P\big(\omega,u(\omega)\big)\big[Y_A(u)(\omega)\big]-A\,P\big(\omega,u(\omega)\big)\in
T_{P(\omega,u(\omega))}G_\Sigma(u)\qquad\text{for every }\omega\in\Sigma.
\ee
Since this tangent space depends on
$(u,\nabla_\Sigma u)$, \eqref{eq:YA} shows that $Y_A(u)$ depends smoothly on
$(u,\nabla_\Sigma u)$. Since $P(\omega,0)=\omega$ and $D_zP(\omega,0)=\mathrm{Id}$ on
$\V_\omega$, \eqref{eq:YA} implies that $Y_A(0)=(A\omega)^\perp$.

By \cref{lemma:Lyapunov-Schmidt}, there exists $\rho_{LS}>0$ such that $x\mapsto x+H(x)$ is analytic on $K_\Sigma \cap B_{\rho_{LS}}$ with values in $C^{2,\alpha}(\Sigma;\V)$. Hence $Z_A(x):=\Pi^T Y_A(x+H(x))$ is a smooth
vector field in $K_\Sigma\cap B_{\rho_{LS}}$, with $Z_A(0)=(A\omega)^\perp\in K_\Sigma^{\rm rot}$. By \eqref{eq:conditions-perp-tang}, we have
$$
\mathcal M_\Sigma(x+H(x))\in K_\Sigma\qquad \text{for every }x \in K_\Sigma\cap B_{\rho_{LS}}.
$$
Thus, setting $u:=x+H(x)$, the definition of $\mathcal{M}_\Sigma$ (see \eqref{eq:MS}) implies 
\be\label{eq:or}
\delta \mathcal{F}_\Sigma(u)[\varphi] = 
-\int_{\Sigma}\langle\mathcal{M}_\Sigma(u),\varphi\rangle\,d\mu = 0 \qquad \text{for every }\varphi \in K_\Sigma^\perp.
\ee
  Differentiating the rotation invariance identity $\mathcal F_\Sigma(R^A_s(u))=\mathcal F_\Sigma(u)$ at $s=0$ gives 
\be\label{eq:rot-inv}
\delta \mathcal{F}_\Sigma(u)[Y_A(u)] =  -\int_{\Sigma}\langle\mathcal{M}_\Sigma(u),Y_A(u)\rangle\,d\mu = 0.
\ee
Since $DH(x)$ takes values in $K_\Sigma^\perp$,
$Y_A(u)-Z_A(x)=\Pi^\perp Y_A(u)\in K_\Sigma^\perp$, and
$$
D f(x)[\xi] = \frac{d}{ds}\Big|_{s=0}\mathcal{F}_\Sigma (x+s\xi+H(x+s\xi)) = \delta \mathcal{F}_\Sigma(u)\left[\xi + DH(x)[\xi]\right], 
$$
from
\eqref{eq:or} and \eqref{eq:rot-inv}, we infer that
$$
Df(x)[Z_A(x)] = 
\delta \mathcal{F}_\Sigma(u)\left[ Z_A(x) + DH(x)[Z_A(x)]\right] = \delta \mathcal{F}_\Sigma(u)\left[Y_A(u)\right] = 0.
$$
Choose $A_1,\ldots,A_r\in\mathfrak{so}(N)$ such that $Z_{A_1}(0),\ldots,Z_{A_r}(0)$ form a basis of $K_\Sigma^{\rm rot}$, and denote by $\phi_i^s$ the local flow of $Z_{A_i}$. Without loss of generality, we may assume that all the vector fields $Z_{A_1},\ldots,Z_{A_r}$ are defined on a ball $B_\delta \cap K_\Sigma$ and $Df(x)[Z_{A_i}(x)]=0$ for every $x \in B_\delta, i=1,\dots,r$. Each local flow generated by $Z_{A_i}$ preserves $g$, since 
$$
\frac{d}{dt}g(\phi_i^t(x))= \frac{1}{m}Df(\phi_i^t(x))[Z_{A_i}(\phi^t_i(x))] =0\qquad \text{for every $x \in B_\delta$, $t$ small.}
$$
For $(s,y)$ in a sufficiently small product neighborhood $W$ of the origin in $\R^r\times K_\Sigma^{\rm ess}$, the map
$$
\Phi(s,y):=\phi_1^{s_1}\circ\cdots\circ\phi_r^{s_r}(y)
$$
is well-defined and satisfies $g(\Phi(s,y))=g(y)$.

By direct computation, the differential of $\Phi$ at the origin is
$(s,y)\mapsto\sum_{i=1}^r s_iZ_{A_i}(0)+y$, which is an isomorphism from
$\R^r\times K_\Sigma^{\rm ess}$ onto $K_\Sigma^{\rm rot}\oplus K_\Sigma^{\rm ess}=K_\Sigma$. By the
inverse function theorem, after shrinking $W$ if necessary, $\Phi$ is a diffeomorphism from $W$ onto a
neighborhood $U$ of the origin in $K_\Sigma$. Hence every $z\in U$ can be written as $z=\Phi(s,y)$ with $(s,y)\in W$, and $g(z)=g(y)$.  It follows that the values of $g$ on $U$ are exactly its values on the projection of $W$ onto $K_\Sigma^{\rm ess}$,
  proving both equivalences.
\end{proof}

\subsection{Rank-one determinantal cones}\label{sec:segre} 
Let $a,b,h$ be integers, with $a,b\geq1$ and $h\geq0$, and set $n:=a+b$. We identify the space of real $(a+1)\times(b+1)$ matrices with $\R^{a+1}\otimes\R^{b+1}$ endowed with the associated tensor inner product.
We consider the map
$$
X:=\mathbb S^a\times\mathbb S^b\to\big(\R^{a+1}\otimes\R^{b+1}\big)\oplus\R^h : 
(\sigma,\tau) \mapsto (\sigma\otimes\tau,0),
$$
so that $|X(\sigma,\tau)|=1$. Since $X(\sigma,\tau)=X(\sigma',\tau')$ if and only if $(\sigma',\tau')=\pm(\sigma,\tau)$, and $X$ is an immersion, its image
$$
\Sigma_{a,b}^h:=X(\mathbb S^a\times\mathbb S^b)\cong(\mathbb S^a\times\mathbb S^b)/\{\pm1\}
$$
is a closed embedded $n$-dimensional submanifold of $\mathbb S^{N-1}$, where $N=(a+1)(b+1)+h$. The link $\Sigma_{a,b}^h$ 
is the set of decomposable tensors of norm one, i.e., the set of matrices of rank one and norm one, and corresponds to the real, spherical counterpart of the \emph{Segre variety}. Thus, we consider the associated cone 
$$
\mathbf C :=\R^{(a+1)\times(b+1)}_{\leq1}\times\{0\},\qquad\text{with}\qquad
\R^{(a+1)\times(b+1)}_{\leq1}:=\big\{Z\in\R^{(a+1)\times(b+1)}:\ \mathrm{rank}\,Z\leq1\big\},
$$
which is smooth away from the origin.
The rank-one cones $\R^{(a+1)\times(b+1)}_{\leq1}$ correspond to the cones of real $(a+1)\times(b+1)$ matrices of rank at most one and are the simplest \emph{determinantal cones}. Their area-minimizing properties were studied by Pedersen \cite{pedersen} and by Kerckhove and Lawlor \cite{KL}; see \cite{CJZ} for a recent classification. 
Their minimality also follows from \cite{hsiang66} (see \cite{HL71}). For completeness, in the following lemma we compute directly all the geometric quantities needed below.

\begin{lemma}\label[lemma]{lem:segre}
The submanifold $\Sigma=\Sigma_{a,b}^h$ is minimal in $\mathbb S^{N-1}$, and its induced metric is the quotient of the product metric of $\mathbb S^a\times\mathbb S^b$.
Moreover,  
its normal bundle splits as $\V = \V^{\rm int} \oplus \V^{\rm ext}$, where

$$
\V^{\rm int}_X:=\sigma^\perp\otimes\tau^\perp\cong T_\sigma\mathbb S^a\otimes T_\tau\mathbb S^b,
\qquad
\V^{\rm ext}_X:=\{0\}\oplus\R^h \qquad \text{at $X=X(\sigma,\tau)$,}
$$
where $\sigma^\perp\subset\R^{a+1}$, $\tau^\perp\subset\R^{b+1}$ are the orthogonal complements of $\sigma$ and $\tau$. 
The normal connection is the product connection on $\V^{\rm int}$ and the trivial connection on $\V^{\rm ext}$, and the Jacobi operator \eqref{eq:jacobi} reads
\be\label{eq:jacobi-segre}
\begin{aligned}
L_\Sigma W&=\Delta_\Sigma^\perp W+(n+2)\,W&&\quad\text{for }W\in C^2(\Sigma;\V^{\rm int}),\\
L_\Sigma(\psi e)&=(\Delta_\Sigma\psi+n\psi)\,e&&\quad\text{for }\psi\in C^2(\Sigma),\ e\in\R^h.
\end{aligned}
\ee
\end{lemma}

\begin{proof}
All the computations are local, so we can work on $\mathbb S^a\times\mathbb S^b$. 
We fix $X=X(\sigma,\tau)$, and we use the orthogonal decompositions $\R^{a+1}=\R\sigma\oplus\sigma^\perp$ and $\R^{b+1}=\R\tau\oplus\tau^\perp$. We divide the proof into four steps.

\smallskip
\noindent\textit{Step 1. Tangent and normal spaces.}
Since
$$
d X_{(\sigma,\tau)}(v,w)
=v\otimes\tau+\sigma\otimes w,
\qquad (v,w)\in\sigma^\perp\times\tau^\perp,
$$
and the tensor inner product satisfies
$
\langle u\otimes v,u'\otimes v'\rangle
=\langle u,u'\rangle\langle v,v'\rangle,
$
the ambient space $\R^N$ is the orthogonal direct sum
of the following subspaces:
\begin{itemize}
    \item[(i)] $\R(\sigma\otimes\tau)$, the normal line
    to $\mathbb S^{N-1}$ at $X$;
    
    \item[(ii)] $\sigma^\perp\otimes\tau$, the $a$-dimensional
    tangent subspace corresponding to variations of $\sigma$;
    
    \item[(iii)] $\sigma\otimes\tau^\perp$, the $b$-dimensional
    tangent subspace corresponding to variations of $\tau$;
    
    \item[(iv)] $\V_X^{\rm int}:=\sigma^\perp\otimes\tau^\perp$,
    the $ab$-dimensional internal normal space;
    
    \item[(v)] $\V_X^{\rm ext}:=\{0\}\oplus\R^h$,
    the $h$-dimensional external normal space.
\end{itemize}
In particular, 
$
T_X\Sigma
=(\sigma^\perp\otimes\tau)\oplus
(\sigma\otimes\tau^\perp)$ is isometrically identified with $T_\sigma \mathbb{S}^a \oplus T_\tau \mathbb{S}^b$ and
$
\V_X=\V_X^{\rm int}\oplus\V_X^{\rm ext}.
$
Moreover, the induced metric on $\Sigma$ is locally the product metric of $\mathbb S^a\times\mathbb S^b$.

\smallskip
\noindent\textit{Step 2. Second fundamental form and minimality.} Let $\phi(s,t)$ be a smooth two-parameter variation in $\Sigma$ in a neighborhood of $X$, with $\phi(0,0)=X$. Then 
$B(\partial_s\phi,\partial_t\phi)= P^{\V}(\partial_s\partial_t\phi)$ at $(s,t)=(0,0)$. In particular, by the previous step, the components of $\partial_s\partial_t\phi$ along $X$ and along $T_X\Sigma$ do not contribute. We distinguish two cases according to unmixed and mixed variations.
\begin{itemize}
\item[(i)] Two variations of either $\sigma$ or $\tau$. For $v,v'\in\sigma^\perp$, let $\sigma(s,t):=(\sigma+sv+tv')/|\sigma+sv+tv'|$. Then
$$
\partial_s\partial_t\big(\sigma(s,t)\otimes\tau\big)\big|_{(0,0)}=-\langle v,v'\rangle\,\sigma\otimes\tau\in\R (\sigma \otimes \tau),
$$
so that $B(v\otimes\tau,v'\otimes\tau)=0$. In the same way, $B(\sigma\otimes w,\sigma\otimes w')=0$ for $w,w'\in\tau^\perp$.
\item[(ii)] Mixed variations. For $v\in\sigma^\perp$ and $w\in\tau^\perp$, let $\sigma(s):=(\sigma+sv)/|\sigma+sv|$ and $\tau(t):=(\tau+tw)/|\tau+tw|$. Then
$$
\partial_s\partial_t\big(\sigma(s)\otimes\tau(t)\big)\big|_{(0,0)}=\sigma'(0)\otimes\tau'(0)=v\otimes w\in\V^{\rm int}_X,
$$
so that $B(v\otimes\tau,\sigma\otimes w)=v\otimes w$.
\end{itemize}
Hence, for $v, v' \in \sigma^\perp$ and $w,w' \in \tau^\perp$, we have \be\label{eq:II-segre}
B(v\otimes\tau,v'\otimes\tau)=0,\qquad
B(\sigma\otimes w,\sigma\otimes w')=0,\qquad
B(v\otimes\tau,\sigma\otimes w)=v\otimes w.
\ee
Let $\{v_\alpha\}_{\alpha=1}^a$ and $\{w_\beta\}_{\beta=1}^b$ be orthonormal bases of $\sigma^\perp$ and $\tau^\perp$, so that $\{v_\alpha\otimes\tau\}_\alpha\cup\{\sigma\otimes w_\beta\}_\beta$ is an orthonormal basis of $T_X\Sigma$. The mean curvature vector is the sum of $B(e_i,e_i)$ over this basis, and each term involves two variations of the same type; thus it vanishes by \eqref{eq:II-segre}, and $\Sigma$ is minimal in $\mathbb S^{N-1}$.

\smallskip
\noindent\textit{Step 3. Normal connection.} We write a tangent vector $Y\in T_X\Sigma$ as $Y=y\otimes\tau+\sigma\otimes z$, for some $y\in\sigma^\perp$ and $z\in\tau^\perp$, and we identify it with the pair $(y,z)\in T_\sigma\mathbb S^a\oplus T_\tau\mathbb S^b$. 
\begin{itemize}
\item[(i)] Internal part. Locally, $\V^{\rm int}$ is spanned by the sections $v\otimes w$, where $v$ is a tangent vector field on $\mathbb S^a$, depending only on $\sigma$, and $w$ is a tangent vector field on $\mathbb S^b$, depending only on $\tau$. By the Gauss formula for $\mathbb S^a\subset\R^{a+1}$, we have $D_yv=\nabla^{\mathbb S^a}_yv-\langle y,v\rangle\sigma$, and similarly for $w$. Hence
$$
D_Y(v\otimes w)=\underbrace{\big(\nabla^{\mathbb S^a}_yv\big)\otimes w+v\otimes\big(\nabla^{\mathbb S^b}_zw\big)}_{\in\,\sigma^\perp\otimes\tau^\perp=\V^{\rm int}_X}\ \underbrace{-\langle y,v\rangle\,\sigma\otimes w-\langle z,w\rangle\,v\otimes\tau}_{\in\,T_X\Sigma},
$$
and projecting onto $\V$ we obtain 
$
\nabla^\perp_Y(v\otimes w)=\big(\nabla^{\mathbb S^a}_yv\big)\otimes w+v\otimes\big(\nabla^{\mathbb S^b}_zw\big).
$
Thus $\V^{\rm int}$ is parallel, and $\nabla^\perp$ is the product connection on $T\mathbb S^a\otimes T\mathbb S^b$. Since the metric is also a product, we infer that
$$
\Delta^\perp_\Sigma(v\otimes w)=\big(\Delta^{\nabla}_{\mathbb S^a}v\big)\otimes w+v\otimes\big(\Delta^{\nabla}_{\mathbb S^b}w\big),
$$
where $\Delta^\nabla_{\mathbb S}$ is the Laplacian of the Levi-Civita connection on the corresponding sphere. 
\item[(ii)] External part. If $e\in\R^h$ and $\psi$ is a function on $\Sigma$, then $D_Y(\psi e)=(Y\psi)\,e\in\V^{\rm ext}_X$, since $e$ is a constant vector. Thus $\V^{\rm ext}$ is parallel and flat, and $\Delta_\Sigma^\perp(\psi e)=(\Delta_\Sigma\psi)\,e$.
\end{itemize}

\smallskip
\noindent\textit{Step 4. The curvature term and conclusion.} 
By \eqref{eq:II-segre}, the only nonzero values of $B$ on pairs of basis vectors from Step 2 are
$$
B(v_\alpha\otimes\tau,\sigma\otimes w_\beta)=B(\sigma\otimes w_\beta,v_\alpha\otimes\tau)=v_\alpha\otimes w_\beta ,
$$
and each pair $(\alpha,\beta)$ appears twice in the sum over $(i,j)$. Hence, for every $W\in\V_X$,
$$
\sum_{i,j=1}^n\langle B(e_i,e_j),W\rangle\,B(e_i,e_j)=2\sum_{\alpha=1}^a\sum_{\beta=1}^b\langle v_\alpha\otimes w_\beta,W\rangle\,v_\alpha\otimes w_\beta .
$$
Since $\{v_\alpha\otimes w_\beta\}_{\alpha,\beta}$ is an orthonormal basis of $\V^{\rm int}_X$, the right-hand side coincides with $2W$ if $W\in\V^{\rm int}_X$ and vanishes if $W\in\V^{\rm ext}_X$. Together with Step 3, this proves \eqref{eq:jacobi-segre} by direct substitution.
\end{proof}

By \cref{lem:segre}, the operator $L_\Sigma$ preserves the splitting $\V=\V^{\rm int}\oplus\V^{\rm ext}$. Hence every Jacobi field can be written in a unique way as the sum of an internal and an external Jacobi field, and the two parts of the kernel can be studied separately.

\subsection{A sub-integrable, non-integrable minimal cone}\label{sec:fast-cone}
We now choose $b=1$ and $h=1$, so that $a=n-1$. 
We write $\tau=(\cos\theta,\sin\theta)= e^{i\theta}\in\mathbb S^1$ and let $\tau':=(-\sin\theta,\cos\theta) = i e^{i\theta}$ to be the unit vector spanning $\tau^\perp$. 
Accordingly, we identify $\R^n\otimes\R^2$ with $\C^n$ via the linear isometry
$
u\otimes\xi\longmapsto\xi u,$ with $u\in\R^n$, $\xi\in\C$. 
In particular, 
$$
\sigma\otimes\tau\mapsto e^{i\theta}\sigma\qquad\text{and}\qquad \sigma\otimes\tau'\mapsto ie^{i\theta}\sigma.
$$
We denote by $e$ the unit vector spanning the extra summand $\R$. Thus
$$
\Sigma=\big\{e^{i\theta}\sigma:\ \sigma\in\mathbb S^{n-1},\ \theta\in\R/2\pi\Z\big\}\subset\mathbb S^{2n}\subset\C^n\oplus\R e,
\qquad(\sigma,\theta)\sim(-\sigma,\theta+\pi),
$$
that is, $\Sigma$ consists of unit vectors in $\C^n$ which are real up to a phase, and the cone $\mathbf C$ consists of vectors $(z,0)\in\C^n\oplus \R e$ such that $\mathrm{Re}\,z$ and $\mathrm{Im}\,z$ are linearly dependent. The identification above is due to the equality $e^{i(\theta+\pi)}(-\sigma)=e^{i\theta}\sigma$. In particular, $\mathrm{Vol}(\Sigma)=\pi\,\mathcal H^{n-1}(\mathbb S^{n-1})$, and for a function $\varphi$ on $\Sigma$ we denote by
$$
E[\varphi]:=\frac1{\mathrm{Vol}(\Sigma)}\int_\Sigma\varphi\,d\mu
$$
its average over $\Sigma$. For $x\in K_\Sigma$, we denote by $|x|$ its $L^2(\Sigma)$ norm. Functions and sections on $\Sigma$ are identified with functions and sections on $\mathbb S^{n-1}\times\mathbb S^1$ which are invariant under the transformation $\iota(\sigma,\theta):=(-\sigma,\theta+\pi)$.

We now rewrite \cref{lem:segre} in these coordinates.

\begin{lemma}\label[lemma]{lem:segre-b1}
Let $\Sigma$ be as above and $X=e^{i\theta}\sigma\in\Sigma$. 
For every $V\in\C^n\oplus\R e$, the normal components of $V$ at $X$ are
\be\label{eq:normal-components}
V^{\rm int}=ie^{i\theta}\,P_{\sigma^\perp}\,\mathrm{Im}\big(e^{-i\theta}V'\big),\qquad V^{\rm ext}=\langle V,e\rangle\,e,
\ee
where $V'\in\C^n$ is the component of $V$ in $\C^n$ and $P_{\sigma^\perp}$ is the orthogonal projection of $\R^n$ onto $\sigma^\perp$. Moreover, $B(e^{i\theta}v,ie^{i\theta}\sigma)=ie^{i\theta}v$ for $v\perp\sigma$, and:
\begin{enumerate}[(i)]
\item \label{item:ext} every external section has the form $\psi e$, where $\psi$ is a function on $\mathbb S^{n-1}\times\mathbb S^1$ such that $\psi(-\sigma,\theta+\pi)=\psi(\sigma,\theta)$, and $\psi e$ is a Jacobi field if and only if
\be\label{eq:jacobi-b1-ext}
\Delta_{\mathbb S^{n-1}}\psi+\partial_\theta^2\psi+n\psi=0;
\ee
\item \label{item:int} every internal section has the form $ie^{i\theta}W(\sigma,\theta)$, where $W(\cdot,\theta)$ is a tangent vector field on $\mathbb S^{n-1}$ for every $\theta$, such that
\be\label{eq:parity-int}
W(-\sigma,\theta+\pi)=-W(\sigma,\theta),
\ee
and $ie^{i\theta}W$ is a Jacobi field if and only if
\be\label{eq:jacobi-b1-int}
\Delta^\nabla_{\mathbb S^{n-1}}W+\partial_\theta^2W+(n+2)W=0,
\ee
where $\Delta^\nabla_{\mathbb S^{n-1}}$ is the connection Laplacian of $\mathbb S^{n-1}$, acting on $W(\cdot,\theta)$ for fixed $\theta$.
\end{enumerate}
\end{lemma}

\begin{proof}
Under the identification $\R^n\otimes\R^2=\C^n$,
we have $u\otimes\tau=e^{i\theta}u$ and
$u\otimes\tau'=ie^{i\theta}u$ for every $u\in\R^n$.
Hence, by Step 1 of the proof of \cref{lem:segre},
$$
T_X\Sigma
=e^{i\theta}\sigma^\perp
\oplus\R (ie^{i\theta}\sigma),\qquad
\V_X^{\rm int}
=ie^{i\theta}\sigma^\perp,
\qquad
\V_X^{\rm ext}=\R e,
$$
where $\sigma^\perp$ is taken in $\R^n$.
Writing $e^{-i\theta}V'=\alpha+i\beta$, with
$\alpha,\beta\in\R^n$, we observe that
$e^{i\theta}\alpha$ has no component in $\V_X$,
whereas the projection of $ie^{i\theta}\beta$
onto $\V_X$ is $ie^{i\theta}P_{\sigma^\perp}\beta$.
This proves \eqref{eq:normal-components}.
The formula for $B$ follows from \eqref{eq:II-segre}
by taking $w=\tau'$.

Since $(\sigma,\theta)\sim (-\sigma,\theta+\pi)$, a section of $\V$ is well-defined on $\Sigma$ if and only if its values are invariant under the action of $\iota$: for $\psi e$ this gives $\psi\circ\iota=\psi$ while for $ie^{i\theta}W$ it implies \eqref{eq:parity-int}.
Since the metric of $\Sigma$ is locally the product metric of $\mathbb S^{n-1}\times\mathbb S^1$, we have $\Delta_\Sigma=\Delta_{\mathbb S^{n-1}}+\partial_\theta^2$, and \eqref{eq:jacobi-b1-ext} follows from \eqref{eq:jacobi-segre}. 
For the internal component, write $Y=(y,z \tau')\in T_X\Sigma$ with $(y,z)\in T_\sigma\mathbb S^{n-1}\oplus T_\tau\mathbb S^1$ as in the proof of \cref{lem:segre}. Then, the product connection gives
$$
\nabla^\perp_Y(W\otimes\tau')=\big(\nabla^{\mathbb S^{n-1}}_yW+z\,\partial_\theta W\big)\otimes\tau',
\qquad
\Delta_\Sigma^\perp(W\otimes\tau')=\big(\Delta^\nabla_{\mathbb S^{n-1}}W+\partial_\theta^2W\big)\otimes\tau',
$$
  so \eqref{eq:jacobi-b1-int} follows from \eqref{eq:jacobi-segre}.
\end{proof}

\begin{proposition}\label[proposition]{prop:fast-cone}
Let $k\geq2$ be an even integer, $n=k^2$ and  $\Sigma\subset\mathbb S^{2n}$ be as above. Then $\mathbf C$ is an $(n+1)$-dimensional minimal cone in $\R^{2n+1}$ with an isolated singularity, and 
\be\label{e:deco-Ksigma}
K_\Sigma=K_\Sigma^{\rm rot}\oplus K_\Sigma^{\rm ess},\qquad K_\Sigma^{\rm ess}=\big\{(c_1\cos k\theta+c_2\sin k\theta)\,e:\ c_1,c_2\in\R\big\}.
\ee
Moreover, 
\be\label{eq:quartic-fast}
f(x)-f(0)=-\frac{n(n-1)}{8\,\mathrm{Vol}(\Sigma)}|x|^4+O(|x|^6),\qquad\text{for every $x \in K_\Sigma^{\rm ess}$, as $|x|\to0$.}
\ee
In particular, $K_\Sigma$ is sub-integrable but not integrable.
\end{proposition}

\begin{proof}
We divide the proof into six steps. In Steps 1-3 we compute $K_\Sigma$, and in Steps 4-6 we determine the sign of the reduced functional on $K_\Sigma^{\rm ess}$.

\smallskip
\noindent\textit{Step 1. External Jacobi fields.} By point \ref{item:ext} of \cref{lem:segre-b1}, we look for solutions of \eqref{eq:jacobi-b1-ext} invariant under $\iota$. 
An eigenbasis of $-\Delta_{\mathbb S^{n-1}}-\partial^2_\theta$ on $\mathbb S^{n-1}\times\mathbb S^1$ consists of
products $Y_l(\sigma)e^{ij\theta}$, where $Y_l$ is a spherical harmonic of degree $l\geq0$ on $\mathbb S^{n-1}$ and $j\in\Z$, with eigenvalue $l(l+n-2)+j^2$. Since $Y_l(-\sigma)=(-1)^lY_l(\sigma)$ and $e^{ij(\theta+\pi)}=(-1)^je^{ij\theta}$, such a function is invariant under $\iota$ if and only if $l+j$ is even. Thus the equation $l(l+n-2)+j^2=n$ has the following admissible solutions:
\begin{itemize}
\item[(i)] for $l=0$, we get $j^2=n=k^2$, that is, $j=\pm k$ both even; 
\item[(ii)] for $l=1$, we get $j^2=1$, that is, $j=\pm1$, so $l+j$ is even.
\end{itemize}
In fact, for $l\geq2$, we have $l(l+n-2)\geq2n>n$, so that there are no other solutions.
The modes with $(l,|j|)=(1,1)$ are spanned by the functions $\sigma_m\cos\theta$ and $\sigma_m\sin\theta$, $m=1,\ldots,n$, which are the restrictions to $\Sigma$ of the linear functions $X\mapsto\langle X,c\rangle$, $c\in\C^n$. Hence the external Jacobi fields are
$$
\big\{\langle X,c\rangle\,e:\ c\in\C^n\big\}\oplus\big\{(c_1\cos k\theta+c_2\sin k\theta)\,e:\ c_1,c_2\in\R\big\}.
$$
We stress that $n=k^2$ ensures the existence of the modes with $l=0$, and the fact that $k$ is even ensures that they are well-defined on $\Sigma$.

\smallskip
\noindent\textit{Step 2. Internal Jacobi fields.} By point \ref{item:int} of \cref{lem:segre-b1}, we look for solutions of \eqref{eq:jacobi-b1-int} satisfying \eqref{eq:parity-int}. 
By the Bochner-Weitzenb\"ock formula, 
the Hodge Laplacian is $\Delta_H=-\Delta^\nabla_{\mathbb S^{n-1}}+\mathrm{Ric}=-\Delta^\nabla_{\mathbb S^{n-1}}+(n-2)$. Since $\Delta_H$ commutes with $d$ and $d^*$, and $\mathbb S^{n-1}$ has no harmonic $1$-forms, the space of tangent vector fields splits into the $L^2$-orthogonal sum of (the closures of) gradient fields and divergence-free fields, both invariant under $\Delta^\nabla_{\mathbb S^{n-1}}$:
\begin{itemize}
\item[(i)] Gradient fields. If $Y_l$ is a spherical harmonic of degree $l\geq1$, then 
$$
-\Delta^\nabla_{\mathbb S^{n-1}}\nabla Y_l=\mu^G_l\,\nabla Y_l,\qquad\mu^G_l:=l(l+n-2)-(n-2).
$$
\item[(ii)] Divergence-free fields. If $W$ is a tangent vector field, regarded as a map $W\colon\mathbb S^{n-1}\to\R^n$ with $\langle W(\sigma),\sigma\rangle=0$ for $\sigma \in \mathbb{S}^{n-1}$, the Gauss formula $D_yW=\nabla^{\mathbb S^{n-1}}_yW-\langle y,W\rangle\sigma$ gives, for the componentwise Laplacian,
$$
\Delta_{\mathbb S^{n-1}}W=\Delta^\nabla_{\mathbb S^{n-1}}W-W-2(\mathrm{div}\,W)\,\sigma .
$$
Hence, if $W$ is divergence-free and $-\Delta^\nabla_{\mathbb S^{n-1}}W=\mu W$, then every component of $W$ is a spherical harmonic of degree $l\geq1$ with $\mu+1=l(l+n-2)$. The case $l=0$ is excluded, since no nonzero constant vector field is tangent to the sphere. Hence 
$$
\mu=\mu^D_l:=l(l+n-2)-1 .
$$
For $l=1$, $W(\sigma)=Q\sigma$ is linear and tangent, i.e., $\langle Q\sigma,\sigma\rangle=0$ for every $\sigma$, so that $Q$ is skew-symmetric: these are the Killing fields of $\mathbb S^{n-1}$.
\end{itemize}
Expanding $W$ in Fourier series in $\theta$ and in eigenfields of $-\Delta^\nabla_{\mathbb S^{n-1}}$, a mode $W_\mu(\sigma)e^{ij\theta}$ solves \eqref{eq:jacobi-b1-int} if and only if $\mu+j^2=n+2$. Since $n=k^2\geq4$, we have the following possibilities:
\begin{itemize}
\item[(i)] gradients with $l=1$: $\mu^G_1=1$, so $j^2=k^2+1$. There are no solutions since $k^2+1$ is not a square; 
\item[(ii)] gradients with $l=2$: $\mu^G_2=n+2$, so that $j=0$;
\item[(iii)] gradients with $l\geq3$: $\mu^G_l\geq\mu^G_3=2n+5>n+2$, so there are no solutions;
\item[(iv)] divergence-free fields with $l=1$: $\mu^D_1=n-2$, so that $j=\pm2$;
\item[(v)] divergence-free fields with $l\geq2$: $\mu^D_l\geq\mu^D_2=2n-1>n+2$, so there are no solutions.
\end{itemize}
Finally, since $Y_l(-\sigma)=(-1)^lY_l(\sigma)$, differentiating we
obtain $\nabla Y_l(-\sigma)=(-1)^{l-1}\nabla Y_l(\sigma)$, while the components of a divergence-free
eigenfield of degree $l$ are spherical harmonics of degree $l$, so that $W_\mu(-\sigma)=(-1)^lW_\mu(\sigma)$.
In particular, a gradient mode
satisfies \eqref{eq:parity-int} if and only if $l+j$ is even, and a divergence-free mode if and only if
$l+j$ is odd. Both families found above satisfy this condition, namely $\nabla Y_2$ with $j=0$ and the
Killing fields with $j=\pm 2$. Since the spherical harmonics of degree two are the functions
$\frac12\sigma^TS\sigma$, with $S$ real symmetric and traceless, whose spherical gradient is
$S\sigma-\langle S\sigma,\sigma\rangle\sigma$, we conclude that the internal Jacobi fields are
\be\label{eq:internal-kernel}
\underbrace{\big\{ie^{i\theta}\big(S\sigma-\langle S\sigma,\sigma\rangle\sigma\big)\big\}}_{j=0,\ \dim=\frac{n(n+1)}2-1}
\oplus
\underbrace{\big\{ie^{i\theta}\big(\cos2\theta\,Q_1\sigma+\sin2\theta\,Q_2\sigma\big)\big\}}_{|j|=2,\ \dim=n(n-1)},
\ee
where $S$ ranges over real symmetric traceless matrices and $Q_1,Q_2$ over real skew-symmetric matrices.

\smallskip
\noindent\textit{Step 3. Jacobi fields generated by rotations.} For $A\in\mathfrak{so}(2n+1)$, the
corresponding Jacobi field is the normal component of the velocity $AX$ at $X=e^{i\theta}\sigma$,
which we compute by \eqref{eq:normal-components}. First, its external component is
$\langle AX,e\rangle e=-\langle X,Ae\rangle e$, that is, the restriction to $\Sigma$ of a linear
function times $e$. By Step 1, it belongs to the span of the modes with $(l,|j|)=(1,1)$, and therefore
\be\label{eq:rot-perp-ess}
K_\Sigma^{\rm rot}\perp\big\{(c_1\cos k\theta+c_2\sin k\theta)\,e:\ c_1,c_2\in\R\big\}.
\ee
Conversely, let $S$ be real symmetric and $Q$ be real skew-symmetric. The $\R$-linear maps $z\mapsto iSz$, $z\mapsto Q\bar z$ and $z\mapsto iQ\bar z$ on $\C^n$ are skew-symmetric for the real inner product. Indeed, $\bar z^TSz$ is real and $\bar z^TQ\bar z=0$. Extend these maps by zero on $\R e$. By
  \eqref{eq:normal-components}, their normal
  components at $e^{i\theta}\sigma$ are, respectively,
$$
ie^{i\theta}\big(S\sigma-\langle S\sigma,\sigma\rangle\sigma\big),\qquad
-\sin2\theta\ ie^{i\theta}Q\sigma,\qquad
\cos2\theta\ ie^{i\theta}Q\sigma.
$$
Comparing with \eqref{eq:internal-kernel}, these give all the
internal Jacobi fields. Moreover, the infinitesimal rotation in the plane spanned by $c\in\C^n$ and $e$ is given by
$X\mapsto\langle X,c\rangle e-\langle X,e\rangle c=\langle X,c\rangle e$ at $X$, and these give all the external
Jacobi fields with $(l,|j|)=(1,1)$. Together with \eqref{eq:rot-perp-ess} and Steps 1-2, we conclude
that $K_\Sigma^{\rm rot}$ consists of the internal Jacobi fields and of the external ones with
$(l,|j|)=(1,1)$, and that $K_\Sigma$ satisfies \eqref{e:deco-Ksigma}.

\smallskip
\noindent\textit{Step 4. The transverse correction on $K_\Sigma^{\rm ess}$.} Let $x=\psi e\in K_\Sigma^{\rm ess}$.
We consider the group $O(n)$, acting on $\C^n$ by real matrices and trivially on $e$, and the
reflection $\rho\colon e\mapsto-e$, acting trivially on $\C^n$. These isometries preserve $\Sigma$ and
$\mathcal F_\Sigma$; hence, setting $(\gamma\cdot u)(\omega):=\gamma\,u(\gamma^{-1}\omega)$, the uniqueness in
\cref{lemma:Lyapunov-Schmidt} gives $H(\gamma\cdot x)=\gamma\cdot H(x)$ for every such isometry. Since $Pe^{i\theta}\sigma=e^{i\theta}P\sigma$
for $P\in O(n)$, and $x$ is external and depends only on $\theta$, we have $P\cdot x=x$, so that $H(x)$
is $O(n)$-invariant. 

At $e^{i\theta}\sigma$, the isotropy group of $\sigma$ acts on the internal normal
vectors $ie^{i\theta}W$, $W\perp\sigma$, by the standard representation of $O(n-1)$, which has no
nonzero fixed vectors. Hence $H(x)$ is external. Reflection in the $e$-direction therefore gives $H(-x)=-H(x)$.
  Since $DH(0)=0$, it follows that   $\|H(x)\|_{C^{2,\alpha}}=O(|x|^3)$. The same reflection makes  $\mathcal F_\Sigma$ even on
external sections, so that $\delta^3\mathcal F_\Sigma(0)[x,x,H(x)]=0$. Since $\delta^2\mathcal F_\Sigma(0)[x,\cdot]=0$,
Taylor expansion of $\delta\mathcal F_\Sigma(x)[H(x)]$ around $x=0$ gives
$$
f(x)=\mathcal F_\Sigma(x)+\delta\mathcal F_\Sigma(x)[H(x)]+O\big(\|H(x)\|_{C^{2,\alpha}}^2\big)=\mathcal F_\Sigma(x)+O(|x|^6).
$$

\smallskip
\noindent\textit{Step 5. The quartic term.} Since $\psi$ depends only on $\theta$, setting $v:=\arctan\psi$, the spherical graph of $x$ is parametrized by $(\sigma,\theta)\mapsto\cos v\,e^{i\theta}\sigma+\sin v\,e$. Its derivatives with respect to $\sigma$ are the vectors $\cos v\,e^{i\theta}\dot\sigma$, with $\dot\sigma\in T_\sigma\mathbb S^{n-1}$, and its derivative with respect to $\theta$ is $-\sin v\,v_\theta\,e^{i\theta}\sigma+\cos v\,ie^{i\theta}\sigma+\cos v\,v_\theta\,e$, which is orthogonal to them and has squared length $\cos^2v+v_\theta^2$. Thus  $\mathcal F_\Sigma(x)=\int_\Sigma D(v)\,d\mu$, where
$$
D(v)=\cos^{n-1}v\,\sqrt{\cos^2v+v_\theta^2}=1+D_2(v)+D_4(v)+O\big(|v|^6+|v_\theta|^6\big),
$$
with
$$
D_2(v)=\frac12\big(v_\theta^2-nv^2\big),\qquad
D_4(v)=\frac{n(3n-2)}{24}\,v^4-\frac{n-2}{4}\,v^2v_\theta^2-\frac18\,v_\theta^4 .
$$
Since $\psi_{\theta\theta}=-k^2\psi=-n\psi$, we have $\int_\Sigma(\psi_\theta w_\theta-n\psi w)\,d\mu=-\int_\Sigma(\psi_{\theta\theta}+n\psi)\,w\,d\mu=0$ for every smooth $w$, and in particular $\int_\Sigma D_2(\psi)\,d\mu=0$. Since $v=\psi-\psi^3/3+O(|x|^5)$ in $C^1$, and all norms on $K_\Sigma^{\rm ess}$ are equivalent, we infer that
$$
\mathcal F_\Sigma(x)-\mathcal F_\Sigma(0)=\int_\Sigma D_4(\psi)\,d\mu+O(|x|^6)=\mathrm{Vol}(\Sigma)\,E\big[D_4(\psi)\big]+O(|x|^6).
$$
Writing $\psi=r\cos(k\theta-\theta_0)$ for some $r\geq0$ and $\theta_0\in\R$, and averaging in $\theta$, we obtain
$$
E[\psi^4]=\frac32\,E[\psi^2]^2,\qquad
E[\psi^2\psi_\theta^2]=\frac{n}{2}\,E[\psi^2]^2,\qquad
E[\psi_\theta^4]=\frac{3n^2}{2}\,E[\psi^2]^2 .
$$
Since $|x|^2=\mathrm{Vol}(\Sigma)\,E[\psi^2]$, we conclude that
$$
\begin{aligned}
\mathcal F_\Sigma(x)-\mathcal F_\Sigma(0)&=\left(\frac{n(3n-2)}{16}-\frac{n(n-2)}{8}-\frac{3n^2}{16}\right)\frac{|x|^4}{\mathrm{Vol}(\Sigma)}+O(|x|^6)\\
&=-\frac{n(n-1)}{8\,\mathrm{Vol}(\Sigma)}\,|x|^4+O(|x|^6),
\end{aligned}
$$
which, together with Step 4, proves \eqref{eq:quartic-fast}.

\smallskip
\noindent\textit{Step 6. Conclusion.} By \eqref{eq:quartic-fast}, with $m=n+1$,
$$
g(x)=\frac{f(x)-f(0)}{m}=-\frac{n(n-1)}{8m\,\mathrm{Vol}(\Sigma)}\,|x|^4+O(|x|^6)\qquad\text{for }x\in K_\Sigma^{\rm ess}.
$$
Thus $g$ is strictly negative on $K_\Sigma^{\rm ess}\setminus\{0\}$ near zero and, by \cref{lem:rotations}, $K_\Sigma$ is sub-integrable but not integrable.
\end{proof}

\begin{remark}\label[remark]{rem:fast-cone-g4}
On the whole kernel, the leading term of $g$ is degenerate. Indeed, let $\Phi$ be the local diffeomorphism in the proof of \cref{lem:rotations}. Since $K_\Sigma^{\rm rot}\perp K_\Sigma^{\rm ess}$, if $z=\Phi(s,y)$ then $y=\Pi^{\rm ess}z+O(|z|^2)$, where $\Pi^{\rm ess}$ is the orthogonal projection onto $K_\Sigma^{\rm ess}$. Hence
$$
g(z)=g(y)=-\frac{n(n-1)}{8m\,\mathrm{Vol}(\Sigma)}\,|\Pi^{\rm ess}z|^4+O(|z|^5),
$$
so that $p=4$ and $g_4(z)=-\frac{n(n-1)}{8m\,\mathrm{Vol}(\Sigma)}|\Pi^{\rm ess}z|^4$. In particular, $\max_{|z|=1}g_4=0$, with equality precisely on the unit sphere in $K_\Sigma^{\rm rot}$. Thus the cone of \cref{prop:fast-cone} lies in the borderline case in which \eqref{eq:ASp} fails and \eqref{eq:non-neg-ch} holds, while $K_\Sigma$ is sub-integrable.
\end{remark}
\begin{remark}\label[remark]{rem:fast-cone-assumptions}
Both the extra normal direction $e$ and the parity of $k$ are essential.
\begin{itemize}
\item[(i)] For $h=0$, the same cone in $\R^{2n}$ has no external Jacobi fields. By Steps 2 and 3, $K_\Sigma=K_\Sigma^{\rm rot}$, so the kernel $K_\Sigma$ is integrable by \cref{lem:rotations}. 
\item[(ii)] For $h=1$ and $n=k^2$ with $k\ge3$ odd, the modes $\cos k\theta\,e$ and $\sin k\theta\,e$ are not invariant under $\iota$, so that they do not define sections on $\Sigma$. By Steps 1-3, again $K_\Sigma=K_\Sigma^{\rm rot}$, and $K_\Sigma$ is integrable.
\end{itemize}
For $h=1$ and $k$ even, the external Jacobi 
fields $\cos k\theta\,e$ and $\sin k\theta\,e$ prevent integrability, while the negative sign in
\eqref{eq:quartic-fast} ensures sub-integrability.
\end{remark}

By \cref{prop:fast-cone} and part \ref{casei} of \cref{cor:cones}, every minimal spherical graph $\mathbf M$ converging to $\mathbf C$ in the sense of \eqref{eq:u-conv-to-0} does so at a power rate, despite the failure of integrability.

\begin{remark}[Area minimization]\label[remark]{rem:fast-cone-minimizing}
The cone of \cref{prop:fast-cone} is area-minimizing. Indeed, $\mathbf C=\mathbf C_0\times\{0\}$, where $\mathbf C_0=\R^{n\times2}_{\leq1}$ is the cone $C(2,n,1)$ in the notation of \cite{KL}. Since $2+n-2=n\geq4$ and $2+n$ is even, $\mathbf C_0$ is area-minimizing in $\R^{2n}$ by \cite[Theorem 8.3]{KL}, its link being orientable since $n$ is even. 
Orthogonal projection $\R^{2n+1}\to\R^{2n}$ does not increase mass and takes each competitor for $\mathbf C\cap B_1$ to a
  competitor for $\mathbf C_0\cap B_1$. Thus $\mathbf C$ is area-minimizing in $\R^{2n+1}$, completing the proof.
\end{remark}

\subsection{A non-sub-integrable cone for which \texorpdfstring{$(\mathrm{AS}_p)$}{the Adams-Simon condition} fails}\label{subsec:torus-sketch} 
We conclude with a sketch of a computer-assisted construction illustrating case \eqref{ex:gap1} of \cref{subsec:sharpness}. 
Consider the torus $\mathbb T^3=\R^3/(2\pi\Z)^3$, endowed with the flat metric whose inner product on covectors is
$$
q\cdot q'=\tfrac3{925}\big(4q_1q'_1+141q_2q'_2+q_3q'_3\big).
$$
The covectors $q\in\Z^3$ with $|q|^2=3$ are the $24$ vectors $\pm\kappa_1,\ldots,\pm\kappa_{10}$ and $\pm\zeta_1,\pm\zeta_2$, where
$$
\{\kappa_1,\ldots,\kappa_{10}\}=\big\{(15,0,\pm5),\ (11,0,\pm21),\ (7,0,\pm27),\ (0,2,\pm19),\ (0,1,\pm28)\big\}
$$
and $\zeta_1:=(14,1,0)$, $\zeta_2:=(14,-1,0)$.
For weights $w_\nu>0$ such that $\sum_\nu w_\nu\,\kappa_\nu\otimes\kappa_\nu=g_{\mathbb T^3}$, which form a five-dimensional family, the map $X_w(\theta):=\big((\sqrt{w_\nu}\,e^{i\kappa_\nu\theta})_{\nu=1}^{10},0\big)$ is a minimal isometric embedding of $\mathbb T^3$ into $\mathbb S^{20}\subset\C^{10}\oplus\R e$, by Takahashi's theorem \cite{takahashi}. The two remaining frequency pairs $\zeta_1,\zeta_2$ yield four external Jacobi fields not
generated by rotations. 
For paired weights of the form $w_{2j-1}=w_{2j}=v_j$, with $j=1,\ldots,5$, the restriction of $g_4$ to the external fields $\varphi e$, with $\varphi$ in the span of $\cos(\zeta_i\theta)$ and $\sin(\zeta_i\theta)$, $i=1,2$, is a positive multiple of $$S(w)(a^2-b^2)^2+\Theta(w)\,a^2b^2,$$ where $a$ and $b$ are the amplitudes of the $\zeta_1$- and $\zeta_2$-modes, and $S,\Theta$ are explicit rational functions. We choose $w_*$ to be a zero of $\Theta$ with $675\,v_5=704\,v_3$ and 
$$
v\simeq(0.10944,\,0.11439,\,0.00159,\,0.27293,\,0.00166),
$$ for which $S(w_*)<0$. A computer-assisted calculation gives the following orthogonal decomposition of the $216$-dimensional Jacobi kernel
of $\Sigma:=X_{w_*}(\mathbb T^3)$:
\begin{itemize}
 \item[(i)] the $207$-dimensional space of fields generated by rotations;
  \item[(ii)] the five-dimensional space of fields generated by varying the weights;
  \item[(iii)] the four-dimensional space of external fields described above.
\end{itemize}
On the whole kernel, $g_3=0$ and $g_4=-\gamma\,(a^2-b^2)^2$, with $\gamma>0$; in particular, $(\mathrm{AS}_4)$ fails. Nevertheless, since $\Theta$ has a simple zero at $w_*$
along the chosen line, there exist weights
$w_\eps=w_*+O(\eps)$ such that $\Theta(w_\eps)\geq c\eps$
for $\eps>0$ small. Combining this variation with the external field $\eps\big(\cos(\zeta_1\theta)+\cos(\zeta_2\theta)\big)e$, we obtain a curve in $K_\Sigma$ along which $g\ge c\,\eps^5$, for some $c>0$. Hence $K_\Sigma$ is not sub-integrable, and \cref{thm1}
gives a minimal submanifold $\mathbf M$ converging to
the cone $\mathbf C$ over $\Sigma$ at a logarithmic rate.

The proof requires two finite computations, certified with exact arithmetic: the first excludes additional
Jacobi fields, while the second locates the zero $w_*$
of $\Theta$ and determines $S(w_*)$.

\bibliographystyle{alpha}
\bibliography{FreeBoundary_bib}
    \end{document}